\documentclass[10pt,leqno]{amsart}

\usepackage[margin=1in]{geometry}
\usepackage[T1]{fontenc}
\usepackage{lmodern}
\ifdefined\pdfgentounicode
  \input{glyphtounicode}
  \pdfglyphtounicode{integraldisplay}{222B}
  \pdfglyphtounicode{integraltext}{222B}
  \pdfglyphtounicode{summationdisplay}{2211}
  \pdfglyphtounicode{summationtext}{2211}
  \pdfglyphtounicode{radicalbig}{221A}
  \pdfglyphtounicode{radicalBig}{221A}
  \pdfglyphtounicode{radicalbigg}{221A}
  \pdfglyphtounicode{radicalBigg}{221A}
\fi
\usepackage{microtype}
\usepackage{amsmath,amssymb,amsthm,mathtools}
\allowdisplaybreaks[1]
\usepackage{mathrsfs}
\usepackage{array}
\usepackage{booktabs}
\usepackage{enumitem}
\usepackage{needspace}
\usepackage{comment}
\usepackage[colorlinks=true,linkcolor=blue,citecolor=blue,urlcolor=blue]{hyperref}
\hypersetup{pdftitle={Sharp Aubin inequalities on the sphere},
pdfauthor={Juncheng Wei, Zetian Yan}}

\numberwithin{equation}{section}

\newtheorem{theorem}{Theorem}[section]
\newtheorem{lemma}[theorem]{Lemma}
\newtheorem{proposition}[theorem]{Proposition}
\newtheorem{corollary}[theorem]{Corollary}
\theoremstyle{remark}
\newtheorem{remark}[theorem]{Remark}

\DeclareMathOperator{\tr}{tr}

\newcommand{\Sn}{\mathbb{S}^n}
\newcommand{\R}{\mathbb{R}}

\begin{document}

\title[A Liouville theorem for the sharp Aubin inequality]
{A Liouville theorem for the sharp Aubin inequality on $\Sn$}

\author{Juncheng Wei}
\address{(J. Wei) Department of Mathematics, The Chinese University of Hong Kong, Shatin, N.T., Hong Kong}
\email{wei@math.cuhk.edu.hk}

\author{Zetian Yan}
\address{(Z. Yan) Department of Mathematics, The Chinese University of Hong Kong, Shatin, N.T., Hong Kong}
\email{zetianyan@cuhk.edu.hk}


\begin{abstract}
Let $n\ge3$ and let $d\sigma$ be the normalized volume measure on the unit sphere $\Sn$. We prove that every smooth positive solution of
\[
 u-\frac{2^{2-\frac2n}}{n(n-2)}\Delta u
 =(a+b\cdot\xi)u^{\frac{n+2}{n-2}},\qquad
 \int_{\Sn}u^{\frac{2n}{n-2}}d\sigma=1,\qquad
 \int_{\Sn}\xi u^{\frac{2n}{n-2}}d\sigma=0
\]
with $a\le1$ and $b\in\R^{n+1}$ is constant. In particular, $u=1$, $a=1$ and $b=0$. 
\end{abstract}
\maketitle

\section{Introduction}\label{sec:introduction}
For $n\ge3$, we equip the unit sphere $\Sn\subset\R^{n+1}$ with its round metric and normalized volume measure $d\sigma$. We write $\xi$ for the position vector and set
\[
 p=\frac{2n}{n-2},\qquad \alpha=2^{-\frac2n},\qquad \beta=\frac{4\alpha}{n(n-2)}.
\]
All norms and integrals on $\Sn$ are taken with respect to $d\sigma$ unless otherwise stated.

By stereographic projection, the sharp Sobolev inequality of Aubin~\cite{Aubin} and Talenti~\cite{Talenti} reads
\begin{equation}\label{eq:intro-sobolev}
 \|f\|_p^2\le\|f\|_2^2+\frac4{n(n-2)}\|\nabla f\|_2^2,\qquad f\in H^1(\Sn).
\end{equation}
Equality holds precisely for the constants and their images under the conformal group of $\Sn$. For the sharp inequalities of fractional order, see Lieb~\cite{Lieb} and Beckner~\cite{Beckner}; for proofs without rearrangement, see Frank and Lieb~\cite{FrankLieb} and Case~\cite{Case}.

Aubin~\cite{Aubin79} proved that for every $\varepsilon>0$ there exists $C_\varepsilon>0$ such that
\begin{equation}\label{eq:intro-aubin}
 \|f\|_p^2\le\frac{4(\alpha+\varepsilon)}{n(n-2)}\|\nabla f\|_2^2+C_\varepsilon\|f\|_2^2
 \qquad\text{whenever}\qquad \int\xi|f|^p=0.
\end{equation}
The optimality of $\alpha$ follows by testing \eqref{eq:intro-aubin} with the $L^p$-normalized sum $f_\lambda$ of two Sobolev bubbles of the same scale centered at $e$ and $-e$. Then $\int\xi f_\lambda^p=0$ and
\[
 f_\lambda^pd\sigma\rightharpoonup\frac12(\delta_e+\delta_{-e})\qquad\text{as }\lambda\to\infty.
\]
On the other hand, taking $f=1$ gives $C_\varepsilon\ge1$. Thus one is led to ask whether
\begin{equation}\label{eq:sharp-centered-sobolev}
 \|f\|_p^2\le\|f\|_2^2+\beta\|\nabla f\|_2^2
\end{equation}
holds under the same zero-barycenter condition.

In \eqref{eq:sharp-centered-sobolev} one can fix either of the two coefficients and ask for the best value of the other. Let us first take the coefficient of $\|f\|_2^2$ to be one. Chang and Yang~\cite{ChangYang} proved that if $\int\xi|f|^p=0$, then one can replace $4/[n(n-2)]$ in \eqref{eq:intro-sobolev} by a smaller constant. See also Li~\cite{LiYY} for a simpler proof. For $n\ge5$, Wang and Zhang~\cite{WangZhang} obtained an explicit improvement. Their constant is still larger than $\beta$.

If we prescribe instead the coefficient $\beta$ of $\|\nabla f\|_2^2$, the question is whether \eqref{eq:intro-aubin} holds with $\varepsilon=0$ for some finite $C_0$. This was proved by Frank, Jin, Wang and Xiong~\cite{FJWX}. More generally, they determined for which $q$ one can take the sharp constant in the corresponding inequality for $\|\nabla f\|_q$. Two ingredients of the proof in \cite{FJWX} are stereographic averaging and the gradient stability estimate of Figalli and Zhang~\cite{FigalliZhang}. Earlier Dolbeault, Esteban and Loss~\cite{DEL} related the improvement under moment constraints to the stability estimate of Bianchi and Egnell~\cite{BianchiEgnell}. We refer to K\"onig~\cite{Konig1,Konig2} and Dolbeault, Esteban, Figalli, Frank and Loss~\cite{DEFFL} for the optimal stability constant and its dependence on $n$.

Using the concentration-compactness principle of Lions~\cite{Lions}, Hang and Wang~\cite{HangWang} extended \eqref{eq:intro-aubin} to higher order moment constraints. See \cite{HangWang,Putterman} for the sharp coefficients of the gradient term. For moments of order one, two and three on $\Sn$, Zhou and Zou~\cite{ZhouZou} showed that one can again take $\varepsilon=0$. Related inequalities on compact manifolds were obtained by Sun and Zou~\cite{SunZou}.

On a compact manifold, in the absence of moment constraints, the question is whether one can take the sharp Euclidean constant in front of the gradient term with a finite coefficient of the lower order term. See Hebey and Vaugon~\cite{HebeyVaugon}, Aubin and Li~\cite{AubinLi} and Druet~\cite{Druet}. On the round sphere, Zhou and Zou~\cite{ZhouZouPowers} recently determined all the powers of the norms for which one can retain the sharp constant with a finite coefficient of the lower order term.

In joint work with Ye~\cite{WYYeven} we proved \eqref{eq:sharp-centered-sobolev} for antipodally even functions and for axially symmetric functions with zero barycenter. For even functions we compared the isoperimetric profiles of $\mathbb{RP}^n$ and $\Sn$, proving a conjecture of Dolbeault~\cite[Section~4]{Dolbeault}. In \cite[Theorem~1.1]{WYY} we proved \eqref{eq:sharp-centered-sobolev} without any symmetry assumption, with equality if and only if the function is constant. The corresponding sharp trace inequality on the unit ball and its equality case are due to Li~\cite[Theorem~1.1]{LiYimei}. For the trace inequality under polynomial moment constraints of degree at most one, two or three, Li~\cite[Theorem~1.1]{LiTraceMoments} determined all powers for which one can take the optimal coefficient of the gradient term and a finite coefficient of the lower order term.

For the Moser--Trudinger--Onofri inequality the corresponding condition is that the exponential density have zero barycenter. On $\mathbb S^2$ the Chang--Yang conjecture was proved by Gui and Moradifam~\cite{GuiMoradifam}. In higher dimensions the proof of the sharp inequality by Gui, Li, Wei and Ye~\cite{GLWY} proceeded by classifying the stable critical points. Gui, Hu, Li, Wei, Xie and Ye~\cite{GHLWXY} subsequently proved the rigidity of solutions of the corresponding equation without assuming stability. On the CR sphere we refer to Chen and Lu~\cite{ChenLu} for the first moment condition and to Li and Sun~\cite{LiSun} for higher order holomorphic moment conditions.

In this paper we consider the Euler--Lagrange equation associated with \eqref{eq:sharp-centered-sobolev},
\begin{equation}\label{eq:critical-equation}
 u-\beta\Delta u=(a+b\cdot\xi)u^{p-1},\qquad
 \int u^p=1,\qquad\int\xi u^p=0.
\end{equation}
Here $a\in\R$ and $b\in\R^{n+1}$ are the Lagrange multipliers of the two constraints. Testing \eqref{eq:critical-equation} with $u$ gives
\begin{equation}\label{eq:energy-identity}
 a=\|u\|_2^2+\beta\|\nabla u\|_2^2.
\end{equation}
Thus $a\le1$ means that the energy of $u$ does not exceed that of the constant solution $u=1$. Under this assumption, \cite[Theorem~1.2]{WYY} classifies the positive solutions whose constrained second variation is nonnegative. Our purpose is to give a direct proof of the following Liouville theorem.

\begin{theorem}\label{thm:liouville}
Let $n\ge3$. Every smooth positive solution of
\eqref{eq:critical-equation} with $a\le1$ and arbitrary
$b\in\R^{n+1}$ is $u=1$, with $a=1$ and $b=0$.
\end{theorem}

In the axially symmetric case with axis $e$, the conformal variation along $e$ changes the barycenter only in the direction of $e$, so that adding a multiple of $(e\cdot\xi)u$ to this variation preserves both constraints to first order. In \cite[Lemma~4.1 and Theorem~5.1]{WYYeven} we showed that the resulting second variation is negative for every nonconstant axially symmetric solution under consideration. Without symmetry, the same correction works whenever $e$ is an eigenvector of $\int\xi\xi^{\mathsf T}u^p$, and in \cite[Lemma~2.3 and Proposition~3.1]{WYY} we estimated a weighted sum of the second variations in these directions. A direction of negative second variation excludes a nonconstant minimizer, but not a nonconstant critical point. For $3\le n\le8$ we refine the moment estimates that were used in \cite{WYY} to select the directions of variation, and these estimates alone lead to a contradiction. For $n\ge9$ we use the Sobolev inequality to obtain a substitute for the second variation.

Theorem~\ref{thm:liouville} also follows immediately from \eqref{eq:sharp-centered-sobolev} and its equality case, since $1=\|u\|_p^2\le a\le1$. Here we prove Theorem~\ref{thm:liouville} directly from \eqref{eq:critical-equation} and the bound $a\le1$. Combining it with the variational reduction in \cite[Proposition~7.1]{WYY} gives the following result.

\begin{corollary}\label{thm:sharp-improved-sobolev}
For $n\ge3$ and real $f\in H^1(\Sn)$ with $\int\xi|f|^p=0$, the inequality \eqref{eq:sharp-centered-sobolev} holds. Equality holds precisely for constants, and both coefficients on the right are optimal.
\end{corollary}
\begin{proof}
By \cite[Proposition~7.1]{WYY}, the relaxed minimization problem in which the critical measure may have at most countably many atoms admits a nonnegative minimizer. Either it consists of two antipodal atoms of mass $1/2$, in which case its energy is one, or it has no atoms and is given by a smooth positive solution of \eqref{eq:critical-equation} with $a\le1$. In the latter case $u=1$ by Theorem~\ref{thm:liouville}. Thus the minimum is one. Taking $u=|f|/\|f\|_p$ with no atoms gives \eqref{eq:sharp-centered-sobolev} for $f\ne0$. In the case of equality, $|f|/\|f\|_p$ is a minimizer, so $|f|$ is constant and hence $\nabla f=0$ almost everywhere. Constants and two equally weighted bubbles concentrating at antipodal points give the optimality of the two coefficients, as in \cite[Remark~2.4]{WYYeven}.
\end{proof}

We now outline the proof of Theorem~\ref{thm:liouville}. Throughout the paper, $u$ denotes a nonconstant solution of \eqref{eq:critical-equation} with $a\le1$. As in \cite[(1.7)]{WYY}, we set
\begin{equation}\label{eq:geometric-parameters}
 r=\frac{\|u\|_2^2}{a},\qquad M=\int\xi\xi^{\mathsf T}u^p,
\end{equation}
and denote the eigenvalues of $M$ by $\lambda_1(M)\ge\cdots\ge\lambda_{n+1}(M)$. Then $0<r<1$, $\beta\|\nabla u\|_2^2=a(1-r)$ and $M$ is positive definite with $\tr M=1$. For the constant solution, $r=1$ and $M=I/(n+1)$. For the two bubbles $f_\lambda$ above, $\|f_\lambda\|_2\to0$ and $\int\xi\xi^{\mathsf T}f_\lambda^p\to ee^{\mathsf T}$ as $\lambda\to\infty$.

The starting point of Section~\ref{sec:foundations} is Lemma~\ref{lem:two-sign-sobolev-form}. Applying the Sobolev inequality separately to the positive and negative parts of $v$, we obtain
\[
 \beta\|\nabla v\|_2^2+\alpha\|v\|_2^2
 \ge\int u^{p-2}v^2-(1-\alpha)\left(\int u^{p-1}v\right)^2,\qquad v\in H^1(\Sn),
\]
without any orthogonality condition on $v$ and without any stability assumption on $u$. Lemma~\ref{lem:two-sign-sobolev-form} replaces the stability inequality used in \cite[Theorem~1.2]{WYY} and yields the bound \eqref{eq:common-mass-amplitude} for $|b|/a$. For $n\ge7$, its refinement in Lemma~\ref{lem:critical-mean-zero-half-gap} gives a coefficient larger than one in front of $\int u^{p-2}v^2$ whenever $\int u^{p-1}v=0$.

For $3\le n\le8$, we extend the three-dimensional argument of \cite[Lemma~6.7]{WYY} and bound $1-\tr(M^2)$ from below and from above in terms of $r$. The lower bound comes from test functions along the principal directions of $M$. The upper bound comes from the dual Sobolev inequality, applied to $(e\cdot\xi)_\pm u^{p-1}$ and averaged over $e\in\Sn$. For $3\le n\le6$, we also use an upper bound for $\int u$ that is attained by a measure supported at two points in Lemma~\ref{lem:reciprocal-contact-means}, and the two bounds for $1-\tr(M^2)$ are incompatible for every $0<r<1$; see Proposition~\ref{prop:liouville-three-through-six}.

For $n=7,8$, the two-point bound for $\int u$ in Lemma~\ref{lem:reciprocal-contact-means} is not available because $p<3$; see Remark~\ref{rem:double-contact} for detailed discussion. Moreover, the upper bound for $1-\tr(M^2)$ obtained by averaging over $e$ is too large. In Section~\ref{sec:order-four-rigidity} we instead apply the dual Sobolev inequality for the Paneitz operator~\cite{GJMS,Paneitz} to $(e\cdot\xi)_\pm u^{\frac{n+4}{n-2}}$. Comparing the two bounds for $1-\tr(M^2)$ then gives $r>2/3$ in Proposition~\ref{prop:seven-eight-lower}, whereas Lemma~\ref{lem:eight-ten-common-upper} gives $r<2/3$. Remark~\ref{rem:fourth-order-range} explains why the argument of Section~\ref{sec:order-four-rigidity} is restricted to $7\le n\le8$.

For $n\ge9$, in Section~\ref{sec:finite-pressure-field} we apply Lemma~\ref{lem:critical-mean-zero-half-gap} to the components of a vector field $W$ whose tangential part is a constant multiple of $\nabla u^{\frac{7-2p}3}$; see Lemma~\ref{lem:power-field} for the explicit formula. Since Lemma~\ref{lem:critical-mean-zero-half-gap} requires only $\int u^{p-1}W=0$, the coefficient of $u\xi$ in $W$ can be chosen freely. Remark~\ref{rem:stability-type} compares the factor obtained in front of $\int u^{p-2}|W|^2$ with the factor $p-1$ of the second variation. Using the integrated Bochner formula, as in the integral methods of Obata~\cite{Obata}, Gidas and Spruck~\cite{GidasSpruck} and Bidaut-V\'eron and V\'eron~\cite{BVV}, we obtain a contradiction in Proposition~\ref{prop:pressure-middle}. For $n=9,10$, this proof also uses the bound $r<2/3$ of Lemma~\ref{lem:eight-ten-common-upper}.
\needspace{10\baselineskip}
\medskip
\noindent\textbf{Acknowledgments.}
Authors thank Lu Chen and Haolin Liu for useful discussion on the $n=3$ case.

Juncheng Wei was supported by the National R\&D Program of China (Grant No.~\mbox{2022YFA1005602}) and the Hong Kong General Research Fund (No.~14303125), \emph{On Fujita equation in the critical or supercritical regime}. Zetian Yan was supported by research grants from the Research Grants Council of the Hong Kong Special Administrative Region, China (Project Nos.~CUHK 14307123, CUHK 14306624 and CUHK 14308325).

\medskip
\noindent\textbf{Use of AI.}
The authors used ChatGPT and Codex to explore estimates in the proof, check calculations and assist with the preparation and revision of the manuscript. The authors take full responsibility for the mathematical content and the exposition.

\section{Bounds for the multipliers}\label{sec:foundations}

Since $\beta=4\alpha/[n(n-2)]$, multiplying \eqref{eq:intro-sobolev} by $\alpha$ gives
\begin{equation}\label{eq:ordinary-sobolev}
\alpha\|v\|_p^2\le\beta\|\nabla v\|_2^2+\alpha\|v\|_2^2.
\end{equation}
Since $\|u\|_p=1$, taking $v=u$ and using \eqref{eq:energy-identity} gives $\alpha\le a-(1-\alpha)\|u\|_2^2=a[1-(1-\alpha)r]$. Hence
\begin{equation}\label{eq:energy-and-mass}
 \frac{\alpha}{1-(1-\alpha)r}\le a\le1.
\end{equation}

We first bound $\int u^{p-2}v^2$ in the following lemma by applying \eqref{eq:ordinary-sobolev} separately to the positive and negative parts of $v$.

\begin{lemma}\label{lem:two-sign-sobolev-form}
For any $v\in H^1(\Sn)$, we set $v_\pm=\max\{\pm v,0\}$.
Then
\begin{align}\label{eq:two-sign-interpolation}
\int u^{p-2}v^2-(1-\alpha)\left(\int u^{p-1}v\right)^2
\le \alpha\bigl(\|v_+\|_p^2+\|v_-\|_p^2\bigr)\le \beta\|\nabla v\|_2^2+\alpha\|v\|_2^2.
\end{align}
\end{lemma}

\begin{proof}
For simplicity, we set
\[
 x_\pm=\left(\int u^{p-2}v_\pm^2\right)^{\frac{1}{2}},
 \qquad
 s_\pm=\frac{\int u^{p-1}v_\pm}{x_\pm}.
\]
Without loss of generality, we may assume that $s_\pm \neq0$. By Cauchy--Schwarz inequality, we have
\[
\left(\int u^{p-1}v_\pm\right)^2\le \left(\int_{\{\pm v>0\}}u^p\right)\int u^{p-2}v_\pm^2,
\qquad
s_+^2+s_-^2\le\int u^p=1.
\]
Furthermore, H\"older's inequality yields
\begin{align*}
x_\pm^2=\int (u^{p-1}v_\pm)^{\frac{p-2}{p-1}}(v_\pm^p)^{\frac{1}{p-1}}\le (s_\pm x_\pm)^{\frac{p-2}{p-1}}\|v_\pm\|_p^{\frac{p}{p-1}}.
\end{align*}
Hence
\[
\|v_\pm\|_p^2\ge x_\pm^2s_\pm^{-\frac{2(p-2)}{p}}=x_\pm^2s_\pm^{-\frac{4}{n}}.
\]

Put
\[
z=(s_+,-s_-)^{\mathsf T}, \qquad D=\operatorname{diag}(s_+^{-2},s_-^{-2}).
\]
Then
\[
D-(2I-zz^{\mathsf T})=
\begin{pmatrix}
(1-s_+^2)^2/s_+^2 & -s_+s_-\\
-s_+s_- & (1-s_-^2)^2/s_-^2
\end{pmatrix},
\]
and
\[
\det(D-2I+zz^{\mathsf T})=
\frac{(1-s_+^2-s_-^2)
\bigl[(1-s_+^2)(1-s_-^2)+s_+^2s_-^2\bigr]}{s_+^2s_-^2}\ge0.
\]
Thus $D\succeq2I-zz^{\mathsf T}\succeq I$. In particular, for every $\lambda>0$,
\[
 \bigl((2+\lambda)I-zz^{\mathsf T}\bigr)^{-1}\succeq (D+\lambda I)^{-1}.
\]
For $q=2/n\in(0,1)$, the substitution $\lambda=ts$ gives
\[
\int_0^\infty\frac{t}{t+\lambda}\lambda^{q-1}d\lambda
=t^q\int_0^\infty\frac{s^{q-1}}{1+s}ds\qquad(t>0).
\]
In the functional calculus sense, applying this identity yields
\begin{align*}
\bigl[D^q-(2I-zz^{\mathsf T})^q\bigr]\int_0^\infty\frac{s^{q-1}}{1+s}ds=
\int_0^\infty\lambda^q\Bigl[\bigl((2+\lambda)I-zz^{\mathsf T}\bigr)^{-1}-(D+\lambda I)^{-1}\Bigr]d\lambda\succeq0.
\end{align*}
Note that eigenvalues of $2I-zz^{\mathsf T}$ are $2$ and $2-|z|^2$.
Since $t^q\ge1+(2^q-1)(t-1)$ for $1\le t\le2$, we obtain
\[
 D^q\succeq(2I-zz^{\mathsf T})^q\succeq 2^qI-(2^q-1)zz^{\mathsf T}.
\]
Evaluating on $(x_+,x_-)^{\mathsf T}$ gives
\begin{align*}
\alpha\bigl(\|v_+\|_p^2+\|v_-\|_p^2\bigr)
 &\ge \alpha\bigl(s_+^{-\frac{4}{n}}x_+^2+s_-^{-\frac{4}{n}}x_-^2\bigr)\ge x_+^2+x_-^2-(1-\alpha)(s_+x_+-s_-x_-)^2\\
 &=\int u^{p-2}v^2-(1-\alpha)\left(\int u^{p-1}v\right)^2.
\end{align*}

Finally, note that $\nabla v_\pm=\pm\mathbf 1_{\{\pm v>0\}}\nabla v$ almost everywhere. Applying \eqref{eq:ordinary-sobolev} to $v_+$ and $v_-$, we obtain
\begin{align*}
 \alpha\bigl(\|v_+\|_p^2+\|v_-\|_p^2\bigr)
 &\le \beta\bigl(\|\nabla v_+\|_2^2+\|\nabla v_-\|_2^2\bigr)
      +\alpha\bigl(\|v_+\|_2^2+\|v_-\|_2^2\bigr)\\
 &=\beta\|\nabla v\|_2^2+\alpha\|v\|_2^2.\qedhere
\end{align*}
\end{proof}

\begin{remark}
In \cite{WYY}, the nonnegativity of the constrained second variation means that
\[
\beta\|\nabla v\|_2^2+\|v\|_2^2\ge(p-1)\int(a+b\cdot\xi)u^{p-2}v^2
\qquad\text{whenever}\qquad
\int u^{p-1}v=0,\quad \int\xi u^{p-1}v=0.
\]
By contrast, \eqref{eq:two-sign-interpolation} holds for every $v$ without any stability assumption. It yields the bounds \eqref{eq:common-global-source-amplitude} and \eqref{eq:common-mass-amplitude} for the multiplier $b$, and its refinement, Lemma~\ref{lem:critical-mean-zero-half-gap}, takes the place of the second variation in the proof of Proposition~\ref{prop:pressure-middle}.
\end{remark}

If $\int u^{p-1}v=0$, Lemma~\ref{lem:two-sign-sobolev-form} bounds the Sobolev energy $\beta\|\nabla v\|_2^2+\alpha\|v\|_2^2$ from below by $\int u^{p-2}v^2$. The argument in Lemma~\ref{lem:power-field} requires a coefficient greater than one in front of $\int u^{p-2}v^2$, which is provided by the following lemma.

\begin{lemma}\label{lem:critical-mean-zero-half-gap}
Let $n\ge7$ and let $v\in H^1(\Sn)$ satisfy $\int u^{p-1}v=0$.
If $0<t\le1$ and $t^2[n(1-\alpha^2)-1]\le1$, then
\begin{equation}\label{eq:common-shifted-sobolev-gap}
\beta\|\nabla v\|_2^2+\alpha\|v\|_2^2\ge \bigl[1+t^2(1-a+(1-\alpha)ar)\bigr]\int u^{p-2}v^2.
\end{equation}
\end{lemma}
\begin{proof}
The case $v=0$ is trivial. Otherwise, by homogeneity, we assume that $\int u^{p-2}v^2=1$. Then
\[
\int u^p\left(1\pm\frac vu\right)^2=\int u^p\pm2\int u^{p-1}v+\int u^{p-2}v^2=2.
\]
Set $k=\frac{4}{n}$. Since $(p-2)n/2=p$ and $kn/2=2$, we have
\[
 \left\|u^{p-2}\left|1\pm\frac vu\right|^k\right\|_{\frac{n}{2}}=\left(\int u^p\left|1\pm\frac vu\right|^2\right)^{\frac{2}{n}}=2^{\frac{2}{n}}=\alpha^{-1}.
\]
For each $\epsilon\in\{-1,1\}$, H\"older's inequality gives
\[
 \int u^{p-2}\left|1\pm\frac vu\right|^k(v+\epsilon tu)_\pm^2\le \alpha^{-1}\|(v+\epsilon tu)_\pm\|_p^2.
\]

We will consider the sum of these four inequalities. For simplicity, we define $F$ for $z\ge0$ by
\[
2^k F(z^2)=
 \begin{cases}
 \dfrac{(z+t)^2(1+z)^k+(t-z)^2(1-z)^k}{2},&0\le z\le t,\\[4pt]
 (z^2+t^2)(1+z)^k,&z\ge t .
 \end{cases}
\]
We claim that, for every real $x$,
\begin{equation*}
\frac12\sum_{\epsilon=\pm1}\left[|1+x|^k(x+\epsilon t)_+^2+|1-x|^k(x+\epsilon t)_-^2\right]=2^kF(x^2).
\end{equation*}
Note that the left side is an even function in $x$, because replacing $x$ by $-x$ interchanges $|1+x|$ with $|1-x|$ and $(x+\epsilon t)_\pm$ with $(x-\epsilon t)_\mp$. Hence we may assume $x\ge0$.

If $0\le x\le t$, we have $x-t\le0\le x+t$, so only the terms with factors $(x+t)_+^2=(x+t)^2$ and $(x-t)_-^2=(t-x)^2$ remain, and the left side is equal to
\[
 \frac{(x+t)^2(1+x)^k+(t-x)^2(1-x)^k}{2},
\]
where $1-x\ge0$ because $t\le1$.

If $x\ge t$, two terms with $(x\pm t)_-^2$ vanish and $(x+t)^2+(x-t)^2=2(x^2+t^2)$, so the left side is equal to $(x^2+t^2)(1+x)^k$. It confirms our claim.

Taking $x=v/u$ and using $2^{-k}=\alpha^2$ give
\[
\int u^p F\left(\frac{v^2}{u^2}\right)\le \frac{\alpha}{2}\sum_{\epsilon=\pm1}\bigl(\|(v+\epsilon tu)_+\|_p^2+\|(v+\epsilon tu)_-\|_p^2\bigr).
\]

We next prove the lower bound on $F$
\begin{equation*}
F(s)\ge 1+t^2+\left(1+\frac{1+t^2}{n}\right)(s-1)\qquad s\ge 0.
\end{equation*}
If $z>t$, differentiating $2^kF(z^2)=(z^2+t^2)(1+z)^k$ gives
\begin{align*}
2^k F'(z^2)&=(1+z)^k+\frac{k(z^2+t^2)}{2z}(1+z)^{k-1},\\
\frac{2^{k+2}z^3}{k(1+z)^{k-2}}F''(z^2)&=(k+2)z^3+3z^2-[(2-k)z+1]t^2\\
&\ge(k+2)z^3+3z^2-[(2-k)z+1]z^2=2kz^3+2z^2>0.
\end{align*}
It follows that $F$ is convex on $[t^2,\infty)$. As $t\le1$, we may take the tangent at $1$ from the right and obtain for $s\ge t^2$
\[
 F(s)\ge F(1)+F'_+(1)(s-1)
 =1+t^2+\left(1+\frac{k(1+t^2)}4\right)(s-1).
\]

When $0\le z<t$, we read off $2^k F(z^2)$ from the even part of
\[
 (t+z)^2(1+z)^k=(1+z)^{k+2}-2(1-t)(1+z)^{k+1}+(1-t)^2(1+z)^k .
\]
In the binomial expansion retain only the even powers of $z$. Two differentiations with respect to $s=z^2$ yield, for $0<s<t^2$,
\[
2^k F''(s)=\sum_{j=2}^{\infty}j(j-1)s^{j-2}\left[\binom{k+2}{2j}-2(1-t)\binom{k+1}{2j}+(1-t)^2\binom{k}{2j}\right]\le0.
\]
Indeed, for $|z|<1$, and for $0<k<1$ and $j\ge2$, we have
\[
 \binom{k+2}{2j}<0,\qquad \binom{k+1}{2j}>0,\qquad \binom{k}{2j}<0.
\]
By continuity, $F$ is concave on $[0,t^2]$. At $s=0$, we have
\[
F(0)-\bigl(F(1)-F'_+(1)\bigr)=\alpha^2t^2-t^2+\frac{1+t^2}{n}=\frac{1-t^2[n(1-\alpha^2)-1]}{n}\ge0 .
\]
The bound at $s=t^2$ follows from the above argument. Hence for $0\le s\le t^2$,
\[
F(s)\ge\left(1-\frac{s}{t^2}\right)F(0)+\frac{s}{t^2}F(t^2)\ge F(1)+F'_+(1)(s-1).
\]
This proves the desired pointwise bound on both intervals.

Finally, the identity $\int u^p(v^2/u^2-1)=0$ gives
\[
 \int u^p F\left(\frac{v^2}{u^2}\right)\ge (1+t^2)\int u^p+\left(1+\frac{1+t^2}{n}\right)\int u^p\left(\frac{v^2}{u^2}-1\right)=1+t^2.
\]
Applying \eqref{eq:ordinary-sobolev} to both parts and combining the parallelogram identity and \eqref{eq:energy-identity} give
\begin{align*}
1+t^2&\le \frac{\alpha}{2}\sum_{\epsilon=\pm1}\bigl(\|(v+\epsilon tu)_+\|_p^2+\|(v+\epsilon tu)_-\|_p^2\bigr)\le \frac12\sum_{\epsilon=\pm1}
\bigl(\beta\|\nabla(v+\epsilon tu)\|_2^2+\alpha\|v+\epsilon tu\|_2^2\bigr)\\
&=\beta\|\nabla v\|_2^2+\alpha\|v\|_2^2+t^2\bigl(\beta\|\nabla u\|_2^2+\alpha\|u\|_2^2\bigr)=\beta\|\nabla v\|_2^2+\alpha\|v\|_2^2+t^2\bigl[a-(1-\alpha)ar\bigr].
\end{align*}
Rearranging gives the proof of \eqref{eq:common-shifted-sobolev-gap}.
\end{proof}

We recall the first-moment identities and the resulting bound on $b$ from \cite[Lemma~2.2, (2.6), (2.7), and (2.9)]{WYY}.

\begin{lemma}\label{lem:conformal-source-identities}
We have
\begin{align}
 (I-M)b&=-p(1-\alpha)\int \xi u^2,\label{eq:conformal-first-moment}\\
 \beta\int \xi|\nabla u|^2&=\left[M+\frac{n-2+2\alpha}{2n(1-\alpha)}(I-M)\right]b.\label{eq:gradient-first-moment}
\end{align}
Moreover,
\begin{equation}\label{eq:affine-source-positive}
 \frac{|b|}{a}\le \frac{1-r}{\lambda_1(M)+\dfrac{n-2+2\alpha}{2n(1-\alpha)}\bigl(1-\lambda_1(M)\bigr)}<1-r.
\end{equation}
Consequently, $a+b\cdot\xi\ge a-|b|>ar>0$ on $\Sn$.
\end{lemma}

Estimate \eqref{eq:affine-source-positive} gives $|b|/a<1-r$.
To obtain a bound that also tends to zero as $r\to0$, suppose $b\ne0$.
Multiplying \eqref{eq:conformal-first-moment} by $b$ and using $\|u\|_2^2=ar$, we obtain
\begin{equation}\label{eq:axial-mass-moment}
0\le b\cdot(I-M)b=-p(1-\alpha)\int (b\cdot\xi)u^2\le p(1-\alpha)ar|b|.
\end{equation}
In the following, we are going to control $b\cdot Mb$. To do it, we first apply Lemma~\ref{lem:two-sign-sobolev-form} to $u(c+b\cdot\xi)$, where $c\in\R$. The normalization and zero-barycenter conditions give
\[
 \int (c+b\cdot\xi)u^p=c,\qquad \int (c+b\cdot\xi)^2u^p=c^2+b\cdot Mb.
\]
Testing \eqref{eq:critical-equation} with $u(c+b\cdot\xi)^2$ and using $|\nabla(b\cdot\xi)|^2=|b|^2-(b\cdot\xi)^2$, we obtain
\begin{align*}
&\beta\|\nabla[u(c+b\cdot\xi)]\|_2^2+\alpha\|u(c+b\cdot\xi)\|_2^2\\
&\qquad=\int(a+b\cdot\xi)(c+b\cdot\xi)^2u^p-(1-\alpha)\int(c+b\cdot\xi)^2u^2+\beta\int\bigl[|b|^2-(b\cdot\xi)^2\bigr]u^2.
\end{align*}
Substituting into the Lemma~\ref{lem:two-sign-sobolev-form} and using \eqref{eq:axial-mass-moment} in the coefficient of $c$ give
\begin{equation}\label{eq:actual-scale-form}
\begin{aligned}
0\le(1-\alpha)(1-r)c^2+\frac{2c}{pa}\bigl[|b|^2+(p-1)b\cdot Mb\bigr]+\beta r|b|^2+\frac1a\int(b\cdot\xi)^3u^p-\frac{1-\alpha+\beta}{a}\int(b\cdot\xi)^2u^2 .
\end{aligned}
\end{equation}
Here we have dropped the nonpositive term
$-(a^{-1}-1)(\alpha c^2+b\cdot Mb)$.

To bound the cubic moment $\int(b\cdot\xi)^3u^p$, we use $\int(b\cdot\xi)u^p=0$ and apply
Cauchy--Schwarz inequality with the nonnegative weight $(|b|-b\cdot\xi)u^p$:
\begin{align*}
 (b\cdot Mb)^2=\left[\int (|b|-b\cdot\xi)(b\cdot\xi)u^p\right]^2\le |b|\int (|b|-b\cdot\xi)(b\cdot\xi)^2u^p.
\end{align*}
Consequently,
\[
 \int(b\cdot\xi)^3u^p\le |b|(b\cdot Mb)-\frac{(b\cdot Mb)^2}{|b|}=\frac{(b\cdot Mb)[b\cdot(I-M)b]}{|b|}.
\]
A second application of Cauchy--Schwarz inequality, together with \eqref{eq:axial-mass-moment}, gives
\[
 \frac1a\int(b\cdot\xi)^2u^2\ge\frac{1}{a^2r}\left(\int(b\cdot\xi)u^2\right)^2=\frac{[b\cdot(I-M)b]^2}{p^2(1-\alpha)^2a^2r}.
\]
Minimizing the quadratic in \eqref{eq:actual-scale-form} over $c$ and inserting these two estimates, we obtain
\begin{equation}\label{eq:common-global-source-amplitude}
\begin{aligned}
\frac{(1-\alpha+\beta)[b\cdot(I-M)b]^2}{p^2a^2(1-\alpha)^2r}+\frac{[|b|^2+(p-1)b\cdot Mb]^2}{p^2a^2(1-\alpha)(1-r)}\le \beta r|b|^2+\frac{(b\cdot Mb)[b\cdot(I-M)b]}{a|b|}.
\end{aligned}
\end{equation}
By \eqref{eq:axial-mass-moment} and $b\cdot Mb\le |b|^2$, the right-hand side is at most $[\beta+p(1-\alpha)]r|b|^2$. Dropping the first term on the left and taking square roots gives
\[
 \frac{|b|^2+(p-1)b\cdot Mb}{pa|b|}\le \sqrt{(1-\alpha)[\beta+p(1-\alpha)]r(1-r)}.
\]
Since
\[
 \frac{|b|}{a}=\frac{|b|^2+(p-1)b\cdot Mb}{pa|b|}+\frac{p-1}{p}\frac{b\cdot(I-M)b}{a|b|},
\]
another application of \eqref{eq:axial-mass-moment}, followed by
\eqref{eq:affine-source-positive}, yields
\begin{equation}\label{eq:common-mass-amplitude}
 \frac{|b|}{a}\le
 \min\left\{1-r,\ (p-1)(1-\alpha)r+
 \sqrt{(1-\alpha)[\beta+p(1-\alpha)]r(1-r)}\right\}.
\end{equation}
This also holds for $b=0$.

Since $\alpha=e^{-\frac{2}{n}\log 2}$, the comparisons of explicit numbers in fixed dimensions below reduce to the following elementary bounds.

\begin{lemma}\label{lem:elementary-enclosures}
For $x>0$ and every integer $k\ge0$,
\[
\sum_{j=0}^{2k+1}\frac{(-x)^j}{j!}<e^{-x}<\sum_{j=0}^{2k}\frac{(-x)^j}{j!}.
\]
For every integer $k\ge1$,
\[
 0<\log 2-2\sum_{j=0}^{k-1}\frac{1}{(2j+1)3^{2j+1}}<\frac{9}{4(2k+1)3^{2k+1}}.
\]
Moreover, $223/71<\pi<22/7$.
\end{lemma}
\begin{proof}
The first pair of inequalities follows from Taylor's expansion with remainder. For the second, integrating the geometric series for $2/(1-s^2)$ over $[0,1/3]$ gives
\begin{align*}
 0<\log 2-2\sum_{j=0}^{k-1}\frac{1}{(2j+1)3^{2j+1}}=2\sum_{j=k}^{\infty}\frac{1}{(2j+1)3^{2j+1}}<\frac{2}{(2k+1)3^{2k+1}}\sum_{j=0}^{\infty}9^{-j}
 =\frac{9}{4(2k+1)3^{2k+1}}.
\end{align*}
Finally, the tangent addition formula gives
\[
 \pi=16\arctan(1/5)-4\arctan(1/239).
\]
The alternating series for $\arctan$ bounds the first value between its four-term and three-term partial sums, and the second between its two-term and one-term partial sums. Substitution gives $223/71<\pi<22/7$.
\end{proof}

\section{Dimensions three through six}\label{sec:dimensions-three-through-six}

In this section let $3\le n\le6$. As in \cite[(6.13)]{WYY}, we consider the defect
\begin{equation}\label{defect-r-0}
1-\left[\frac{2}{\pi}+\left(1-\frac{2}{\pi}\right)\tr(M^2)\right]^{\frac{2}{n}}.
\end{equation}
Since $\int u^p=1$, the definition of $M$ gives
\begin{align*}
 1-\tr(M^2)=\iint_{\Sn\times\Sn}\bigl[1-(\xi\cdot\zeta)^2\bigr]u^p(\xi)u^p(\zeta)d\sigma(\xi)d\sigma(\zeta).
\end{align*}
If $u^pd\sigma$ is replaced by a probability measure, the right side vanishes precisely when this measure is supported on an antipodal pair $\{e,-e\}$, and the zero-barycenter condition then forces the measure to be $\frac12(\delta_e+\delta_{-e})$.
Moreover, since $\tr M=1$, we have $\lambda_1(M)^2\le\tr(M^2)\le\lambda_1(M)$. Together with
\[
 \frac{2}{n}(1-t)\le 1-t^{\frac{2}{n}}\le 1-t,\qquad 0\le t\le1,
\]
this gives the elementary bounds
\begin{align*}
 \frac{2}{n}\left(1-\frac{2}{\pi}\right)\bigl(1-\lambda_1(M)\bigr)\le 1-\left[\frac{2}{\pi}+\left(1-\frac{2}{\pi}\right)\tr(M^2)\right]^{\frac{2}{n}}
 \le 2\left(1-\frac{2}{\pi}\right)\bigl(1-\lambda_1(M)\bigr).
\end{align*}

We refine both bounds in terms of $r$, and Proposition~\ref{prop:liouville-three-through-six} shows that the refined lower bound exceeds the refined upper bound for every $0<r<1$. No stability assumption is used.

For $n=3$, the interaction of two antipodal bubbles is of the same order as their $L^2$ contribution to the energy, whereas for $n\ge4$ the latter dominates (see \cite[Introduction]{WYY}). This dimension already required a separate estimate in the axial case \cite[Lemma~5.9]{WYYeven}. As observed in \cite[Remark~6.1]{WYY}, the estimate in the principal direction of $M$ does not give a negative second variation when $r$ is small and $1-\lambda_1(M)$ is of order $r$. In \cite[Lemma~6.7]{WYY}, a comparison of two bounds for $1-\tr(M^2)$ showed that $r$ is small and that $1-\lambda_1(M)$ is comparable to $r$, and the contradiction then came from the second variations in the transverse directions \cite[Lemma~6.2]{WYY}. Here we instead keep the contribution of the first spherical harmonics of $u^5$ in the upper bound for \eqref{defect-r-0}. This gives the upper bound $2r/7$ in \eqref{eq:three-source-defect}, and the bounds of \cite[Lemma~6.7]{WYY} give the reverse strict inequality \eqref{eq:three-hemisphere-explicit}.

In dimensions four through six the test functions in Lemma~\ref{lem:coordinate-moments} give the lower bound along the principal directions of $M$. Recall that for $n=4$ we used Cauchy--Schwarz in $L^2(u^4d\sigma)$ in \cite[Lemma~4.3]{WYY}. For the upper bound we estimate the constant mode in \eqref{eq:low-projected-inverse} by comparing the moments of $u/\sqrt a$ with those of a measure supported at two reciprocal points. This is where we need $p\ge3$ (Lemma~\ref{lem:reciprocal-contact-means} and Remark~\ref{rem:double-contact}). By Lemma~\ref{lem:low-spectral-order} the coefficients of all the other modes are negative if $n=4$. For $n=5,6$ those of degrees one and two are positive, and we need the additional estimate of the first harmonics in Lemma~\ref{lem:low-contact-second-eigenvalue}.

\subsection{Moment estimates}\label{subsec:moment-estimates}
We set
\[
 v=\frac u{\sqrt a},\qquad \bar v=\int v,\qquad
 M_v=\int\xi\xi^{\mathsf T}v^{p-1}.
\]
By the definition of $r$ and the constraints in \eqref{eq:critical-equation},
\[
 \int v^2=r,\qquad a^{\frac{p}{2}}\int v^p=1,\qquad \int\xi v^p=0.
\]
We first derive two identities for $\bar v$ and $\int\xi v$ by testing \eqref{eq:critical-equation} with $1$ and the coordinate functions. We will also use
these identities in dimensions $n\ge7$.

\begin{lemma}\label{lem:contact-moment-identities}
Let $n\ge3$. For any $c_0,c_1,c_2,c_p\in\mathbb R$, set
\[
 C(s)=c_0+c_1s+c_2s^2+c_ps^p-s^{p-1}.
\]
Then
\begin{equation}\label{eq:contact-vector-common}
\bigl[1+\alpha(p-2)-a^{\frac{p}{2}}c_1\bigr]\int\xi v=a^{\frac{p}{2}}\left[M_v-\frac{c_2}{p(1-\alpha)}(I-M)\right]\frac ba-a^{\frac{p}{2}}\int\xi C(v)
\end{equation}
and
\begin{equation}\label{eq:contact-mass-common}
\begin{aligned}
 &\bigl[1+\alpha(p-2)-a^{\frac{p}{2}}c_1\bigr]\bigl[a^{\frac{p}{2}}(c_0+c_2r)+c_p-(1-a^{\frac{p}{2}}c_1)\bar v\bigr]\\
 &\quad=a^{\frac{p}{2}}\int\left[(1+\alpha(p-2))\left(1+\frac{b\cdot\xi}{a}\right)-a^{\frac{p}{2}}c_1\right]C(v)\\
 &\qquad+\frac{a^{\frac{p}{2}}}{a^2}\left[\frac{(1+\alpha(p-2))c_2}{p(1-\alpha)}b\cdot(I-M)b-a^{\frac{p}{2}}c_1b\cdot M_v b\right].
\end{aligned}
\end{equation}
\end{lemma}

\begin{proof}
In terms of $v$, \eqref{eq:critical-equation} can be rewritten as
\[
 v-\beta\Delta v=a^{\frac{p}{2}}\left(1+\frac{b\cdot\xi}{a}\right)v^{p-1}.
\]
Multiplying $1$ and $\xi$ and using $-\Delta\xi=n\xi$ and $n\beta=\alpha(p-2)$ give
\begin{align}
\bar v&=a^{\frac{p}{2}}\int v^{p-1}+a^{\frac{p}{2}}\frac ba\cdot\int\xi v^{p-1}, \label{eq:1-test}\\
[1+\alpha(p-2)]\int\xi v&=a^{\frac{p}{2}}\int\xi v^{p-1}+a^{\frac{p}{2}}M_v\frac ba.\label{eq:coordinate-test}
\end{align}
Since $\int\xi=\int\xi v^p=0$, the definition of $C$ and \eqref{eq:conformal-first-moment} give
\begin{align*}
 \int\xi C(v)=c_1\int\xi v-\frac{c_2}{p(1-\alpha)}(I-M)\frac ba-\int\xi v^{p-1}.
\end{align*}
On one hand, \eqref{eq:contact-vector-common} follows from substituting $\int\xi v^{p-1}$ in above identity by \eqref{eq:coordinate-test}.
On the other hand, substituting $\int\xi v$ in above identity by \eqref{eq:coordinate-test} instead yields
\begin{align*}
[1+\alpha(p-2)-a^{\frac{p}{2}}c_1]\int\xi v^{p-1}=-[1+\alpha(p-2)]\int\xi C(v)+\left[a^{\frac{p}{2}}c_1M_v-\frac{(1+\alpha(p-2))c_2}{p(1-\alpha)}(I-M)\right]\frac{b}{a}.
\end{align*}
Finally, using \eqref{eq:1-test} to substitute $\int v^{p-1}$ in the integral of $C(v)$ yields
\[
 a^{\frac{p}{2}}(c_0+c_2r)+c_p-(1-a^{\frac{p}{2}}c_1)\bar v=a^{\frac{p}{2}}\int C(v)-a^{\frac{p}{2}}\frac ba\cdot\int\xi v^{p-1}.
\]
Multiplying by $1+\alpha(p-2)-a^{\frac{p}{2}}c_1$ and substituting for $\int\xi v^{p-1}$ proves
\eqref{eq:contact-mass-common}.
\end{proof}

The next lemma gives upper bounds for $\bar v$ and $\int u^{p-1}$ in terms of $r$. For this purpose we choose the function $C$ in Lemma~\ref{lem:contact-moment-identities} to be nonnegative and vanish to second order at two points $x$ and $x^{-1}$, so that the resulting bounds are attained by a measure with two atoms.

\begin{lemma}\label{lem:reciprocal-contact-means}
For $3\le n \le 6$, let $x\in(0,1)$ be a constant determined by the relation $r=(x^2+x^{p-2})/(1+x^p)$. Then there is a function $C$ as in Lemma~\ref{lem:contact-moment-identities} with $C\ge0$ on $[0,\infty)$,
$c_1\le0$, and $c_2\ge0$, such that
\begin{equation}\label{eq:contact-mean-bounds}
 \bar v\le\frac{x+x^{p-1}}{1+x^p},\qquad
 \sqrt a\int u^{p-1}-c_1\bar v
 \le(1-c_1)\frac{x+x^{p-1}}{1+x^p}.
\end{equation}
Moreover, we have,
\begin{equation}\label{eq:contact-variance-ratio}
\frac{r-\big[(x+x^{p-1})/(1+x^p)\big]^2}{1-r}=
\begin{cases}
r^2/(1+3r),& n=3,\\
r/2,& n=4,\\
r(3+w)/(4+w),& n=5,\quad w=x^{\frac{2}{3}}+x^{-\frac{2}{3}}-2,\\
r,& n=6 .
\end{cases}
\end{equation}
In particular, for $4\le n\le6$,
\begin{align*}
    \frac{r-\big[(x+x^{p-1})/(1+x^p)\big]^2}{1-r}\ge \frac{r}{p-2}.
\end{align*}
\end{lemma}
\begin{proof}
For $0<x<1$, the unique probability measure $\rho_x$ supported on $\{x,x^{-1}\}$ whose $p$-th moment is one determines masses $1/(1+x^p)$ and $x^p/(1+x^p)$ on
$x$ and $x^{-1}$, respectively. Moreover, its $j$-th moment is therefore $(x^j+x^{p-j})/(1+x^p)$. We choose $x$ so that the second moment
equals $r$, that is,
\[
 r=\frac{x^2+x^{p-2}}{1+x^p}, \qquad\text{or equivalently}\qquad
 \frac{1-r}{1+r}=\frac{1-x^2}{1+x^2}\frac{1-x^{p-2}}{1+x^{p-2}}.
\]
Both factors on the right decrease strictly from one to zero as $x$ increases from zero to one. Hence each $r\in(0,1)$ determines a unique
$x\in(0,1)$, and $x$ increases with $r$.

By the definition of $\rho_x$ and the choice of $x$,
\[
 \int s^2d\rho_x(s)=r,\qquad
 \int s^pd\rho_x(s)=1,\qquad
 \int s^{p-1}d\rho_x(s)=\int sd\rho_x(s)=\frac{x+x^{p-1}}{1+x^p}.
\]
Since $x$ increases with $r$, the first moment satisfies
\[
 \frac{d}{dr}\int sd\rho_x(s)=\frac{1-x^{2p-2}+(p-1)x^{p-2}(1-x^2)}{(1+x^p)^2}\frac{dx}{dr}>0.
\]
If $C(x)=C(x^{-1})=0$, then
\[
 0=\int C(s)d\rho_x(s)=c_0+c_2r+c_p+(c_1-1)\int sd\rho_x(s).
\]
Hence
\begin{equation}\label{eq:reciprocal-contact-mean}
 c_0+c_2r+c_p=(1-c_1)\int sd\rho_x(s)=(1-c_1)\frac{x+x^{p-1}}{1+x^p}.
\end{equation}

In each dimension we choose the coefficients of $C$ so that
\[
 C\ge0 \ \text{on }[0,\infty),\qquad
 C(x)=C'(x)=C(x^{-1})=C'(x^{-1})=0,\qquad
 c_p\le\int sd\rho_x(s).
\]
We now explain how the choice of $C$ gives the bound for $\bar v$.
Suppose that $C\ge0$, $c_1\le0$, $c_2\ge0$, and
$c_p\le\int sd\rho_x(s)$, as we verify below in each dimension.
By \eqref{eq:affine-source-positive}, $1+b\cdot\xi/a>0$. The first term
on the right of \eqref{eq:contact-mass-common} is therefore nonnegative. Besides, the two quadratic terms in the second bracket are also nonnegative, since $I-M\succeq0$, $M_v\succeq0$, and their coefficients have the signs of $c_2$ and $-c_1$, respectively. Dividing the left side of \eqref{eq:contact-mass-common} by
$1+\alpha(p-2)-a^{\frac{p}{2}}c_1>0$ gives
\[
 (1-a^{\frac{p}{2}}c_1)\bar v\le a^{\frac{p}{2}}(c_0+c_2r)+c_p.
\]
To bound the right side, we use \eqref{eq:reciprocal-contact-mean} to derive
\begin{align*}
a^{\frac{p}{2}}(c_0+c_2r)+c_p&=(1-a^{\frac{p}{2}}c_1)\int sd\rho_x(s)
-(1-a^{\frac{p}{2}})\left(\int sd\rho_x(s)-c_p\right)\\
&\le (1-a^{\frac{p}{2}}c_1)\int sd\rho_x(s),
\end{align*}
where the inequality follows from $a\le1$ and
$c_p\le\int sd\rho_x(s)$. Combining the two bounds and dividing by $1-a^{\frac{p}{2}}c_1>0$, we obtain
\[
 \bar v\le\int sd\rho_x(s)=\frac{x+x^{p-1}}{1+x^p}.
\]

For $n=3$, we have $p=6$ and $(x+x^{-1})^2=3+1/r$. In terms of $x$ and $r$, the polynomial in \cite[(6.30)--(6.31)]{WYY} is
\[
 C(s)=\frac{(s-x)^2(s-x^{-1})^2}{2(2+3r)(x+x^{-1})}\left[(3+7r)s^2+2(1+4r)(x+x^{-1})s+\frac{1+6r+13r^2}{r}\right].
\]
The quadratic factor is positive for $s\ge0$, so $C\ge0$ on $[0,\infty)$ and $C$ has double zeros at $x$ and $x^{-1}$.
Expanding gives $C(s)=c_0+c_1s+c_2s^2+c_ps^6-s^5$, where
\[
\begin{aligned}
 c_0&=\frac{1+6r+13r^2}{2r(2+3r)(x+x^{-1})},
 & c_1&=-\frac{1+5r+9r^2}{r(2+3r)}<0,\\
 c_2&=\frac{(1+4r)(1+3r+6r^2)}{2r^2(2+3r)(x+x^{-1})}>0,
 & c_p&=\frac{3+7r}{2(2+3r)(x+x^{-1})}.
\end{aligned}
\]
Since $0<r<1$, we have $3+7r\le 2(2+3r)$ and hence
\[
 c_p\le\frac{1}{x+x^{-1}}
 \le\frac{1+r}{x+x^{-1}}
 =\frac{x+x^5}{1+x^6}
 =\int sd\rho_x(s).
\]

For $n=4$, we have $p=4$. We choose the nonnegative quartic function with double zeros at $x,x^{-1}$ and coefficient $-1$ at $s^3$, namely
\[
 C(s)=\frac{(s-x)^2(s-x^{-1})^2}{2(x+x^{-1})}.
\]
Expanding gives
\[
 c_0=c_p=\frac{1}{2(x+x^{-1})},\qquad
 c_1=-1,\qquad c_2=\frac{x+x^{-1}}2+\frac{1}{x+x^{-1}}.
\]
Since $(x+x^{-1})^2=2+2/r$ and $\int sd\rho_x(s)=r(x+x^{-1})/2$, it follows that
\[
 c_p=\frac{1}{2(1+r)}\int sd\rho_x(s)\le\int sd\rho_x(s).
\]

For $n=5$, we have $p=10/3$. We first choose $c_p$ so that
\[
 \int_x^{x^{-1}}(s-x)(x^{-1}-s)C'''(s)ds=0,
\]
which gives
\[
 c_p=\frac{p-3}{p}\frac{\displaystyle\int_x^{x^{-1}}(s-x)(x^{-1}-s)s^{p-4}ds}{\displaystyle\int_x^{x^{-1}}(s-x)(x^{-1}-s)s^{p-3}ds}.
\]
We then determine $c_1,c_2$ from $C'(x)=C'(x^{-1})=0$ and $c_0$ from $C(x)=0$. Explicitly,
\[
 \begin{aligned}
 c_1+2c_2s&=(p-1)s^{p-2}-pc_ps^{p-1}\qquad(s=x,x^{-1}),\\
 c_0&=x^{p-1}-c_px^p-c_1x-c_2x^2.
 \end{aligned}
\]
The remaining condition $C(x^{-1})=0$ now follows by integrating twice by parts:
\[
 0=\int_x^{x^{-1}}(s-x)(x^{-1}-s)C'''(s)ds=(x^{-1}-x)\bigl[C'(x)+C'(x^{-1})\bigr]-2\bigl[C(x^{-1})-C(x)\bigr]=-2C(x^{-1}).
\]
Thus the polynomial
\[
 C(s^3)=c_0+c_1s^3+c_2s^6-s^7+c_ps^{10}
\]
has double zeros at $x^{\frac{1}{3}}$ and $x^{-\frac{1}{3}}$. Since $c_p>0$, Descartes' rule of signs forces $c_0>0$, $c_1<0$, and $c_2>0$.
These two double zeros account for all its positive roots, so $C\ge0$ on $[0,\infty)$.

To estimate $c_p$, substitute $s=(1-t)x+t/x\ge t/x$ in its defining integrals. Since $p-4<0<p-3$, we obtain
\[
 c_p\le\frac{p-3}{p}x\frac{\displaystyle\int_0^1t^{p-3}(1-t)dt}{\displaystyle\int_0^1t^{p-2}(1-t)dt}
 =\frac{p-3}{p-2}x=\frac{x}{4}\le\int sd\rho_x(s).
\]

For $n=6$, we have $p-1=2$. Taking $c_2=1$ and
$c_0=c_1=c_p=0$ gives $C\equiv0$.

These choices give $\bar v\le\int sd\rho_x(s)$ by the preceding argument. For the second inequality in \eqref{eq:contact-mean-bounds},
we use \eqref{eq:reciprocal-contact-mean} and $c_1\le0$ to obtain
\[
 c_0+c_1\bar v+c_2r=\int sd\rho_x(s)-c_p+c_1\left(\bar v-\int sd\rho_x(s)\right)\ge0.
\]
Therefore, integrating $C(v)\ge0$ and using $a\le1$ give
\begin{align*}
\sqrt a\int u^{p-1}-c_1\bar v\le a^{\frac{p}{2}}(c_0+c_1\bar v+c_2r)+c_p-c_1\bar v\le c_0+c_2r+c_p=(1-c_1)\int sd\rho_x(s).
\end{align*}

Finally, the variance of $\rho_x$ satisfies
\[
 \frac{r-\bigl(\int sd\rho_x(s)\bigr)^2}{1-r}
 =\frac{x^{p-2}(1-x^2)}{(1+x^p)(1-x^{p-2})}=
 \begin{cases}
  r^2/(1+3r),&n=3,\\
  r/2,&n=4,\\
  r(3+w)/(4+w),&n=5,\\
  r,&n=6.
 \end{cases}
\]
Here in dimension five $w=x^{\frac{2}{3}}+x^{-\frac{2}{3}}-2\ge0$, so that
\[
 r=\frac1{1+3w+w^2},\qquad
 \int sd\rho_x(s)=\frac{r(2+w)}{\sqrt{4+w}},\qquad
 \frac{r(3+w)}{4+w}\ge\frac{3r}{4}.
\]
Immediately, the left side of \eqref{eq:contact-variance-ratio} is no less than $r/(p-2)$ for $4\le n\le6$.
\end{proof}

\begin{remark}\label{rem:double-contact}
From the proof of Lemma~\ref{lem:reciprocal-contact-means}, the function $C$ there vanishes to second order at the two points $x$ and $x^{-1}$. Such a function exists only when $n\le6$. Indeed, by Descartes' rule of signs for sums of real powers, the number of positive zeros of $c_0+c_1s+c_2s^2+c_ps^p-s^{p-1}$, counted with multiplicity, is at most the number of sign changes in the sequence of its coefficients, arranged in the order of increasing exponents. For $n\le5$ this order is $0<1<2<p-1<p$, and four sign changes can occur. For $n=6$ we have $p-1=2$, and $C$ vanishes identically. For $n\ge7$ the order is $0<1<p-1<2<p$, so that the coefficient $-1$ stands between $c_1$ and $c_2$. If the function is nonnegative on $[0,\infty)$ and $c_p\ge0$, then $c_0\ge0$, at most two sign changes occur, and there is at most one positive zero.

In dimensions $n\ge7$ we shall therefore use the function $R$ defined in Proposition~\ref{prop:global-positive-source-mean}, which vanishes to second order at a single point, and the estimate \eqref{eq:contact-mean-bounds} is replaced by the weaker bound $\bar v\le r$. As a consequence, the quotient $\frac{r-\bar v^2}{1-r}$, which is at least $\frac{r}{p-2}$ for $4\le n\le6$ by \eqref{eq:contact-mean-bounds} and \eqref{eq:contact-variance-ratio}, is only bounded from below by $r$. The upper bound for $r$ which follows from the spectral gap, as in Lemma~\ref{lem:low-contact-second-eigenvalue}, then loses the factor $p-2$ and has no content in high dimensions. It should be noted that the same threshold $p\ge3$ also occurs in \cite[Lemma~2.6]{WYY}.
\end{remark}

We now turn to the lower bound for \eqref{defect-r-0}, which requires upper bounds for the largest eigenvalue of $M$. The first estimate of the next lemma is obtained by testing in a principal direction of $M$ and rescaling the coordinate in this direction; it gives an inequality which must hold for every $0\le y\le\lambda_1(M)$. Hence, if this inequality fails for some $y$, then $\lambda_1(M)<y$. The second estimate is obtained in the same way from the first two principal directions, and it bounds $\lambda_1(M)+\lambda_2(M)$.

\begin{lemma}\label{lem:coordinate-moments}
If $3\le n\le6$, then for every $0\le y\le\lambda_1(M)$,
\begin{equation}\label{eq:compact-low-hemispheres}
\frac12\sum_{\pm}
\left[\left(\frac{1+\sqrt y}{2}\right)^{\frac{p}{2}}+\left(\frac{1-\sqrt y}{2}\right)^{\frac{p}{2}}
\mathbin{\pm}\frac{|4-p|}{8}y(1-y)\right]^{\frac{2}{p}}\le 1-(1-\alpha-\beta/4)r .
\end{equation}
If $4\le n\le8$, then
\begin{equation}\label{eq:compact-low-orthants}
\binom{p/2}{2}\bigl(\lambda_1(M)+\lambda_2(M)\bigr)
+\binom{p/2}{4}\bigl(\lambda_1(M)+\lambda_2(M)\bigr)^2\le
\frac{3^{\frac{p}{2}-1}-1}{3^{1-\frac{2}{p}}-1}\left[\frac{1-(1-\alpha-\beta/2)r}{\alpha}-1\right].
\end{equation}
\end{lemma}

\begin{proof}
For every Lipschitz function $\phi$, the identity
\[
 |\nabla(u\phi)|^2=\nabla u\cdot\nabla(u\phi^2)+u^2|\nabla\phi|^2
\]
allows us to use $u\phi^2$ as a test function in
\eqref{eq:critical-equation} and $u\phi$ in
\eqref{eq:ordinary-sobolev}. We obtain
\begin{equation}\label{eq:compact-low-localization}
 \alpha\left(\int|\phi|^pu^p\right)^{\frac{2}{p}}\le \int(a+b\cdot\xi)\phi^2u^p-(1-\alpha)\int\phi^2u^2+\beta\int|\nabla\phi|^2u^2 .
\end{equation}
We apply \eqref{eq:compact-low-localization} to each $\phi_j$ with $\sum_j\phi_j^2=1$ and sum over $j$.
In view of $\int u^p=1$, $\int\xi u^p=0$ and $\int u^2=ar$, this gives
\begin{equation}\label{eq:coordinate-partition}
\alpha\sum_j\left(\int|\phi_j|^pu^p\right)^{\frac{2}{p}}\le a\bigl[1-(1-\alpha)r\bigr]+\beta\int\left(\sum_j|\nabla\phi_j|^2\right)u^2 .
\end{equation}

For \eqref{eq:compact-low-hemispheres} choose a unit eigenvector $e$ corresponding to $\lambda_1(M)$ and put $x=\sqrt{y/\lambda_1(M)}e\cdot\xi$ for $0\le y\le\lambda_1(M)$. By the choice of $e$,
\[
 \int xu^p=0,\qquad \int x^2u^p=y,\qquad
 |\nabla x|^2=\frac{y}{\lambda_1(M)}-x^2\le1-x^2 .
\]
We take the two functions $\sqrt{(1\pm x)/2}$ in \eqref{eq:coordinate-partition}. Since
\[
\sum_\pm\frac{1\pm x}{2}=1,\qquad
\sum_\pm\left|\nabla\sqrt{\frac{1\pm x}{2}}\right|^2
=\frac{|\nabla x|^2}{4(1-x^2)}\le\frac14 \quad\text{a.e.}
\]
it follows from $a\le1$ that
\[
 \alpha\sum_\pm
 \left[\int\left(\frac{1\pm x}{2}\right)^{\frac{p}{2}}u^p\right]^{\frac{2}{p}}
 \le 1-(1-\alpha-\beta/4)r .
\]

Consider first the sum of the two integrals on the left.
By the binomial theorem,
\[
 \frac{(1+x)^{\frac{p}{2}}+(1-x)^{\frac{p}{2}}}{2}=\sum_{k=0}^{\infty}\binom{p/2}{2k}x^{2k}.
\]
Here $p/2=3$ if $n=3$ and $3/2\le p/2\le2$ if $4\le n\le6$.
In either case $\binom{p/2}{2k}\ge0$, so we may integrate the series term by term against $u^p$ and use
$\int x^{2k}u^p\ge(\int x^2u^p)^k=y^k$ for $k\ge1$.

We thus obtain
\[
\int\left[\left(\frac{1+x}{2}\right)^{\frac{p}{2}}+\left(\frac{1-x}{2}\right)^{\frac{p}{2}}\right]u^p\ge\left(\frac{1+\sqrt y}{2}\right)^{\frac{p}{2}}+\left(\frac{1-\sqrt y}{2}\right)^{\frac{p}{2}}.
\]
For the odd terms, first observe that
\[
 0\le\int(1\mp x)(x\pm y)^2u^p=y(1-y)\mp\int x^3u^p .
\]
For every $k\ge1$, it follows that
\[
 \left|\int x^{2k+1}u^p\right|\le\left|\int x^3u^p\right|+(k-1)\int x^2(1-x^2)u^p
 \le ky(1-y),
\]
where we used $\int x^4u^p\ge y^2$ in the last inequality.
Since $\int xu^p=0$, the odd terms therefore give
\[
 \left|\int\left[\left(\frac{1+x}{2}\right)^{\frac{p}{2}}
 -\left(\frac{1-x}{2}\right)^{\frac{p}{2}}\right]u^p\right|
 \le 2^{1-\frac{p}{2}}y(1-y)\sum_{k\ge1}k\left|\binom{p/2}{2k+1}\right|=\frac{|4-p|}{8}y(1-y).
\]
In the last inequality, we use the following fact: for $k\ge1$, the coefficients $\binom{p/2}{2k+1}$ are nonnegative when $p/2=3$ and nonpositive when $3/2\le p/2\le2$. Hence
\[
\begin{aligned}
 2^{1-\frac{p}{2}}\sum_{k=1}^{\infty}k\left|\binom{p/2}{2k+1}\right|
 &=2^{1-\frac{p}{2}}\left|\sum_{k=1}^{\infty}k\binom{p/2}{2k+1}\right|=2^{1-\frac{p}{2}}\left|
 \left.\frac14\left(t\frac{d}{dt}-1\right)
 \bigl[(1+t)^{\frac{p}{2}}-(1-t)^{\frac{p}{2}}\bigr]\right|_{t=1}
 \right|\\
 &=2^{1-\frac{p}{2}}2^{\frac{p}{2}-3}\left|\frac p2-2\right|
 =\frac{|4-p|}{8}.
\end{aligned}
\]

For $s>d\ge0$, we have
\[
\begin{aligned}
 \partial_s\bigl[(s+d)^{\frac{2}{p}}+(s-d)^{\frac{2}{p}}\bigr]
 &=\frac2p\bigl[(s+d)^{\frac{2}{p}-1}+(s-d)^{\frac{2}{p}-1}\bigr]>0,\\
 \partial_d\bigl[(s+d)^{\frac{2}{p}}+(s-d)^{\frac{2}{p}}\bigr]
 &=\frac2p\bigl[(s+d)^{\frac{2}{p}-1}-(s-d)^{\frac{2}{p}-1}\bigr]\le0 .
\end{aligned}
\]
Taking $s$ to be the sum of the two integrals and $d$ their absolute difference, we use the lower bound for $s$, the upper bound for $d$, and $\alpha 2^{-\frac{2}{p}}=1/2$ to obtain
\[
\begin{aligned}
 &\frac12\sum_\pm
 \left[
 \left(\frac{1+\sqrt y}{2}\right)^{\frac{p}{2}}+\left(\frac{1-\sqrt y}{2}\right)^{\frac{p}{2}}\mathbin{\pm}\frac{|4-p|}{8}y(1-y)\right]^{\frac{2}{p}}\\
 &\qquad\le
 \alpha\sum_\pm\left[\int\left(\frac{1\pm x}{2}\right)^{\frac{p}{2}}u^p\right]^{\frac{2}{p}}\le 1-(1-\alpha-\beta/4)r .
\end{aligned}
\]
This proves \eqref{eq:compact-low-hemispheres}.

To prove \eqref{eq:compact-low-orthants}, let
$x_i=e_i\cdot\xi$, where $e_1,e_2$ are orthonormal eigenvectors for
$\lambda_1(M),\lambda_2(M)$. Recall that the identities
\begin{align*}
 \int x_i u^p=0,\qquad \int x_1x_2u^p=e_1^{\mathsf T}Me_2=0
\end{align*}
give, for every $\sigma,\tau\in\{-1,1\}$,
\[
 \int(1+\sigma x_1)(1+\tau x_2)u^p=1 .
\]
Now we apply \eqref{eq:coordinate-partition} to the functions $\sqrt{(1+\sigma x_1)(1+\tau x_2)}/2, \sigma,\tau\in\{-1,1\}$. Direct calculation shows that
\begin{align*}
\sum_{\sigma,\tau=\pm1}\left|\nabla\frac{\sqrt{(1+\sigma x_1)(1+\tau x_2)}}{2}\right|^2 =\frac{|\nabla x_1|^2}{4(1-x_1^2)}+\frac{|\nabla x_2|^2}{4(1-x_2^2)} =\frac12 \quad\text{a.e.}
\end{align*}
Since $x_1^2+x_2^2\le1$, each product satisfies
\[
 0\le(1+\sigma x_1)(1+\tau x_2)\le(1+1/\sqrt2)^2<3 .
\]
So Jensen's inequality and the pointwise upper bound
give
\[
 1\le\int\bigl[(1+\sigma x_1)(1+\tau x_2)\bigr]^{\frac{p}{2}}u^p
 \le3^{\frac{p}{2}-1}.
\]
By concavity of $t^{\frac{2}{p}}$,
\[
 t^{\frac{2}{p}}\ge 1+\frac{3^{1-\frac{2}{p}}-1}{3^{\frac{p}{2}-1}-1}(t-1),\qquad 1\le t\le 3^{\frac{p}{2}-1}.
\]
Applying this inequality with
$t=\int[(1+\sigma x_1)(1+\tau x_2)]^{\frac{p}{2}}u^p$ for each choice of $\sigma,\tau\in\{-1,1\}$, and using \eqref{eq:coordinate-partition}
with $a\le1$, we obtain
\[
\begin{aligned}
 \frac{1-(1-\alpha-\beta/2)r}{\alpha}
 &\ge \frac14\sum_{\sigma,\tau=\pm1}
 \left(\int\bigl[(1+\sigma x_1)(1+\tau x_2)\bigr]^{\frac{p}{2}}u^p
 \right)^{\frac{2}{p}}\\
 &\ge 1+\frac{3^{1-\frac{2}{p}}-1}{3^{\frac{p}{2}-1}-1}
 \left[
 \int\prod_{i=1}^2
 \frac{(1+x_i)^{\frac{p}{2}}+(1-x_i)^{\frac{p}{2}}}{2}u^p-1
 \right].
\end{aligned}
\]
For $4\le n\le8$, we have $4/3\le p/2\le2$. Thus all even binomial coefficients are nonnegative, and
$\binom{p/2}{2}^{\!2}\ge2\binom{p/2}{4}$ because
$(p/2)^2+p/2-3\ge0$. Thus we keep the terms of degrees two and four and drop all others, which gives
\begin{align*}
\prod_{i=1}^2\frac{(1+x_i)^{\frac{p}{2}}+(1-x_i)^{\frac{p}{2}}}{2}\ge 1+\binom{p/2}{2}(x_1^2+x_2^2)+\binom{p/2}{4}(x_1^2+x_2^2)^2.
\end{align*}
Finally,
\begin{align*}
\int(x_1^2+x_2^2)u^p=\lambda_1(M)+\lambda_2(M),\qquad
\int(x_1^2+x_2^2)^2u^p\ge\bigl(\lambda_1(M)+\lambda_2(M)\bigr)^2.
\end{align*}
Substituting these two estimates into the preceding integral bound proves \eqref{eq:compact-low-orthants}.
\end{proof}

\subsection{Spherical harmonics and rigidity}

In this subsection we expand $v$ in terms of spherical harmonics and apply the averaged dual Sobolev inequality to bound the defect \eqref{defect-r-0} from above in terms of $r$. The first harmonic of $v$ is controlled separately, and the resulting upper bound is then compared with the lower bound to prove Proposition~\ref{prop:liouville-three-through-six}.

Write $\Pi_j$ for the orthogonal projection onto the degree-$j$ spherical harmonics, with eigenvalue $\lambda_j=j(j+n-1)$ for $-\Delta$. Thus $\|\Pi_1 v\|_2^2=(n+1)|\int\xi v|^2$.
In the following lemma, we extend the cancellation between the first two harmonics that appears in the proof of \cite[(6.41)]{WYY} in dimension three.

\begin{lemma}\label{lem:adjacent-sharp-product}
If $n\ge3$ and $f\in H^1(\Sn)$ has mean zero, then
\begin{equation}\label{eq:adjacent-sharp-product}
\begin{aligned}
\left|\int\xi\bigl(|\nabla f|^2-(n+1)f^2\bigr)\right|^2
\le\frac{36}{35}\bigl(\|\nabla f\|_2^2-n\|f\|_2^2\bigr)\bigl(\|\nabla f\|_2^2-2(n+1)\|f\|_2^2+
(n+2)\|\Pi_1 f\|_2^2\bigr).
\end{aligned}
\end{equation}
\end{lemma}

\begin{proof}
We fix a unit vector $e$. To prove \eqref{eq:adjacent-sharp-product}, it suffices to bound $\int(e\cdot\xi)\bigl(|\nabla f|^2-(n+1)f^2\bigr)$. Note that every spherical harmonic of degree $j$ is a  sum of orthogonal functions in $L^2$ sense:
\begin{align*}
Y=C^{(k+\frac{n-1}{2})}_{j-k}(e\cdot\xi)h\bigl(\xi-(e\cdot\xi)e\bigr),\qquad 0\le k\le j,
\end{align*}
where $C^{(k+\frac{n-1}{2})}_{j-k}$ is a Gegenbauer polynomial of $e\cdot \xi$ and the factor $h$ runs through an orthonormal basis of the homogeneous harmonic polynomials of degree $k$ on the space $e^\perp$. By the recurrence for Gegenbauer polynomials, we have $(e\cdot\xi)Y=Y_++Y_-$, where
\begin{align*}
Y_+=\frac{j-k+1}{2j+n-1}C^{(k+\frac{n-1}{2})}_{j-k+1}(e\cdot\xi)h\bigl(\xi-(e\cdot\xi)e\bigr),\qquad
Y_-=\frac{j+k+n-2}{2j+n-1}C^{(k+\frac{n-1}{2})}_{j-k-1}(e\cdot\xi)h\bigl(\xi-(e\cdot\xi)e\bigr)
\end{align*}
are harmonics of degrees $j+1$ and $j-1$. The orthogonality between Gegenbauer polynomials give
\begin{align*}
\frac{\|Y_+\|_2^2}{\|Y\|_2^2}=\frac{(j-k+1)(j+k+n-1)}{(2j+n-1)(2j+n+1)}\le\frac{(j+1)(j+n-1)}{(2j+n-1)(2j+n+1)}\le\frac14 .
\end{align*}
Since $Y_\pm$ carry the same factor $h$ as $Y$, the functions $Y_+$ obtained from different $k$ and $h$ are again mutually orthogonal. Consequently, $\int(e\cdot\xi)(\Pi_if)(\Pi_jf)=0$ unless $|i-j|=1$, and
\begin{align*}
\left|\int(e\cdot\xi)(\Pi_jf)(\Pi_{j+1}f)\right|\le\frac12\|\Pi_jf\|_2\|\Pi_{j+1}f\|_2.
\end{align*}
Integrating by parts and using $-\Delta(e\cdot\xi)=n(e\cdot\xi)$, we get
\begin{align*} \int(e\cdot\xi)\bigl[\nabla\Pi_jf\cdot\nabla\Pi_{j+1}f-(n+1)(\Pi_jf)(\Pi_{j+1}f)\bigr]=(j-1)(j+n+1)\int(e\cdot\xi)(\Pi_jf)(\Pi_{j+1}f).
\end{align*}
Since $\Pi_0f=0$ and the right side vanishes for $j=1$, it follows that
\[
 \left|\int(e\cdot\xi)\bigl(|\nabla f|^2-(n+1)f^2\bigr)\right|\le\sum_{j\ge2}(j-1)(j+n+1)\|\Pi_jf\|_2\|\Pi_{j+1}f\|_2 .
\]
For $j\ge2$ we have $\lambda_j-n=(j-1)(j+n)$ and $\lambda_{j+1}-2n-2=(j-1)(j+n+2)$, hence
\[
(j-1)^2(j+n+1)^2=\left(1+\frac{1}{(j+n)(j+n+2)}\right)(\lambda_j-n)(\lambda_{j+1}-2n-2)\le\frac{36}{35}(\lambda_j-n)(\lambda_{j+1}-2n-2).
\]
The Cauchy--Schwarz inequality therefore gives
\[
\left|\int(e\cdot\xi)\bigl(|\nabla f|^2-(n+1)f^2\bigr)\right|^2\le\frac{36}{35}
\left(\sum_{j\ge2}(\lambda_j-n)\|\Pi_jf\|_2^2\right)
\left(\sum_{j\ge3}(\lambda_j-2n-2)\|\Pi_jf\|_2^2\right).
\]
Since $\lambda_1=n$ and $\lambda_2=2n+2$, the two sums are the two factors on the right of \eqref{eq:adjacent-sharp-product}. Taking the supremum over $e$ proves \eqref{eq:adjacent-sharp-product}.
\end{proof}

As in \cite[(6.19)]{WYY}, we now average the dual Sobolev inequality over the sphere, which gives the resulting dual operator with $\vartheta=\arccos(\xi\cdot\zeta)$
\[
 (\mathcal T_n f)(\xi)=
 \frac{n\Gamma(n/2)}{4\sqrt\pi\Gamma((n+1)/2)}
 \int_{\Sn}\frac{\sin\vartheta+(\pi-\vartheta)\cos\vartheta}
 {|\xi-\zeta|^{n-2}}f(\zeta)d\sigma(\zeta).
\]
Denote its eigenvalue on degree $j$ by $w_{n,j}$ and the zonal harmonic normalized to one at the pole by $Z_{n,j}$.

\begin{lemma}\label{lem:common-inverse-covariance}
For $n\ge3$, we have
\[
 \langle u^{p-1},\mathcal T_n u^{p-1}\rangle\le\alpha\left[\frac2\pi+\left(1-\frac2\pi\right)\tr(M^2)\right]^{\frac{2}{n}}.
\]
All the eigenvalues $w_{n,j}$ are positive, and given by
\[
 w_{n,j}=\frac{n}{2^{1+\frac{n}{2}}\pi}\int_{-1}^1(1+t)^{\frac{n-2}{2}}[\sqrt{1-t^2}+t(\pi-\arccos t)]Z_{n,j}(t)dt .
\]
\end{lemma}
\begin{proof}
For a coordinate $\xi_i=e_i\cdot\xi$, centering gives
$\int \xi_{i,+}u^p=\int \xi_{i,-}u^p=\tfrac12\int |\xi_i|u^p$. Applying the interpolation inequality and summing over the two signs give
\[
 \sum_\pm\|\xi_{i,\pm} u^{p-1}\|_{\frac{2n}{n+2}}^2
 \le\alpha\left(\int |\xi_i|u^p\right)^{\frac{4}{n}}(e_i^{\mathsf T}Me_i)^{1-\frac{2}{n}}.
\]
The inverse of $1-\frac{4}{n(n-2)}\Delta$ has kernel $\frac n4 B(\frac{n}{2},\frac{1}{2})|\xi-\zeta|^{2-n}$, where $B$ is the beta
function.
We now apply the dual of \eqref{eq:ordinary-sobolev} to $\xi_{i,\pm} u^{p-1}$, and integrate in $e$:
\begin{align*}
\frac n4B\Bigl(\frac n2,\frac12\Bigr)&\iint_{\Sn\times\Sn}
\frac{\sum_\pm(e_i\cdot\xi)_\pm(e_i\cdot\zeta)_\pm}{|\xi-\zeta|^{n-2}}u^{p-1}(\xi)u^{p-1}(\zeta)d\sigma(\xi)d\sigma(\zeta)\\
&\le\sum_\pm\|\xi_{i,\pm} u^{p-1}\|_{\frac{2n}{n+2}}^2\le\alpha\Bigl(\int|\xi_i|u^p\Bigr)^{\frac{4}{n}}(e_i^{\mathsf T}Me_i)^{1-\frac{2}{n}}.
\end{align*}
Direct calculation yields
\begin{align*}
(n+1)\int_{\Sn}\sum_\pm(e_i\cdot\xi)_\pm(e_i\cdot\zeta)_\pm d\sigma(e_i)=\frac{\sin\vartheta+(\pi-\vartheta)\cos\vartheta}{\pi}.
\end{align*}

Since $\frac n4B(\frac n2,\frac12)\cdot\frac1\pi=\frac{n\Gamma(n/2)}{4\sqrt\pi\Gamma((n+1)/2)}$, the left side becomes $\langle u^{p-1},\mathcal T_nu^{p-1}\rangle$, and integrating over $e_i$ yields
\[
\langle u^{p-1},\mathcal T_nu^{p-1}\rangle \le\alpha (n+1)\int_{\Sn}\Bigl(\int|\xi_i|u^p\Bigr)^{\frac{4}{n}}(e_i^{\mathsf T}Me_i)^{1-\frac{2}{n}}d\sigma(e_i).
\]
By $(n+1)\int e_i^{\mathsf T}Me_id\sigma(e_i)=1$, H\"older's inequality now gives
\[
 \langle u^{p-1},\mathcal T_n u^{p-1}\rangle
\le\alpha\left[(n+1)\int_{\Sn}\left(\int|\xi_i|u^p\right)^2d\sigma(e_i)\right]^{\frac{2}{n}}.
\]
To evaluate the last integral we use
\begin{align*}
 (n+1)\int_{\Sn}|e_i\cdot\xi||e_i\cdot\zeta| d\sigma(e_i)=\frac2\pi\left[\sqrt{1-t^2}+t\arcsin t\right], \qquad t=\xi\cdot\zeta .
\end{align*}
As a function of $t^2$, the right side is convex and lies below the chord
$\frac{2}{\pi}+\left(1-\frac{2}{\pi}\right)t^2$. Integrating against
$u(\xi)^p u(\zeta)^p$ gives the desired estimate, since
\[
\iint (\xi\cdot\zeta)^2u(\xi)^pu(\zeta)^pd\sigma(\xi)d\sigma(\zeta)=\tr(M^2).
\]

It remains to check positivity. Write $A(t)=\sqrt{1-t^2}+t(\pi-\arccos t)$. From $A'(t)=\pi/2+\arcsin t$ we see that the expansions of $A(t)-1$ and $(1-t)^{-\frac{n-2}{2}}$ at $t=0$ have nonnegative coefficients. Each $(\xi\cdot\zeta)^j$ is a positive semidefinite kernel by the tensor product formula. Hence the kernel
\[
 (1-t)^{-\frac{n-2}{2}}\bigl(A(t)-1\bigr),\qquad t=\xi\cdot\zeta,
\]
is positive semidefinite as well, by multiplication of the two series and passage to the Abel limit at $t=\pm1$. The part of the kernel coming from the constant term of $A$ is, up to a factor, the kernel of $\bigl(1-\frac{4\Delta}{n(n-2)}\bigr)^{-1}$. Thus
\[
 \mathcal T_n\succeq\frac1\pi\left(1-\frac{4\Delta}{n(n-2)}\right)^{-1},
\]
so all the eigenvalues of $\mathcal T_n$ are positive. Applying the Funk--Hecke formula with $t=\xi\cdot\zeta$ gives the stated expression for $w_{n,j}$.
\end{proof}

In particular, integration by parts at degree zero gives
\begin{equation}\label{eq:constant-inverse-weight}
 w_{n,0}=\frac{n-2}{n+2}+
 \frac{4(n+1)}{(n+2)^2}\frac{B((n+1)/2,1/2)}{\pi}.
\end{equation}
Since $\langle\sqrt a u^{p-1},v\rangle=1$, completing the square gives, for every real $\mu$,
\begin{align*}
\frac a\alpha\langle u^{p-1},\mathcal T_n u^{p-1}\rangle
=2\mu-\mu^2\sum_{j\ge0}\frac\alpha{w_{n,j}}\|\Pi_j v\|_2^2+\sum_{j\ge0}\frac{w_{n,j}}\alpha\left\|\sqrt a\Pi_j(u^{p-1})-\frac{\mu\alpha}{w_{n,j}}\Pi_jv\right\|_2^2 .
\end{align*}
Lemma~\ref{lem:common-inverse-covariance} and $a\le1$ bound the left side by $\bigl[\frac2\pi+(1-\frac2\pi)\tr(M^2)\bigr]^{\frac{2}{n}}$. We keep only the constant mode in the sum of squares. In the other sum we use $\sum_{j\ge0}(1+\beta\lambda_j)\|\Pi_jv\|_2^2=1$ to write $\sum_{j\ge0}\frac{\alpha}{w_{n,j}}\|\Pi_jv\|_2^2=1+\sum_{j\ge0}\bigl(\frac{\alpha}{w_{n,j}}-1-\beta\lambda_j\bigr)\|\Pi_jv\|_2^2$. It follows that
\begin{equation}\label{eq:low-projected-inverse}
\begin{aligned}
\left[\frac2\pi+\left(1-\frac2\pi\right)\tr(M^2)\right]^{\frac{2}{n}}
\ge 2\mu-\mu^2\left[1+\sum_{j\ge0}
\left(\frac\alpha{w_{n,j}}-1-\beta\lambda_j\right)\|\Pi_jv\|_2^2\right]+\frac{w_{n,0}}\alpha\left[\sqrt a\int u^{p-1}-\frac{\mu\alpha}{w_{n,0}}\bar v\right]^2 .
\end{aligned}
\end{equation}

To estimate the sum in \eqref{eq:low-projected-inverse} we compare $\alpha/w_{n,j}-\beta\lambda_j$ in different degrees. The maximum occurs at degree zero. For $j\ge2$ we shall bound these numbers by the value at degree one or two.

\begin{lemma}\label{lem:low-spectral-order}
Let $3\le n\le6$, and let $k=1$ if $n=3,4$ and $k=2$ if $n=5,6$. Then
\[
 \frac\alpha{w_{n,0}}>\max\left\{1,\frac\alpha{w_{n,1}}-\beta\lambda_1\right\},\qquad
 \frac\alpha{w_{n,1}}-\beta\lambda_1>\frac\alpha{w_{n,2}}-\beta\lambda_2,
\]
and
\[
 \frac\alpha{w_{n,j}}-\beta\lambda_j\le\frac\alpha{w_{n,k}}-\beta\lambda_k\qquad\text{for all }j\ge2 .
\]
Moreover, $0<\alpha/w_{n,k}-\beta\lambda_k<1$ for $n=3,4$, and $\alpha/w_{n,k}-\beta\lambda_k>1$ for $n=5,6$.
\end{lemma}
\begin{proof}
In dimension three, the multipliers in \cite[(6.20)--(6.22)]{WYY} are $w_{3,j}/\alpha$, and the bounds proved there give
\[
\frac{\alpha}{w_{3,0}}>1>\frac{\alpha}{w_{3,1}}-3\beta>0>\frac{\alpha}{w_{3,j}}-\beta\lambda_j,
\qquad j\ge2.
\]
This proves the assertion for $n=3$, as $\lambda_1=3$ and $\lambda_2=8$.

We turn to $4\le n\le6$. To compute $w_{n,j}$ we use $\alpha/\beta=n(n-2)/4$ and write the Laplacian on functions of $t=\xi\cdot\zeta$ as $(1-t^2)\frac{d^2}{dt^2}-nt\frac{d}{dt}$. For a function $g$ of $t$ we find
\[
\left(\frac\alpha\beta-\Delta\right)\big[(1-t)^{-\frac{n-2}{2}}g(t)\big]=(1-t)^{-\frac{n-2}{2}}
\big[-(1-t^2)g''+(2t-n+2)g'\big],\qquad t<1.
\]
Suppose $g$ is bounded and twice continuously differentiable on $(-1,1)$ with $g(t)\to0$, $(1-t)g'(t)\to0$ at $t=1$ and $(1+t)^{\frac n2}g'(t)\to0$ at $t=-1$. We integrate the identity against $(1-t^2)^{\frac{n-2}{2}}Z_{n,j}(t)$ on $(-1,1)$. Integrating by parts twice and using the symmetry of the Laplacian for the weight $(1-t^2)^{\frac{n-2}{2}}$ and $-\Delta Z_{n,j}=\lambda_jZ_{n,j}$, we get
\begin{equation}\label{eq:radial-parts}
\left(\lambda_j+\frac\alpha\beta\right)\int_{-1}^1(1+t)^{\frac{n-2}{2}}g(t)Z_{n,j}(t)dt=\int_{-1}^1(1+t)^{\frac{n-2}{2}}\big[-(1-t^2)g''+(2t-n+2)g'\big]Z_{n,j}(t)dt .
\end{equation}
The boundary terms come from evaluating the expression
\[
 (1+t)^{\frac n2}\Big[\Big(\frac{n-2}{2}g+(1-t)g'\Big)Z_{n,j}-(1-t)gZ_{n,j}'\Big],
\]
at $t=\pm1$, where it vanishes by our assumptions on $g$.

We now write the angular factor in the expression for $w_{n,j}$ in Lemma~\ref{lem:common-inverse-covariance} as
\[
 \sqrt{1-t^2}+t(\pi-\arccos t)=\pi-\pi(1-t)+\big(\sqrt{1-t^2}-t\arccos t\big),
\]
and treat the three terms on the right hand side separately.

For the first term, we apply the Funk--Hecke formula to the kernel $\frac n4B(\frac n2,\frac12)|\xi-\zeta|^{2-n}$ of $(1-\frac{4}{n(n-2)}\Delta)^{-1}$. The eigenvalue of this operator on degree $j$ is
\[
 \frac{n}{2^{1+\frac n2}}\int_{-1}^1(1+t)^{\frac{n-2}{2}}Z_{n,j}(t)dt=\frac{\alpha/\beta}{\lambda_j+\alpha/\beta}.
\]
For the second term, the function $g(t)=1-t$ satisfies the assumptions above, and $-(1-t^2)g''+(2t-n+2)g'=n-4+2(1-t)$. Hence \eqref{eq:radial-parts} gives
\[
 \left(\lambda_j+\frac\alpha\beta-2\right)\int_{-1}^1(1+t)^{\frac{n-2}{2}}(1-t)Z_{n,j}(t)dt=(n-4)\int_{-1}^1(1+t)^{\frac{n-2}{2}}Z_{n,j}(t)dt.
\]
For the third term, the function $g(t)=\sqrt{1-t^2}-t\arccos t$ has $g'=-\arccos t$ and $g''=(1-t^2)^{-\frac12}$, and it vanishes to order $3/2$ at $t=1$. It therefore satisfies the assumptions above, and
\[
 -(1-t^2)g''+(2t-n+2)g'=2g+\big[-3\sqrt{1-t^2}+(n-2)\arccos t\big].
\]
The function $-3\sqrt{1-t^2}+(n-2)\arccos t$ in the last bracket is bounded and is $O((1-t)^{1/2})$ as $t\to1$. Its derivative is $(3t-n+2)/\sqrt{1-t^2}$, which is $O((1-t)^{-\frac12})$ at $t=1$ and $O((1+t)^{-\frac12})$ at $t=-1$. Hence $g(t)=-3\sqrt{1-t^2}+(n-2)\arccos t$ also satisfies the assumptions above, and a direct computation gives
\[
 -(1-t^2)g''+(2t-n+2)g'=\frac{(n-2)^2-4(n-2)t+6t^2-3}{\sqrt{1-t^2}} .
\]
Applying \eqref{eq:radial-parts} first to $\sqrt{1-t^2}-t\arccos t$ and then to $-3\sqrt{1-t^2}+(n-2)\arccos t$, we obtain
\begin{align*}
&\left(\lambda_j+\frac\alpha\beta\right)\left(\lambda_j+\frac\alpha\beta-2\right)\int_{-1}^1(1+t)^{\frac{n-2}{2}}\big(\sqrt{1-t^2}-t\arccos t\big)Z_{n,j}(t)dt\\
 &\qquad=\int_{-1}^1(1+t)^{\frac{n-2}{2}}\frac{(n-2)^2-4(n-2)t+6t^2-3}{\sqrt{1-t^2}}Z_{n,j}(t)dt .
\end{align*}
For $j\ge1$ we have $\lambda_j+\alpha/\beta>2$. Inserting the three evaluations into the formula for $w_{n,j}$, multiplying by $\frac\beta\alpha(\lambda_j+\alpha/\beta)(\lambda_j+\alpha/\beta-2)$ and substituting $t=\cos\vartheta$ in the last integral, we obtain
\begin{equation}\label{eq:fourier-multiplier}
\begin{aligned}
 &\frac\beta\alpha(\lambda_j+\alpha/\beta)
(\lambda_j+\alpha/\beta-2)w_{n,j}-(\lambda_j+\alpha/\beta-n+2)\\
&\quad=\frac1{\pi(n-2)}\int_0^\pi \cos^{n-2}(\vartheta/2)
 \big[(n-2)^2-4(n-2)\cos\vartheta+3\cos(2\vartheta)\big]
 Z_{n,j}(\cos\vartheta)d\vartheta .
\end{aligned}
\end{equation}

We next evaluate or estimate the right-hand side of \eqref{eq:fourier-multiplier} in each dimension.

For $n=5$, the factor multiplying $Z_{5,j}(\cos\vartheta)$ on the right-hand side is $8\sin^4(\vartheta/2)\cos^3(\vartheta/2)/\pi$. Moreover,
\[
 Z_{5,j}(\cos\vartheta)=-\frac{1}{2\binom{j+3}{3}\sin\vartheta}\frac{d}{d\vartheta}\frac{\sin((j+2)\vartheta)}{\sin\vartheta}.
\]
Integration by parts shows that the right-hand side of \eqref{eq:fourier-multiplier} equals
\[
 \frac{1}{8\pi\binom{j+3}{3}}\int_0^\pi\big[5\sin(3\vartheta/2)-3\sin(\vartheta/2)\big]\sin((j+2)\vartheta)d\vartheta=\frac{6(-1)^j}{\pi(\lambda_j+15/4)(\lambda_j+7/4)} .
\]

For $n=4,6$ we use the cosine expansion of $Z_{n,j}(\cos\vartheta)$. To find its coefficients, write the generating function $(1-2s\cos\vartheta+s^2)^{-\frac{n-1}{2}}$ of the Gegenbauer polynomials as the product of the two binomial series for $(1-se^{\pm\sqrt{-1}\vartheta})^{-\frac{n-1}{2}}$. Collecting like powers gives
\[
 Z_{n,j}(\cos\vartheta)=\sum_{i\in\mathbb Z}\widehat Z_{n,j}(i)\cos(i\vartheta),
\]
where $\widehat Z_{n,j}(i)=0$ unless $|i|\le j$ and $j-i$ is even, and otherwise
\[
 \widehat Z_{n,j}(i)=\binom{\frac{j-i+n-3}{2}}{\frac{j-i}{2}}\binom{\frac{j+i+n-3}{2}}{\frac{j+i}{2}}
\]
up to a positive factor independent of $i$ and determined by the normalization $Z_{n,j}(1)=1$. In fact the coefficients sum to one, are nonnegative and satisfy $\widehat Z_{n,j}(i)=\widehat Z_{n,j}(-i)$. For $0\le i\le j-2$ and $j-i$ even we have
\[
 \frac{\widehat Z_{n,j}(i+2)}{\widehat Z_{n,j}(i)}=\frac{(j-i)(j+i+n-1)}{(j+i+2)(j-i+n-3)}\le1,
\]
since the difference between the denominator and the numerator is $2(n-3)(i+1)$. Now $\cos^{n-2}(\vartheta/2)=\bigl(\frac{1+\cos\vartheta}{2}\bigr)^{\frac{n-2}{2}}$ is a polynomial of degree one for $n=4$ and of degree two for $n=6$ in $\cos\vartheta$. Thus only $\cos(i\vartheta)$ with $0\le i\le4$ occur upon multiplication by the bracket in \eqref{eq:fourier-multiplier}. As $\int_0^\pi\cos(i\vartheta)Z_{n,j}(\cos\vartheta)d\vartheta=\pi\widehat Z_{n,j}(i)$ for $i\ge0$, the right side of \eqref{eq:fourier-multiplier} is
\[
 \begin{cases}
 [-5\widehat Z_{4,j}(1)-2\widehat Z_{4,j}(2)+3\widehat Z_{4,j}(3)]/8,&n=4,\\
 [35\widehat Z_{6,j}(0)+28\widehat Z_{6,j}(1)-14\widehat Z_{6,j}(2)-4\widehat Z_{6,j}(3)+3\widehat Z_{6,j}(4)]/64,&n=6.
 \end{cases}
\]
For $n=4$, the coefficients $\widehat Z_{4,j}(i)$ with $i$ of the parity opposite to $j$ vanish, and $\widehat Z_{4,j}(i)\le1/2$ for $i\ne0$, because $\widehat Z_{4,j}(i)=\widehat Z_{4,j}(-i)$ and the coefficients sum to one. Hence the right-hand side of \eqref{eq:fourier-multiplier} is at least $-5\widehat Z_{4,j}(1)/8\ge-5/16$ if $j$ is odd, and at least $-\widehat Z_{4,j}(2)/4\ge-1/8$ if $j$ is even. For $n=6$, the ratio bound gives $\widehat Z_{6,j}(2)\le\widehat Z_{6,j}(0)$ and $\widehat Z_{6,j}(3)\le\widehat Z_{6,j}(1)$. Since $\widehat Z_{6,j}(4)\ge0$, the right-hand side of \eqref{eq:fourier-multiplier} is at least $[21\widehat Z_{6,j}(0)+24\widehat Z_{6,j}(1)]/64\ge0$.

We now bound the higher degrees. Let $j\ge1$ and $c\ge0$. Since $w_{n,j}>0$ and $\lambda_j+\alpha/\beta>2$, rearranging \eqref{eq:fourier-multiplier} shows that $\alpha/w_{n,j}-\beta\lambda_j\le\alpha+c\beta$ if and only if the right-hand side of \eqref{eq:fourier-multiplier} is at least
\[
 n-4-c+\frac{c(c+2)}{\lambda_j+\alpha/\beta+c}.
\]
We distinguish the following cases.

If $n=4$ and $j\ge2$, we have $\lambda_j\ge10$. Taking $c=1/2$ gives at most $-1/2+1/10<-5/16$, as required by the preceding estimate of \eqref{eq:fourier-multiplier}.

If $n=5$ and $j\ge3$, take $c=6/5$. Then $\lambda_j\ge21$ and the quantity to be compared with the right side of \eqref{eq:fourier-multiplier} is less than $-1/5+4/25=-1/25$. Since $6/\pi<2$ and both $\lambda_j+15/4$ and $\lambda_j+7/4$ exceed $20$, we have $|6(-1)^j/[\pi(\lambda_j+15/4)(\lambda_j+7/4)]|<1/25$.

For $n=6$, take $c=9/4$, so that $n-4-c=-1/4$ and $c(c+2)<10$. For $j\ge4$ we have $\lambda_j\ge36$, so the denominator in the threshold exceeds $40$ and the threshold is negative, whereas the right-hand side of \eqref{eq:fourier-multiplier} is nonnegative. For $j=3$ we have $\lambda_3=24$, so the denominator exceeds $32$ and the threshold is less than $-1/4+10/32=1/16$. In this degree only $\widehat Z_{6,3}(\pm1)$ and $\widehat Z_{6,3}(\pm3)$ are nonzero. Since they sum to one and $\widehat Z_{6,3}(3)\le\widehat Z_{6,3}(1)$ by the ratio bound, we have $\widehat Z_{6,3}(1)\ge1/4$. Hence the right-hand side of \eqref{eq:fourier-multiplier} is at least $(28-4)\widehat Z_{6,3}(1)/64>1/16$.

In summary,
\begin{equation}\label{eq:high-degree-multipliers}
 \frac\alpha{w_{n,j}}-\beta\lambda_j\le
 \begin{cases}
  \alpha+\beta/2,&n=4,\ j\ge2,\\
  \alpha+6\beta/5,&n=5,\ j\ge3,\\
  \alpha+9\beta/4,&n=6,\ j\ge3 .
 \end{cases}
\end{equation}

It remains to compare the degrees zero, one and two. For $j=0$ we use \eqref{eq:constant-inverse-weight}. For $j=1,2$ we have
\[
 Z_{n,1}(t)=t,\qquad Z_{n,2}(t)=\frac{(n+1)t^2-1}{n},
\]
so the right-hand side of \eqref{eq:fourier-multiplier} can be computed explicitly: for $n=5$ from the formula above, and for $n=4,6$ from the cosine expansion, in which $\widehat Z_{n,1}(\pm1)=1/2$, $\widehat Z_{n,2}(0)=(n-1)/(2n)$ and $\widehat Z_{n,2}(\pm2)=(n+1)/(4n)$. For $n=4$ and $j=1$ it equals $-5/16$, and for $n=6$ it equals $7/32$ if $j=1$ and $21/128$ if $j=2$. Together with \eqref{eq:constant-inverse-weight}, the identity \eqref{eq:fourier-multiplier} therefore yields
\begin{equation}\label{eq:explicit-multipliers}
\begin{gathered}
 w_{4,0}=\frac{13}{24},\qquad w_{4,1}=\frac{59}{192},\\
 w_{5,0}=\frac37+\frac{128}{245\pi},\qquad w_{5,1}=\frac{23}{63}-\frac{128}{19845\pi},\qquad w_{5,2}=\frac{17}{77}+\frac{128}{266805\pi},\\
 w_{6,0}=\frac{163}{256},\qquad w_{6,1}=\frac{263}{640},\qquad w_{6,2}=\frac{2069}{7680}.
\end{gathered}
\end{equation}
We insert these values into the numbers $\alpha/w_{n,j}-\beta\lambda_j$ with $j=0,1,2$.

For $n=4$, we obtain
\[
 \alpha+\frac\beta2<\frac{\alpha}{w_{4,1}}-\beta\lambda_1<1<\frac{\alpha}{w_{4,0}}.
\]
By \eqref{eq:high-degree-multipliers}, the numbers $\alpha/w_{4,j}-\beta\lambda_j$ with $j\ge2$ are at most $\alpha+\beta/2$. Hence this chain proves all assertions of the lemma with $k=1$.

For $n=5,6$, we obtain, with $c=6/5$ and $c=9/4$ respectively,
\[
 1<\alpha+c\beta<\frac{\alpha}{w_{n,2}}-\beta\lambda_2<\frac{\alpha}{w_{n,1}}-\beta\lambda_1<\frac{\alpha}{w_{n,0}}.
\]
This chain contains all assertions of the lemma with $k=2$, except the bound for $j\ge3$, which follows from \eqref{eq:high-degree-multipliers} and the second inequality of the chain. This completes the proof.
\end{proof}

\begin{remark}\label{rem:averaging-loss}
Since $\alpha/(\alpha+\beta\lambda_j)$ is the eigenvalue of $(1-\frac{4\Delta}{n(n-2)})^{-1}$ on harmonics of degree $j$, the coefficients in \eqref{eq:low-projected-inverse} split as
\[
 \frac{\alpha}{w_{n,j}}-1-\beta\lambda_j=\left(\frac{\alpha}{w_{n,j}}-\alpha-\beta\lambda_j\right)-(1-\alpha).
\]
The term $1-\alpha$ is the difference between the coefficients of $\|v\|_2^2$ in \eqref{eq:sharp-centered-sobolev} and \eqref{eq:ordinary-sobolev}. The first term is positive if and only if $w_{n,j}$ is smaller than the eigenvalue of $(1-\frac{4\Delta}{n(n-2)})^{-1}$ on degree $j$, and it is caused by the averaging over the coordinate directions. Indeed, the kernel of $\mathcal T_n$ is the kernel of $(1-\frac{4\Delta}{n(n-2)})^{-1}$ multiplied by
\[
 \frac{\sin\vartheta+(\pi-\vartheta)\cos\vartheta}{\pi}=t+\frac{\sqrt{1-t^2}-t\arccos t}{\pi},\qquad t=\cos\vartheta,
\]
and the second term on the right vanishes to order $3/2$ at $t=1$. The computation for the second term in the proof of Lemma~\ref{lem:low-spectral-order} shows that multiplying the kernel of $(1-\frac{4\Delta}{n(n-2)})^{-1}$ by $t$ multiplies its eigenvalue on degree $j\ge1$ by
\[
 1-\frac{n-4}{\lambda_j+(n-4)(n+2)/4}.
\]
For $n>4$, the corresponding operator identity is
\[
 \sum_{i=1}^{n+1}\xi_i\left(1-\frac{4\Delta}{n(n-2)}\right)^{-1}\xi_i=\left(1-\frac{4\Delta}{n(n-2)}\right)^{-1}-\frac{4}{n+2}\mathcal P^{-1},
\]
where $\mathcal P$ is the operator of Lemma~\ref{lem:fourth-order-pointwise}. On constants the factor is $(n-2)/(n+2)$ in every dimension, since each $\xi_i$ is a first harmonic. Thus for $n=4$ the operator on the left is $(1-\Delta/2)^{-1}-\frac23\Pi_0$. We treat the constant mode in \eqref{eq:low-projected-inverse} separately by means of \eqref{eq:contact-mean-bounds}. For $j\ge1$, we have
\begin{align*}
    1-\frac{n-4}{\lambda_j+(n-4)(n+2)/4}\left\{
\begin{array}{cc}
    > 1, & n=3 \\
    = 1, & n=4 \\
    < 1, & n\ge 5.
\end{array}
    \right.
\end{align*}
By Lemma~\ref{lem:low-spectral-order}, $\alpha/w_{n,j}-1-\beta\lambda_j$ is negative for every $j\ge1$ if $n=3,4$. For $n=5,6$ it is positive for $j=1,2$, and its value at $j=2$ bounds it from above for all $j\ge2$. For large $n$ and fixed $j\ge1$, the number $\alpha/w_{n,j}-\alpha-\beta\lambda_j$ is approximately $4/n$, whereas $1-\alpha<(2\log2)/n$, so for each such $j$ the coefficient $\alpha/w_{n,j}-1-\beta\lambda_j$ is approximately $(4-2\log2)/n$. Since $\sum_{j\ge0}\|\Pi_jv\|_2^2=r$ and the part with $j\ge1$ need not be small, roughly speaking, \eqref{eq:low-projected-inverse} bounds the defect \eqref{defect-r-0} from above only by a quantity of the order of $(4-2\log2)r/n$. But the defect itself is at most $1-(2/\pi)^{\frac2n}<(2/n)\log(\pi/2)$. Comparing this with the preceding estimate and noting that $2\log(\pi/2)<1<4-2\log2$, we would expect such a comparison to give a contradiction in large dimensions only for $r$ less than about $1/3$. We argue differently for $n\ge7$.
\end{remark}

We use \eqref{eq:contact-mean-bounds} and the second positive eigenvalue $2(n+1)$ of $-\Delta$ to estimate $\|\Pi_1v\|_2^2$.

\begin{lemma}\label{lem:low-contact-second-eigenvalue}
Let $3\le n\le6$ and let $x$ be the constant in Lemma~\ref{lem:reciprocal-contact-means}. Then
\begin{equation}\label{eq:low-second-eigenvalue-ceiling}
\begin{gathered}
 \|\Pi_1v\|_2^2\le\frac r2,\\
 2(n+1)\beta\frac{x^{p-2}(1-x^2)}{(1+x^p)(1-x^{p-2})}\le
 \begin{cases}
  1,&n=3,4,\\
  1-\|\Pi_1v\|_2^2,&n=5,6.
 \end{cases}
\end{gathered}
\end{equation}
\end{lemma}
\begin{proof}
For any unit vector $e$, the positivity of $v$ and the Cauchy--Schwarz inequality give
\[
 e\cdot\int\xi v\le\int(e\cdot\xi)_+v\le\|(e\cdot\xi)_+\|_2\|v\|_2=\sqrt{\frac{r}{2(n+1)}}.
\]
Since $\|\Pi_1v\|_2^2=(n+1)|\int\xi v|^2$, it proves the first inequality in \eqref{eq:low-second-eigenvalue-ceiling}.

By the definition of $x$, the left side of the second inequality in \eqref{eq:low-second-eigenvalue-ceiling} is $2(n+1)\beta$ times the left side of \eqref{eq:contact-variance-ratio}.

For $n=3$, by \eqref{eq:contact-variance-ratio}, the second inequality reads $8\beta r^2\le1+3r$, and it holds strictly by the proof of \cite[Lemma~6.6, (6.36)]{WYY}. The proof does not need the assumption $\lambda_1(M)>3/10$ made throughout \cite[Section~6]{WYY}, which relies on the stability of $u$ through \cite[Proposition~3.1]{WYY}. Indeed, (6.14)--(6.17) and (6.26) there use only the zero-barycenter condition, the bound $|b|/a\le1-r$, the inequality $|\int(e\cdot\xi)^3u^6|\le\lambda_1(M)(1-\lambda_1(M))$ for a principal direction $e$, and $\tr(M^2)\le\lambda_1(M)$. The remaining steps (6.27)--(6.41) use only \eqref{eq:critical-equation}, the bounds $0\preceq M\preceq I$ and the expansion in spherical harmonics.

Now let $n=4,5,6$. It suffices to prove the second inequality in \eqref{eq:low-second-eigenvalue-ceiling} for
\begin{equation}\label{eq:contact-mass-ranges}
 r\ge\frac9{16}\quad(n=4),\qquad r\ge\frac5{12}\quad(n=5,6).
\end{equation}
Indeed, by \eqref{eq:contact-variance-ratio}, $\frac{r-\big[(x+x^{p-1})/(1+x^p)\big]^2}{1-r}$ increases with $r$, and for $n=5,6$, $1-\|\Pi_1v\|_2^2$ is at least $1-r/2$, which decreases with $r$, since $\|\Pi_1v\|_2^2\le r/2$. Hence \eqref{eq:low-second-eigenvalue-ceiling} holds for $r$ below the threshold in \eqref{eq:contact-mass-ranges} as soon as it holds at the threshold, with $1-r/2$ in place of $1-\|\Pi_1v\|_2^2$. At the threshold it reads $45\beta/16<1$ for $n=4$, $5\beta(3+w)/(4+w)<19/24$ with $w=(\sqrt{365}-15)/10$ for $n=5$, and $35\beta/6<19/24$ for $n=6$, and these three inequalities hold.

In the following, we prove the second inequality in \eqref{eq:low-second-eigenvalue-ceiling} for
\begin{equation*}
 r\ge\frac9{16}\quad(n=4),\qquad r\ge\frac5{12}\quad(n=5,6).
\end{equation*}
We first record two consequences of \eqref{eq:compact-low-hemispheres}. They hold for every $0<r<1$ and will be used again in the proof of Proposition~\ref{prop:liouville-three-through-six}.

For $n=5$, an elementary estimate bounds the left side of \eqref{eq:compact-low-hemispheres} at $y=\lambda_1(M)$ from below by $1-(\frac14+\frac1{576})(1-\lambda_1(M))$. Since $\frac34(\frac14+\frac1{576})<1-\alpha-\beta/4$, it follows that
\begin{equation}\label{eq:five-hemisphere-linear}
 1-\lambda_1(M)\ge\frac{3r}{4}\qquad(n=5).
\end{equation}

For $n=6$, let $0\le y\le1/2$ with $1-y\le\lambda_1(M)$. We apply \eqref{eq:compact-low-hemispheres} with $1-y$ in place of $y$, raise both sides to the third power and bound the left side from below. This gives
\begin{equation}\label{eq:six-hemisphere-cubic}
 \left[1-\left(1-\alpha-\frac\beta4\right)r\right]^3\ge1-\frac34y+\frac14y^{\frac32}-\frac3{512}y^2(1-y)^2\ge\left(1-\frac y4\right)^3\qquad(n=6).
\end{equation}

We now show that $\lambda_1(M)<\alpha$ on the ranges \eqref{eq:contact-mass-ranges}. Suppose, on the contrary, that $\lambda_1(M)\ge\alpha$.
For $n=4$, we may take $y=\alpha$ in \eqref{eq:compact-low-hemispheres}, which gives $\sqrt{(1+\alpha)/2}\le1-(1-\alpha-\beta/4)r$; this fails for $r\ge9/16$.
For $n=5$, \eqref{eq:five-hemisphere-linear} gives $3r/4\le1-\alpha$, which fails for $r\ge5/12$.
For $n=6$, \eqref{eq:six-hemisphere-cubic} with $y=1-\alpha$ gives $(1-\alpha-\beta/4)r\le(1-\alpha)/4$, which fails for $r\ge5/12$.

For $n=5$ we shall use explicit formulas for the function $C$ of Lemma~\ref{lem:reciprocal-contact-means}. Write $x=e^{-3\tau}$ with $\tau>0$. Then $r=\cosh\tau/\cosh5\tau$ and $(x+x^{p-1})/(1+x^p)=\cosh2\tau/\cosh5\tau$, and solving the linear equations in the proof of Lemma~\ref{lem:reciprocal-contact-means} gives
\begin{equation}\label{eq:five-explicit-coefficients}
\begin{aligned}
 c_0&=\frac{9\cosh8\tau-16\cosh6\tau+7}{2\mathcal D},&
 c_1&=-\frac{9\cosh11\tau-14\cosh9\tau+5\cosh3\tau}{\mathcal D},\\
 c_2&=\frac{9\cosh14\tau-49\cosh6\tau+40}{2\mathcal D},&
 c_p&=\frac{3\cosh10\tau-24\cosh4\tau+21\cosh2\tau}{2\mathcal D},
\end{aligned}
\end{equation}
where $\mathcal D=6\cosh13\tau-21\cosh7\tau+15\cosh\tau$. In all five expansions in powers of $\tau^2$ the first two coefficients vanish and the others are positive. For $m\ge2$ the ratio of the coefficients of $\tau^{2m}$ in the numerator and denominator is decreasing in $m$ for $c_0$, $-c_1$ and $c_p$, and increasing for $c_2$. If $b_m>0$ and $a_m/b_m$ decreases with $m$, then $\sum_ma_ms^m/\sum_mb_ms^m$ decreases in $s>0$, because its derivative has the sign of $\sum_{i<j}(j-i)(a_jb_i-a_ib_j)s^{i+j-1}\le0$. Applying this with $s=\tau^2$, we find that $c_0$, $-c_1$ and $c_p$ decrease and $c_2$ increases with $\tau$. Since $r$ decreases with $\tau$, the coefficients $c_0$, $-c_1$ and $c_p$ increase with $r$, the coefficient $c_2$ decreases with $r$, and letting $\tau\to0$ we obtain
\begin{equation}\label{eq:five-coefficient-bounds}
 0<c_0<\frac1{15},\qquad-\frac13<c_1<0,\qquad c_2>\frac76,\qquad0<c_p<\frac1{10}\qquad(n=5).
\end{equation}

From now on let $r$ belong to the range \eqref{eq:contact-mass-ranges}, and let $c_0,c_1,c_2,c_p$ be the coefficients of the function $C$ of Lemma~\ref{lem:reciprocal-contact-means}. With the constants
\begin{equation}\label{eq:four-global-contact-bounds}
\begin{array}{c|cc}
 n&\kappa&\varepsilon\\ \hline
 4&25/8&3/5\\
 5&9/4&3/10\\
 6&7/4&0
\end{array}
\end{equation}
we shall use the three estimates
\begin{align}
 \kappa&\le1+\alpha(p-2)-a^{\frac p2}c_1,\qquad
 \frac{c_2}{p(1-\alpha)}\le\sqrt{\frac{1+n\beta/2+(n+1)\beta}{p(1-\alpha)}-1},
 \label{eq:contact-first-harmonic-coefficients}\\
 \left|a^{\frac p2}\int\xi C(v)\right|^2
 &\le\varepsilon\left[\left(\frac{x+x^{p-1}}{1+x^p}\right)^2-\bar v^2\right],
 \label{eq:contact-first-harmonic-remainder}\\
 \left(\frac{\alpha}{a^{\frac p2}}\right)^{1-\frac1p}(n+1)^{-\frac1p}&<\frac{2c_2}{p}.
 \label{eq:low-contact-matrix-bound}
\end{align}
The first estimate bounds the coefficients in \eqref{eq:contact-vector-common}, the second bounds the contribution of $C$, and the third bounds the matrix $M_v$. We first deduce the second inequality in \eqref{eq:low-second-eigenvalue-ceiling} from these estimates, and we verify them at the end of the proof.

Since $\lambda_1(M)<\alpha$ and $a^{\frac p2}\int v^p=1$, H\"older's inequality gives
\[
 M_v\preceq\left(\frac{\alpha}{a^{\frac p2}}\right)^{1-\frac1p}(n+1)^{-\frac1p}I.
\]
By \eqref{eq:low-contact-matrix-bound} and $(1-\alpha)I\preceq I-M$, it follows that $0\preceq p(1-\alpha)M_v/c_2\preceq2(I-M)$. Conjugating by $(I-M)^{-\frac12}$, we see that $(I-M)^{-\frac12}\bigl(I-M-p(1-\alpha)M_v/c_2\bigr)(I-M)^{-\frac12}$ has operator norm at most one, and since $I-M\preceq I$, we obtain
\[
 \left|\left(I-M-\frac{p(1-\alpha)}{c_2}M_v\right)b\right|^2\le b^{\mathsf T}(I-M)b.
\]
Inserting this bound into \eqref{eq:contact-vector-common} and using $a\le1$ and the first inequality in \eqref{eq:contact-first-harmonic-coefficients}, we get
\begin{equation}\label{eq:contact-first-moment-bound}
 \kappa\left|\int\xi v\right|\le\frac{c_2}{p(1-\alpha)a}\sqrt{b^{\mathsf T}(I-M)b}+\left|a^{\frac p2}\int\xi C(v)\right|.
\end{equation}
On the other hand, \eqref{eq:conformal-first-moment} and \eqref{eq:gradient-first-moment} imply
\begin{align*}
 &\beta\int(b\cdot\xi)\bigl[|\nabla v|^2-(n+1)(v-\bar v)^2\bigr]-2(n+1)\beta\bar vb\cdot\int\xi v\\
 &\qquad=\frac{|b|^2}{a}+\left[\frac{1+n\beta/2+(n+1)\beta}{p(1-\alpha)}-1\right]\frac{b^{\mathsf T}(I-M)b}{a}.
\end{align*}
By the arithmetic--geometric mean inequality and the second inequality in \eqref{eq:contact-first-harmonic-coefficients}, the right side of this identity is at least $2c_2|b|\sqrt{b^{\mathsf T}(I-M)b}/[p(1-\alpha)a]$. If $b\ne0$, we divide the identity by $|b|$ and combine it with twice \eqref{eq:contact-first-moment-bound}; if $b=0$, we use \eqref{eq:contact-first-moment-bound} directly. In both cases,
\begin{equation}\label{eq:contact-first-moment-comparison}
 \left(2\kappa-2(n+1)\beta\bar v\right)\left|\int\xi v\right|
 \le\beta\left|\int\xi\bigl[|\nabla v|^2-(n+1)(v-\bar v)^2\bigr]\right|+2\left|a^{\frac p2}\int\xi C(v)\right|.
\end{equation}

We next estimate the right side of \eqref{eq:contact-first-moment-comparison}. Since $\beta\|\nabla v\|_2^2=1-r$ and $\|v-\bar v\|_2^2=r-\bar v^2$, Lemma~\ref{lem:adjacent-sharp-product} applied to $v-\bar v$ gives
\[
 \beta^2\left|\int\xi\bigl[|\nabla v|^2-(n+1)(v-\bar v)^2\bigr]\right|^2\le\frac{36}{35}\bigl[1-r-n\beta(r-\bar v^2)\bigr]\bigl[1-r-2(n+1)\beta(r-\bar v^2)+(n+2)\beta\|\Pi_1v\|_2^2\bigr],
\]
and \eqref{eq:contact-first-harmonic-remainder} bounds $|a^{\frac p2}\int\xi C(v)|^2$. We use $\bar v\le(x+x^{p-1})/(1+x^p)$ from \eqref{eq:contact-mean-bounds} in the first factor and on the left of \eqref{eq:contact-first-moment-comparison}, and we write $\|\Pi_1v\|_2^2=(n+1)|\int\xi v|^2$. The Cauchy--Schwarz inequality then gives
\begin{align*}
 &\left(2\kappa-2(n+1)\beta\frac{x+x^{p-1}}{1+x^p}\right)^2\left|\int\xi v\right|^2\\
 &\quad\le\left[\frac{72(n+1)\beta}{35}\left(1-r-n\beta\left[r-\left(\frac{x+x^{p-1}}{1+x^p}\right)^2\right]\right)+4\varepsilon\right]\\
 &\qquad\cdot\left[\frac{1-r}{2(n+1)\beta}-r+\left(\frac{x+x^{p-1}}{1+x^p}\right)^2+\frac{n+2}{2}\left|\int\xi v\right|^2\right],
\end{align*}
where the terms containing $\bar v^2$ in the last bracket have cancelled. The factor $2\kappa-2(n+1)\beta(x+x^{p-1})/(1+x^p)$ on the left is positive, because $(x+x^{p-1})/(1+x^p)\le1$ and $(n+1)\beta<4(n+1)/[n(n-2)]<\kappa$ by \eqref{eq:four-global-contact-bounds}. By \eqref{eq:contact-variance-ratio},
\[
 \frac{1-r}{2(n+1)\beta}-r+\left(\frac{x+x^{p-1}}{1+x^p}\right)^2=\frac{1-r}{2(n+1)\beta}\left[1-2(n+1)\beta\frac{x^{p-2}(1-x^2)}{(1+x^p)(1-x^{p-2})}\right].
\]
We move the terms containing $|\int\xi v|^2$ to the left; for $n=5,6$ we first write $\frac{1-r}{2(n+1)\beta}\|\Pi_1v\|_2^2=\frac{1-r}{2\beta}|\int\xi v|^2$. This shows that the second inequality in \eqref{eq:low-second-eigenvalue-ceiling} holds as soon as
\begin{equation}\label{eq:low-contact-scalar-bound}
\begin{aligned}
 &\left(2\kappa-2(n+1)\beta\frac{x+x^{p-1}}{1+x^p}\right)^2\\
 &>\left[\frac{72(n+1)\beta}{35}\left(1-r-n\beta\left[r-\left(\frac{x+x^{p-1}}{1+x^p}\right)^2\right]\right)+4\varepsilon\right]\cdot
 \begin{cases}
   \frac{n+2}{2},&n=4,\\
   \frac{n+2}{2}+\frac{1-r}{2\beta},&n=5,6 .
 \end{cases}
\end{aligned}
\end{equation}

We verify \eqref{eq:contact-first-harmonic-coefficients}--\eqref{eq:low-contact-matrix-bound} and \eqref{eq:low-contact-scalar-bound} in turn for $n=4,5,6$. By \eqref{eq:energy-and-mass},
\[
 a^{\frac p2}\ge\left[1+\left(2^{\frac2n}-1\right)(1-r)\right]^{-\frac p2}
\]
and the lower bound increases with $r$. In each case monotonicity or convexity reduces the verification to direct substitution at finitely many points.

For $n=4$, we have $c_1=-1$, $(x+x^{-1})^2=2+2/r$ and $(x+x^{p-1})/(1+x^p)=\sqrt{r(1+r)/2}$. Thus $c_2$ decreases with $r$ and $c_2\ge3/2$, while $c_0=c_p$ increases with $r$. Hence \eqref{eq:contact-first-harmonic-coefficients}, and \eqref{eq:low-contact-matrix-bound} with $2c_2/p$ replaced by $3/4$, need only be checked at $r=9/16$. The left side of \eqref{eq:low-contact-scalar-bound} is a decreasing convex function of the concave function $\sqrt{r(1+r)/2}$, hence a convex function of $r$, and it is therefore at least its tangent line at $r=1$,
\[
 \left(\frac{25}{4}-10\beta\right)^2+15\beta\left(\frac{25}{4}-10\beta\right)(1-r).
\]
Since $r\ge9/16$, the right side of \eqref{eq:low-contact-scalar-bound} is at most $\frac{36}{5}+\frac{216\beta}{7}(1-\frac{9\beta}{8})(1-r)$, and both of its coefficients are smaller than the corresponding coefficients of the tangent line.

For $n=5$, we use \eqref{eq:five-explicit-coefficients} and the monotonicity of the coefficients in $r$. The two inequalities in \eqref{eq:contact-first-harmonic-coefficients} need only be checked at $r=5/12$. In \eqref{eq:low-contact-matrix-bound} we use $2c_2/p>7/10$ from \eqref{eq:five-coefficient-bounds}. After we insert the lower bound for $a^{\frac p2}$, the resulting upper bound for the left side decreases with $r$, so it again suffices to take $r=5/12$. For \eqref{eq:low-contact-scalar-bound} we set $t=1-r$. By \eqref{eq:contact-variance-ratio} we have $r-[(x+x^{p-1})/(1+x^p)]^2\ge3r(1-r)/4$, and since $15\beta/4=\alpha$, this gives
\[
 \left(\frac{x+x^{p-1}}{1+x^p}\right)^2\le\frac{(1-t)(4-3t)}{4},\qquad
 1-r-n\beta\left[r-\left(\frac{x+x^{p-1}}{1+x^p}\right)^2\right]\le t(1-\alpha+\alpha t).
\]
Hence the left side of \eqref{eq:low-contact-scalar-bound} is at least $\bigl(\frac92-6\beta\sqrt{(1-t)(4-3t)}\bigr)^2$, and the right side is at most
\[
 \left[\frac65+\frac{432\beta}{35}t(1-\alpha+\alpha t)\right]\left[\frac72+\frac{t}{2\beta}\right].
\]
Both bounds are convex functions of $t$. The tangent line of the first bound at $t=0$ exceeds the second bound at $t=0$ and at $t=7/20$, and its tangent line at $t=1/2$ exceeds the second bound at $t=7/20$ and at $t=7/12$. Since an affine function minus a convex function is concave, this proves \eqref{eq:low-contact-scalar-bound} for $0<t\le7/12$.

For $n=6$, we have $c_1=0$, $c_2=1$ and $(x+x^{p-1})/(1+x^p)=r$. The two inequalities in \eqref{eq:contact-first-harmonic-coefficients} are then inequalities between constants. In \eqref{eq:low-contact-matrix-bound} the upper bound for the left side obtained from \eqref{eq:energy-and-mass} decreases with $r$, so it suffices to take $r=5/12$. In \eqref{eq:low-contact-scalar-bound} both sides decrease with $r$, and the left side at $r=7/10$ and at $r=1$ exceeds the right side at $r=5/12$ and at $r=7/10$, respectively.

Finally we prove \eqref{eq:contact-first-harmonic-remainder}. For $n=6$ we have $C\equiv0$ and $\varepsilon=0$, so there is nothing to prove. Let $n=4,5$.

We first show that $c_1+c_2s\le s^{p-2}$ for $s\ge0$, so that
\[
 0\le C(s)\le c_0+c_ps^p\qquad(s\ge0).
\]
For $n=4$ the claim reads $s^2-c_2s+1\ge0$, which holds because $c_2$ decreases with $r$ and $c_2\le2$ at $r=9/16$. For $n=5$, the minimum of $s^{\frac43}-c_2s$ over $s\ge0$ equals $-27c_2^4/256$, so the claim is equivalent to $-c_1\ge27c_2^4/256$. Since $-c_1$ increases and $c_2$ decreases with $r$, it suffices to check this at $r=5/12$.

For a unit vector $e$, integrating the upper bound for $C(v)$ against $(e\cdot\xi)^2$ and using $a^{\frac p2}v^p=u^p$, $a\le1$ and $\lambda_1(M)<\alpha$ gives
\[
 a^{\frac p2}\int(e\cdot\xi)^2C(v)\le\frac{c_0}{n+1}+\alpha c_p.
\]
For $a^{\frac p2}\int C(v)$ we return to \eqref{eq:contact-mass-common}. The last bracket on the right is nonnegative. By $C\ge0$ and $|b|/a\le1-r$ from \eqref{eq:affine-source-positive}, the integral on the right is bounded below by
\[
 \bigl[1+\alpha(p-2)-a^{\frac p2}c_1-(1+\alpha(p-2))(1-r)\bigr]a^{\frac p2}\int C(v).
\]
On its left side, $a\le1$, the inequality $c_0+c_1\bar v+c_2r\ge0$ from the proof of Lemma~\ref{lem:reciprocal-contact-means} and \eqref{eq:reciprocal-contact-mean} show that the second factor is at most $(1-c_1)\bigl((x+x^{p-1})/(1+x^p)-\bar v\bigr)$. Dividing by $1+\alpha(p-2)-a^{\frac p2}c_1\ge\kappa$, we arrive at
\[
 \left(1-\frac{[1+\alpha(p-2)](1-r)}{\kappa}\right)a^{\frac p2}\int C(v)
 \le(1-c_1)\left(\frac{x+x^{p-1}}{1+x^p}-\bar v\right).
\]
Since $C\ge0$, the Cauchy--Schwarz inequality gives
\[
 \left|a^{\frac p2}\int(e\cdot\xi)C(v)\right|^2\le a^{\frac p2}\int(e\cdot\xi)^2C(v)\cdot a^{\frac p2}\int C(v)
\]
for every unit vector $e$. Combining the last three estimates, we see that \eqref{eq:contact-first-harmonic-remainder} holds provided
\[
 (1-c_1)\left[\frac{c_0}{n+1}+\alpha c_p\right]
 \le\varepsilon\left(\frac{x+x^{p-1}}{1+x^p}+\bar v\right)\left(1-\frac{[1+\alpha(p-2)](1-r)}{\kappa}\right).
\]

It remains to verify this condition. H\"older's inequality gives $r^{p-1}\le\bar v^{p-2}a^{-\frac p2}$, which together with the lower bound for $a^{\frac p2}$ bounds $\bar v$ from below by an increasing function of $r$. After inserting this bound, the right side of the condition increases with $r$. So does the left side, since $c_0$, $-c_1$ and $c_p$ increase with $r$.
For $n=4$, the left side at $r=61/100$ and at $r=1$ is smaller than the right side at $r=9/16$ and at $r=61/100$, respectively.
For $n=5$, the left side at $r=1/2$ is smaller than the right side at $r=5/12$, and the bound $\frac43(\frac1{90}+\frac\alpha{10})$ for the left side, which follows from \eqref{eq:five-coefficient-bounds}, is smaller than the right side at $r=1/2$.
Hence the condition holds on the ranges \eqref{eq:contact-mass-ranges}. This completes the proof.
\end{proof}

\begin{proposition}\label{prop:liouville-three-through-six}
If $3\le n\le6$, every positive solution of
\eqref{eq:critical-equation} with $a\le1$ is constant.
\end{proposition}
\begin{proof}
Suppose that $u$ is nonconstant. We bound the defect \eqref{defect-r-0} from above and from below, and show that the two bounds are incompatible.

We begin with the upper bound. Let $k=1$ if $n=3,4$, and $k=2$ if $n=5,6$. Since $\sum_{j\ge0}\|\Pi_jv\|_2^2=r$ and $\Pi_0v=\bar v$, Lemma~\ref{lem:low-spectral-order} gives
\begin{align*}
 \sum_{j\ge0}\left(\frac{\alpha}{w_{n,j}}-1-\beta\lambda_j\right)\|\Pi_jv\|_2^2
 \le{}&\left(\frac{\alpha}{w_{n,0}}-\frac{\alpha}{w_{n,k}}+\beta\lambda_k\right)\bar v^2
  +\left(\frac{\alpha}{w_{n,k}}-1-\beta\lambda_k\right)r\\
 &+\left(\frac{\alpha}{w_{n,1}}-\frac{\alpha}{w_{n,k}}+\beta(\lambda_k-\lambda_1)\right)\|\Pi_1v\|_2^2 .
\end{align*}
Let $d$ be any number satisfying
\begin{equation}\label{eq:low-nonconstant-modes}
 d\ge\left(\frac{\alpha}{w_{n,k}}-1-\beta\lambda_k\right)r
  +\left(\frac{\alpha}{w_{n,1}}-\frac{\alpha}{w_{n,k}}+\beta(\lambda_k-\lambda_1)\right)\|\Pi_1v\|_2^2 ,
\end{equation}
and take $\mu=(1+\max\{d,0\})^{-1}$ in \eqref{eq:low-projected-inverse}. Since $(1-\mu)^2+\mu^2d=d/(1+\max\{d,0\})$, we obtain
\begin{equation}\label{eq:low-source-defect}
\begin{aligned}
 1-\left[\frac2\pi+\left(1-\frac2\pi\right)\tr(M^2)\right]^{\frac2n}
 \le{}&\frac{d}{1+\max\{d,0\}}+\mu^2\left(\frac{\alpha}{w_{n,0}}-\frac{\alpha}{w_{n,k}}+\beta\lambda_k\right)\bar v^2\\
 &-\frac{w_{n,0}}{\alpha}\left(\sqrt a\int u^{p-1}-\frac{\mu\alpha}{w_{n,0}}\bar v\right)^2 .
\end{aligned}
\end{equation}
To estimate the last two terms, let $c_1\le0$ be the coefficient from Lemma~\ref{lem:reciprocal-contact-means} and write
\[
 \sqrt a\int u^{p-1}-\frac{\mu\alpha}{w_{n,0}}\bar v
 =\left(\sqrt a\int u^{p-1}-c_1\bar v\right)-\left(\frac{\mu\alpha}{w_{n,0}}-c_1\right)\bar v .
\]
Keeping the first bracket on the right fixed, we maximize the quadratic expression in $\bar v$. Since this bracket is nonnegative, we may then bound its square by the second inequality in \eqref{eq:contact-mean-bounds}. Thus the sum of the last two terms in \eqref{eq:low-source-defect} is at most
\begin{equation}\label{eq:low-contact-square}
 \frac{(1-c_1)^2}{\dfrac{(\alpha/w_{n,0}-c_1/\mu)^2}{\alpha/w_{n,0}-\alpha/w_{n,k}+\beta\lambda_k}-\dfrac{\alpha}{w_{n,0}}}
 \left(\frac{x+x^{p-1}}{1+x^p}\right)^2 ,
\end{equation}
where the denominator is positive because $c_1\le0$ and $\alpha/w_{n,k}-\beta\lambda_k>0$ by Lemma~\ref{lem:low-spectral-order}.

For $n=3$, we use the bounds
\[
 r<\frac1{64},\qquad \frac58r<1-\lambda_1(M)<\frac23r
\]
from \cite[Lemma~6.7]{WYY}. They hold here without any assumption on $\lambda_1(M)$. Indeed, their proof uses only \cite[(6.14), (6.16)--(6.17), (6.26)--(6.29), (6.36)]{WYY}, whose derivations from the equation were discussed in the proof of Lemma~\ref{lem:low-contact-second-eigenvalue}, and, in the derivation of \cite[(6.46)]{WYY}, the bounds $\tr(M^2)\le\lambda_1(M)$ if $\lambda_1(M)\le1/2$ and $\tr(M^2)\le\lambda_1(M)^2+(1-\lambda_1(M))^2$ otherwise. Instead of \eqref{eq:low-source-defect}, we retain the degree-one contribution in the expansion of $\langle u^5,\mathcal T_3u^5\rangle$. By \cite[(6.21)--(6.24)]{WYY}, we have $1-w_{3,0}/\alpha<4/15$, the degree-one quadratic form is at least $a\|\Pi_1(u^5)\|_2^2/10$, and all terms of higher degree are nonnegative. We thus have
\[
 1-\left[\frac2\pi+\left(1-\frac2\pi\right)\tr(M^2)\right]^{\frac23}
 \le\frac{4a}{15}\left(\int u^5\right)^2-\left(\sqrt a\int u^5-\bar v\right)^2-\frac a{10}\|\Pi_1(u^5)\|_2^2 .
\]
For $p=6$ and $r<1/64$ we have $|b|/a<1/3$ by \eqref{eq:common-mass-amplitude}. Integrating the equation for $v$ and recalling that $\|\Pi_1(u^5)\|_2=2|\int\xi u^5|$, we obtain
\[
 \left|\sqrt a\int u^5-\bar v\right|=\sqrt a\left|\frac ba\cdot\int\xi u^5\right|\le\frac{\sqrt a}{6}\|\Pi_1(u^5)\|_2 .
\]
The sum of the two negative terms is thus bounded above by $-4(\sqrt a\int u^5-\bar v)^2$. Maximizing the resulting quadratic polynomial in $\sqrt a\int u^5$, we find
\begin{equation}\label{eq:three-source-defect}
 1-\left[\frac2\pi+\left(1-\frac2\pi\right)\tr(M^2)\right]^{\frac23}\le\frac27\bar v^2\le\frac{2r}{7}.
\end{equation}

For $n=4,5,6$, the last assertion of Lemma~\ref{lem:reciprocal-contact-means} shows that the quotient on the left of the second inequality in \eqref{eq:low-second-eigenvalue-ceiling} is at least $r/(p-2)$. Hence Lemma~\ref{lem:low-contact-second-eigenvalue} gives $r\le4/7$, $r\le5/9$, $r\le27/50$ for $n=4,5,6$, respectively, and
\[
 \|\Pi_1v\|_2^2\le\min\left\{\frac r2,1-\frac{2(n+1)\beta r}{p-2}\right\}\qquad(n=5,6).
\]
We insert the explicit values \eqref{eq:explicit-multipliers} into \eqref{eq:low-nonconstant-modes} and \eqref{eq:low-contact-square}. For $n=4$, the coefficient of $\|\Pi_1v\|_2^2$ in \eqref{eq:low-nonconstant-modes} vanishes, its right side equals $(74\alpha/59-1)r\le-r/9$, and in \eqref{eq:low-contact-square} we have $\mu=1$ and $c_1=-1$. For $n=5,6$, the coefficient of $\|\Pi_1v\|_2^2$ in \eqref{eq:low-nonconstant-modes} is positive by Lemma~\ref{lem:low-spectral-order}, and the two bounds for $\|\Pi_1v\|_2^2$ bound the right side of \eqref{eq:low-nonconstant-modes} by the number $d$ in the table below. For $n=6$ we have $c_1=0$. For $n=5$ we first replace $\mu$ by $1$ in \eqref{eq:low-contact-square}. This can only increase the coefficient since $\mu\le1$ and $c_1<0$. With $\mu=1$ the coefficient increases with $-c_1$ since $\alpha/w_{5,2}-\beta\lambda_2>1$. By \eqref{eq:five-coefficient-bounds} we may therefore take $c_1=-1/3$. Evaluating, we find that \eqref{eq:low-nonconstant-modes} holds with the following choice of $d$, and that the coefficient of $[(x+x^{p-1})/(1+x^p)]^2$ in \eqref{eq:low-contact-square} is bounded by the last column:
\begin{equation}\label{eq:low-numerical-mode-bounds}
\begin{array}{c|c|c}
 n&d&\text{coefficient in \eqref{eq:low-contact-square}}\\ \hline
 4&-r/9&6/17\\[1mm]
 5&\min\{r/24,3/40-r/8\}&3/14\\[1mm]
 6&\min\{7r/60,7/160+r/72\}&9/80
\end{array}
\end{equation}
Moreover, \eqref{eq:contact-variance-ratio} gives $[(x+x^{p-1})/(1+x^p)]^2\le r(p-3+r)/(p-2)$. For $n=4$ we have $d<0$, and since $r\le4/7$, \eqref{eq:low-source-defect} becomes
\begin{equation}\label{eq:four-source-defect}
 \frac1r\left(1-\left[\frac2\pi+\left(1-\frac2\pi\right)\tr(M^2)\right]^{\frac12}\right)
 \le-\frac19+\frac3{17}(1+r)<\frac16 .
\end{equation}
For $n=5,6$ we have $d\ge0$, and using $d/(1+d)\le d$ for $n=5$, we obtain
\begin{equation}\label{eq:five-six-source-defect}
 1-\left[\frac2\pi+\left(1-\frac2\pi\right)\tr(M^2)\right]^{\frac2n}
 \le
 \begin{cases}
  d+\frac{3r(1+3r)}{56},&n=5,\\[1mm]
  \frac{d}{1+d}+\frac{9r^2}{80},&n=6.
 \end{cases}
\end{equation}

We now turn to the lower bound. Since $\tr M=1$, the eigenvalues of $M$ satisfy $\tr(M^2)\le\lambda_1(M)^2+(1-\lambda_1(M))\lambda_2(M)$. Consequently, for every $y$ with $0\le y\le\min\{1-\lambda_1(M),1/2\}$,
\begin{equation}\label{eq:low-trace-upper}
 1-\tr(M^2)\ge y\bigl[3-2y-\lambda_1(M)-\lambda_2(M)\bigr].
\end{equation}
Indeed, subtracting the right side from $(1-\lambda_1(M))(1+\lambda_1(M)-\lambda_2(M))$ leaves the product $(1-\lambda_1(M)-y)(1-2y+\lambda_1(M)-\lambda_2(M))$, which is nonnegative.

For $n=3$, we have $\lambda_1(M)>1-2r/3>1/2$, so that $\tr(M^2)\le\lambda_1(M)^2+(1-\lambda_1(M))^2$. Together with $1-\lambda_1(M)>5r/8$, $r<1/64$ and the concavity of the power $2/3$, this gives
\begin{equation}\label{eq:three-hemisphere-explicit}
 1-\left[\frac2\pi+\left(1-\frac2\pi\right)\tr(M^2)\right]^{\frac23}
 >\frac43\left(1-\frac2\pi\right)\left(1-\frac{2r}{3}\right)\frac{5r}{8}>\frac{2r}{7},
\end{equation}
which contradicts \eqref{eq:three-source-defect}.

For $n=4,5,6$, we first bound $\lambda_1(M)+\lambda_2(M)$. The left side of \eqref{eq:compact-low-orthants} increases with $\lambda_1(M)+\lambda_2(M)$. Hence the bounds
\begin{equation}\label{eq:four-six-two-eigenvalues}
 \lambda_1(M)+\lambda_2(M)\le
 \begin{cases}
  \frac76-\frac r2,&n=4,\\[1mm]
  \frac{10}9-\frac{5r}8,&n=5,\\[1mm]
  \frac{13}{12}-\frac{5r}7,&n=6
 \end{cases}
\end{equation}
follow once we show that, for $0<r\le4/7$ if $n=4$, $0<r\le5/9$ if $n=5$ and $0<r\le27/50$ if $n=6$, the left side of \eqref{eq:compact-low-orthants} evaluated at these bounds exceeds the right side. For $n=4$ we have $\binom{p/2}{4}=0$, so this is an inequality between two affine functions of $r$, and it holds at $r=0$ and at $r=4/7$. For $n=5,6$ the difference of the two sides is a quadratic polynomial in $r$ with explicit coefficients, which is positive on the respective range.

For $n=4$, \eqref{eq:compact-low-hemispheres} with $y=\lambda_1(M)$ reads $\sqrt{(1+\lambda_1(M))/2}\le1-(1-\alpha-\beta/4)r$. Since $1-\alpha-\beta/4>1/5$ and $r\le4/7$, this gives $1-\lambda_1(M)>3r/4$, so we may take $y=3r/4$ in \eqref{eq:low-trace-upper}. Together with \eqref{eq:four-six-two-eigenvalues} and the concavity of the square root, this yields
\[
 \frac1r\left(1-\left[\frac2\pi+\left(1-\frac2\pi\right)\tr(M^2)\right]^{\frac12}\right)
 \ge\frac38\left(1-\frac2\pi\right)\left(\frac{11}{6}-r\right)>\frac16\qquad\left(r\le\frac47\right),
\]
which contradicts \eqref{eq:four-source-defect}.

In dimension five we can still use $y=3r/4$ in \eqref{eq:low-trace-upper}, by \eqref{eq:five-hemisphere-linear}. With \eqref{eq:four-six-two-eigenvalues} this gives
\[
 1-\tr(M^2)\ge\frac{3r}{4}\left(\frac{17}{9}-\frac{7r}{8}\right).
\]
Taking $X=(1-\frac2\pi)\frac{3r}{4}(\frac{17}{9}-\frac{7r}{8})$ in $(1-X)^{\frac25}\le1-\frac25X-\frac3{25}X^2$, we bound the left side of \eqref{eq:five-six-source-defect} from below by $\frac25X+\frac3{25}X^2$. Divide by $r$ and use $1-2/\pi>0.3632$ from Lemma~\ref{lem:elementary-enclosures}. The resulting lower bound is a cubic polynomial in $r$ which is concave and decreasing on $[0,5/9]$. On the other hand, the right side of \eqref{eq:five-six-source-defect} divided by $r$ equals $\frac1{24}+\frac{3(1+3r)}{56}$ for $r\le9/20$, which increases with $r$, and $\frac{3}{40r}-\frac18+\frac{3(1+3r)}{56}$ for $9/20\le r\le5/9$, which is convex. Hence the difference between the two bounds, both divided by $r$, decreases on $(0,9/20]$ and is concave on $[9/20,5/9]$. Its values at $r=9/20$ and at $r=5/9$ are positive, so the lower bound is strictly larger than the upper bound \eqref{eq:five-six-source-defect} for every $0<r\le5/9$, a contradiction.

It remains to consider $n=6$. Set
\begin{equation}\label{eq:six-top-eigenvalue}
 y=
 \begin{cases}
  \frac{2r}3,&0<r\le\frac14,\\[2mm]
  \frac{40}{21}\left[\frac{35}{36}-\left(1-\left(1-\alpha-\frac\beta4\right)r\right)^3\right],&\frac14<r\le\frac{27}{50} .
 \end{cases}
\end{equation}
We claim that $y\le1-\lambda_1(M)$. This is immediate if $1-\lambda_1(M)>1/2$ since $y<1/2$. Otherwise, taking $1-\lambda_1(M)$ in place of $y$ in \eqref{eq:six-hemisphere-cubic} and comparing the two outer terms, we find
\[
 1-\lambda_1(M)\ge4\left(1-\alpha-\frac\beta4\right)r>\frac{2r}{3}.
\]
This proves $y\le1-\lambda_1(M)$ for $0<r\le1/4$. For the second range we use the fact that for $0\le s\le1/2$,
\[
 1-\frac34s+\frac14s^{\frac32}-\frac3{512}s^2(1-s)^2\ge\frac{35}{36}-\frac{21}{40}s .
\]
With $s=1-\lambda_1(M)$ this gives a lower bound for the middle term of \eqref{eq:six-hemisphere-cubic}. Comparing it with the left side yields
\[
 1-\lambda_1(M)\ge\frac{40}{21}\left[\frac{35}{36}-\left(1-\left(1-\alpha-\frac\beta4\right)r\right)^3\right].
\]
This proves $y\le1-\lambda_1(M)$ for $1/4<r\le27/50$ as well.

We can now use $y\le\min\{1-\lambda_1(M),1/2\}$ in \eqref{eq:low-trace-upper}. In view of \eqref{eq:four-six-two-eigenvalues}, we get
\[
 1-\tr(M^2)\ge y\left(\frac{23}{12}+\frac57r-2y\right).
\]
On taking cubes in $[\frac2\pi+(1-\frac2\pi)\tr(M^2)]^{\frac13}\ge\frac1{1+d}-\frac9{80}r^2$ from \eqref{eq:five-six-source-defect} and using this lower bound, we find
\begin{equation}\label{eq:six-final-comparison}
 \left(1-\frac2\pi\right)y\left(\frac{23}{12}+\frac57r-2y\right)
 \le1-\left(\frac1{1+d}-\frac9{80}r^2\right)^3 .
\end{equation}
To see that this is impossible, let us subtract the right side from the left. On each of $(0,1/4]$, $(1/4,63/148]$ and $[63/148,27/50]$, $d$ is affine by \eqref{eq:low-numerical-mode-bounds} and $y$ is given by one of the two concave functions in \eqref{eq:six-top-eigenvalue}. We take one-sided limits at the open endpoints. Differentiating twice on each interval gives concavity of the left side of \eqref{eq:six-final-comparison} and convexity of the right side. Thus the difference is concave on each interval. It vanishes at $r=0$ and is positive at $r=1/4$ for both expressions of $y$, at $r=63/148$ and at $r=27/50$, by direct substitution. This proves the reverse strict inequality for $0<r\le27/50$, a contradiction.
\end{proof}

\section{Dimensions seven and eight}\label{sec:order-four-rigidity}

Throughout this section and the next we assume $n\ge7$, so that $2<p\le\frac{14}5$.

The proofs for axially symmetric solutions in \cite[Section~5]{WYYeven} and for stable solutions in \cite[Section~5]{WYY} apply for all $n\ge6$ and $n\ge7$, respectively. Neither singles out $n=7,8$. Here, for $n=7,8$, we argue as in the proof of Proposition~\ref{prop:liouville-three-through-six}, comparing a lower and an upper bound for $1-\tr(M^2)$ in terms of $r$. The lower bound again comes from test functions along the principal directions of $M$ (Lemmas~\ref{lem:coordinate-moments} and~\ref{lem:three-partition}). The argument differs from that of Section~\ref{sec:dimensions-three-through-six} in two respects.

First, since $p<3$, the auxiliary function in Lemma~\ref{lem:reciprocal-contact-means} can no longer have two distinct positive double zeros (Remark~\ref{rem:double-contact}). Proposition~\ref{prop:global-positive-source-mean} therefore gives only the weaker bound $\bar v\le r$ in place of \eqref{eq:contact-mean-bounds}. For $n=7$, this and an estimate of $\|\Pi_1v\|_2$ suffice to give $r<2/3$ (Lemma~\ref{lem:eight-ten-common-upper}). To obtain the same bound for $8\le n\le10$, we compare two moments of $v$, of orders $p-1$ and $3-p/2$. Testing \eqref{eq:critical-equation} with $u^{3-p}$ leads to \eqref{eq:uppermass-moment-upper} for the latter. We shall need $r<2/3$ for $n=9,10$ in Section~\ref{sec:finite-pressure-field}.

Second, the loss in averaging over directions (Remark~\ref{rem:averaging-loss}) leads us to use the fourth order Sobolev inequality. The two factors of $u^p$ are now $u^{\frac{n-4}{n-2}}$ and $u^{\frac{n+4}{n-2}}$ in place of $u$ and $u^{p-1}$. By Lemma~\ref{lem:fourth-order-pointwise} we can use \eqref{eq:critical-equation} to estimate the Paneitz energy of $u^{\frac{n-4}{n-2}}$. On the dual side we test with $(e\cdot\xi)_\pm u^{\frac{n+4}{n-2}}$. In averaging over $e$ we retain, besides the first and second moments of $|e\cdot\xi|$, those of orders $4/3$ and $5/3$ (Lemma~\ref{lem:fourth-angular-average}). We then use Lemma~\ref{lem:fourth-projection-common} to obtain the upper bound for $1-\tr(M^2)$. The two bounds imply $r>2/3$ (Proposition~\ref{prop:seven-eight-lower}). See Remark~\ref{rem:fourth-order-range} for the restriction $7\le n\le8$.

\subsection{Bounds for the mass}\label{subsec:mass-bounds}

For the estimate of $|b|/a$ it is convenient to write \eqref{eq:common-global-source-amplitude} in terms of the Rayleigh quotient $b\cdot Mb/|b|^2\in[0,1]$. For $0\le y\le1$ put
\[
 \Psi(y)=\frac{1}{[1+(p-1)y]^2}\left[\beta+\frac{p^2(1-\alpha)^2y^2}{4(1-\alpha+\beta)}\right].
\]
We claim that for $b\ne0$,
\begin{equation}\label{eq:source-completion}
 \frac{|b|^2}{a^2}\le p^2(1-\alpha)r(1-r)\Psi\left(\frac{b\cdot Mb}{|b|^2}\right).
\end{equation}
To see this, divide \eqref{eq:common-global-source-amplitude} by $|b|^2$ and subtract the last term on the right from the first on the left. This gives a quadratic in $b\cdot(I-M)b/(a|b|)$ with leading coefficient $(1-\alpha+\beta)/[p^2(1-\alpha)^2r]$ and minimum $-p^2(1-\alpha)^2r(b\cdot Mb)^2/[4(1-\alpha+\beta)|b|^4]$. Thus
\[
 \frac{[|b|^2+(p-1)b\cdot Mb]^2}{p^2a^2(1-\alpha)(1-r)|b|^2}\le\beta r+\frac{p^2(1-\alpha)^2r}{4(1-\alpha+\beta)}\left(\frac{b\cdot Mb}{|b|^2}\right)^2,
\]
which is \eqref{eq:source-completion}. We also use the following bound, which does not depend on $r$.

\begin{lemma}\label{lem:common-global-source-amplitude}
For $n\ge7$ we have
\begin{equation}\label{eq:physical-affine-amplitude}
 \frac{|b|}{a}<\frac{p-2}6.
\end{equation}
\end{lemma}
\begin{proof}
Suppose that $|b|/a\ge(p-2)/6$, and set $y=b\cdot Mb/|b|^2$. We multiply \eqref{eq:common-global-source-amplitude} by $p^2(1-\alpha)a^2/|b|^4$ and use $a/|b|\le6/(p-2)$. Since $p/(p-2)=n/2$ and $p^2\beta/(p-2)^2=p\alpha/2$, this gives
\begin{equation}\label{eq:amplitude-scaled}
 \left(1+\frac\beta{1-\alpha}\right)\frac{(1-y)^2}r+\frac{[1+(p-1)y]^2}{1-r}\le3np(1-\alpha)y(1-y)+18p\alpha(1-\alpha)r .
\end{equation}
For $2<p\le\frac{14}5$ we have
\begin{equation}\label{eq:amplitude-elementary}
 1+\frac\beta{1-\alpha}\ge\left(1+\frac{2(p-2)}7\right)^2,\qquad
 \frac32np(1-\alpha)\le\frac{16}3,\qquad
 18p\alpha(1-\alpha)\le\frac85+\frac{22(p-2)}3 .
\end{equation}
Indeed, since $\alpha=2^{-\frac2n}$, we have
\[
 \frac\beta{1-\alpha}=\frac{p-2}{2\int_0^{\log2}e^{\frac{2t}n}dt},\qquad
 \frac n2p(1-\alpha)=\int_0^{\log2}pe^{-\frac{2t}n}dt .
\]
Both integrals decrease as $n$ increases, since $p>2\log2$. Hence it suffices to verify the first two inequalities with the integrals evaluated at $n=7$, using $(1+2(p-2)/7)^2\le1+156(p-2)/245$ in the first one. For the third inequality, note that the second derivative of $18p\alpha(1-\alpha)$ with respect to $p$ equals $72(\log2)^2\alpha(1-4\alpha)/p^3<0$, and that at $p=\frac{14}5$ its first derivative is greater than $22/3$ and its value is less than $112/15$.

Completing the square in $1-y$ and in $1+(p-1)y$, respectively, we obtain
\begin{align*}
 \left(1+\frac{2(p-2)}7\right)^2\frac{(1-y)^2}r&\ge\frac{10}3\left(1+\frac{2(p-2)}7\right)(1-y)-\frac{25}9r,\\
 \frac{[1+(p-1)y]^2}{1-r}&\ge\bigl[4+3(p-2)\bigr]\bigl[1+(p-1)y\bigr]-\left(2+\frac{3(p-2)}2\right)^2(1-r).
\end{align*}
We insert these two bounds and \eqref{eq:amplitude-elementary} into \eqref{eq:amplitude-scaled}. The result is an inequality between affine functions of $r$, and the coefficient of $r$ in the difference of its two sides is nonpositive, since $(2+3(p-2)/2)^2-25/9\le8/5+22(p-2)/3$. Therefore it remains true at $r=1$, where it reads
\begin{align*}
 0&\ge\frac{133}{45}-\frac{71(p-2)}{21}-2\left[5-\frac{127(p-2)}{42}-\frac{3(p-2)^2}2\right]y+\frac{32}3y^2\\
 &\ge\frac{133}{45}-\frac{71(p-2)}{21}-\frac3{32}\left[5-\frac{127(p-2)}{42}-\frac{3(p-2)^2}2\right]^2 .
\end{align*}
The last expression is positive at $p=\frac{14}5$. It decreases in $p$: by the arithmetic--geometric mean inequality, the product of the bracket and the absolute value of its derivative with respect to $p$ is at most $(337/84)^2$, and $(3/16)(337/84)^2<71/21$. This contradiction proves \eqref{eq:physical-affine-amplitude}.
\end{proof}

Since $p<3$, using three functions in \eqref{eq:coordinate-partition} gives the following estimate for $\lambda_1(M)$.

\begin{lemma}\label{lem:three-partition}
We have
\begin{equation}\label{eq:three-partition}
 \frac\alpha2\left[\bigl(1+(2^{p-1}-1)\lambda_1(M)\bigr)^{\frac2p}+1-\lambda_1(M)\right]\le1-\left(1-\alpha-\frac\beta2\right)r .
\end{equation}
Moreover, the function $y\mapsto\frac\alpha2\bigl[(1+(2^{p-1}-1)y)^{\frac2p}+1-y\bigr]$ is concave on $[0,1]$ and equals one at $y=1$.
\end{lemma}
\begin{proof}
Let $e$ be a unit eigenvector of $M$ for $\lambda_1(M)$. Since $|\nabla(e\cdot\xi)|^2=1-(e\cdot\xi)^2$, we have
\[
 \left(\frac{1+e\cdot\xi}2\right)^2+\left(\frac{1-e\cdot\xi}2\right)^2+\frac{1-(e\cdot\xi)^2}2=1
\]
and, almost everywhere,
\[
 \left|\nabla\frac{1+e\cdot\xi}2\right|^2+\left|\nabla\frac{1-e\cdot\xi}2\right|^2+\left|\nabla\left[\frac{1-(e\cdot\xi)^2}2\right]^{\frac12}\right|^2
 =\frac{|\nabla(e\cdot\xi)|^2}2+\frac{(e\cdot\xi)^2|\nabla(e\cdot\xi)|^2}{2[1-(e\cdot\xi)^2]}=\frac12 .
\] Thus \eqref{eq:coordinate-partition} and $a\le1$ give
\[
 \frac\alpha2\left[\frac12\sum_{\pm}\left(\int(1\pm e\cdot\xi)^pu^p\right)^{\frac2p}+\left(\int\bigl[1-(e\cdot\xi)^2\bigr]^{\frac p2}u^p\right)^{\frac2p}\right]\le1-\left(1-\alpha-\frac\beta2\right)r.
\]
Since $\binom p{2k}<0$ for $k\ge2$ and $\int(e\cdot\xi)^{2k}u^p\le\int(e\cdot\xi)^2u^p=\lambda_1(M)$ for $k\ge1$, the binomial expansion gives
\[
 \frac12\int\bigl[(1+e\cdot\xi)^p+(1-e\cdot\xi)^p\bigr]u^p\ge1+(2^{p-1}-1)\lambda_1(M).
\]
On the other hand, since $\int(e\cdot\xi)u^p=0$, we have for $k\ge1$
\[
 \left|\int(e\cdot\xi)^{2k+1}u^p\right|=\left|\int(e\cdot\xi)\bigl[(e\cdot\xi)^{2k}-\lambda_1(M)^k\bigr]u^p\right|\le k\left(\lambda_1(M)\int\bigl[(e\cdot\xi)^2-\lambda_1(M)\bigr]^2u^p\right)^{\frac12}.
\]
As $\binom p{2k+1}>0$ for $k\ge1$ and $\sum_{k\ge1}k\binom p{2k+1}=(p-2)2^{p-3}\le1$, it follows that
\[
 \frac14\left(\int\bigl[(1+e\cdot\xi)^p-(1-e\cdot\xi)^p\bigr]u^p\right)^2\le\lambda_1(M)\int\bigl[(e\cdot\xi)^2-\lambda_1(M)\bigr]^2u^p.
\]
By Jensen's inequality, both numbers $\int(1\pm e\cdot\xi)^pu^p$ are at least one. Applying Taylor's formula to $t\mapsto t^{\frac2p}$ at their average and using $|(t^{\frac2p})''|\le2(p-2)/p^2$ for $t\ge1$ and $\lambda_1(M)\le1$, we obtain
\[
 \frac12\sum_{\pm}\left(\int(1\pm e\cdot\xi)^pu^p\right)^{\frac2p}\ge\bigl(1+(2^{p-1}-1)\lambda_1(M)\bigr)^{\frac2p}-\frac{p-2}4\int\bigl[(e\cdot\xi)^2-\lambda_1(M)\bigr]^2u^p.
\]
On the other hand, $(t^{\frac p2})''\ge p(p-2)/4$ for $0<t<1$. We apply Taylor's formula to $t\mapsto t^{\frac p2}$ at $t=1-\lambda_1(M)$, evaluate it at $t=1-(e\cdot\xi)^2$ and integrate against $u^p$. Since $(t^{\frac2p})'\ge2/p$ for $0<t\le1$, this gives
\[
 \left(\int\bigl[1-(e\cdot\xi)^2\bigr]^{\frac p2}u^p\right)^{\frac2p}\ge1-\lambda_1(M)+\frac{p-2}4\int\bigl[(e\cdot\xi)^2-\lambda_1(M)\bigr]^2u^p.
\]
Adding the last two inequalities proves \eqref{eq:three-partition}. The function in the second assertion is concave since $2/p<1$, and its value at $y=1$ is $\alpha2^{1-\frac2p}=\alpha2^{\frac2n}=1$.
\end{proof}

As in Subsection~\ref{subsec:moment-estimates}, we estimate $\bar v$ and $\int\xi v$ by means of Lemma~\ref{lem:contact-moment-identities}. Here we choose the function $C$ in that lemma nonnegative, with a double zero at $s=1$; this is possible by the concavity of $s^{p-2}$.

\begin{proposition}\label{prop:global-positive-source-mean}
Let $n\ge7$ and
\[
 R(y)=(3-p)y+(p-2)y^2-y^{p-1},\qquad y\ge0 .
\]
Then $R\ge0$, $\bar v\le r$ and
\begin{equation}\label{eq:uppermass-contact-mass}
 a^{\frac p2}\left|\int\xi R(v)\right|\le\frac{6(p-2)}5(r-\bar v).
\end{equation}
Moreover, if $7\le n\le10$ and $r\ge2/3$, then
\begin{equation}\label{eq:uppermass-contact-moment}
 a^{\frac p2}\left|\int\xi R(v)\right|\le\frac1{36},\qquad a^{\frac p2}\int v^{p-1}\ge\bar v-a^p\left|\int\xi R(v)\right|^2 .
\end{equation}
\end{proposition}
\begin{proof}
Since $y^{p-2}\le1+(p-2)(y-1)$ for $y\ge0$, we have $R\ge0$. By Lemma~\ref{lem:three-partition}, the left side of \eqref{eq:three-partition} is at least $\alpha+(1-\alpha)\lambda_1(M)$. As $\beta\le2(p-2)(1-\alpha)$, it follows that
\[
 1-\lambda_1(M)\ge\left(1-\frac\beta{2(1-\alpha)}\right)r\ge(3-p)r .
\]
Integrating $R(v)\ge0$ and using $a\le1$, we get $a^{\frac p2}\int v^{p-1}\le(3-p)\bar v+(p-2)r$. Moreover, \eqref{eq:1-test} and \eqref{eq:physical-affine-amplitude} give $\bar v\le\bigl(1+\frac{p-2}6\bigr)a^{\frac p2}\int v^{p-1}$. Combining these two inequalities, we obtain
\[
 a^{\frac p2}\int v^{p-1}\le\frac{6r}{p+3}.
\]
Since $M_v\preceq(\int v^{p-1})I$ and $3n(1-\alpha)<6\log2<p+3$, this implies $\frac{n(1-\alpha)}2a^{\frac p2}M_v\preceq rI$. Together with $I-M\succeq(1-\lambda_1(M))I\succeq(3-p)rI$, we conclude that
\begin{equation}\label{eq:uppermass-matrix}
 [1+\alpha(p-2)](I-M)\succeq(3-p)\frac{n(1-\alpha)}2a^{\frac p2}M_v .
\end{equation}

We now take $C=R$ in Lemma~\ref{lem:contact-moment-identities}, that is, $c_0=c_p=0$, $c_1=3-p$ and $c_2=p-2$; note that $c_2/[p(1-\alpha)]=2/[n(1-\alpha)]$. By \eqref{eq:uppermass-matrix}, the last term in \eqref{eq:contact-mass-common} is nonnegative. By \eqref{eq:physical-affine-amplitude}, the factor in front of $R(v)$ in the integral in \eqref{eq:contact-mass-common} is at least $1+\alpha(p-2)-a^{\frac p2}(3-p)-[1+\alpha(p-2)](p-2)/6$. Since $R\ge0$ and
\[
 1+\alpha(p-2)-a^{\frac p2}(3-p)\ge(p-2)(1+\alpha),
\]
we obtain
\[
 a^{\frac p2}(p-2)r-\bigl[1-a^{\frac p2}(3-p)\bigr]\bar v\ge\left(1-\frac{1+\alpha(p-2)}{6(1+\alpha)}\right)a^{\frac p2}\int R(v)\ge\frac56a^{\frac p2}\left|\int\xi R(v)\right| .
\]
Since $a\le1$, the left side is at most $(p-2)(r-\bar v)$. This proves $\bar v\le r$ and \eqref{eq:uppermass-contact-mass}.

Suppose now that $7\le n\le10$ and $r\ge2/3$. We first show that
\begin{equation}\label{eq:uppermass-H-support}
 a^{\frac p2}\ge\frac78,\qquad M\preceq\frac38I,\qquad\frac{n(1-\alpha)}2M_v\preceq\frac15I.
\end{equation}
By \eqref{eq:energy-and-mass}, $a\ge3\alpha/(1+2\alpha)$, and $[3\alpha/(1+2\alpha)]^{\frac p2}>7/8$. At $\lambda_1(M)=3/8$ and at $\lambda_1(M)=1$, the left side of \eqref{eq:three-partition} is greater than $1-\frac23(1-\alpha-\beta/2)$, which is not smaller than the right side. By concavity, $\lambda_1(M)<3/8$. For every unit vector $e$, H\"older's inequality gives
\[
 \int(e\cdot\xi)^2v^{p-1}\le\left(\int(e\cdot\xi)^2v^p\right)^{1-\frac1p}\left(\int(e\cdot\xi)^2\right)^{\frac1p}\le\left(\frac3{8a^{\frac p2}}\right)^{1-\frac1p}(n+1)^{-\frac1p},
\]
and $n(1-\alpha)/2$ times the right side is less than $1/5$.

Taking $C=R$ in \eqref{eq:contact-vector-common}, we obtain
\begin{equation}\label{eq:uppermass-contact-vector}
 \bigl[1+\alpha(p-2)-a^{\frac p2}(3-p)\bigr]\int\xi v=-\frac{2a^{\frac p2}}{n(1-\alpha)}\left(I-M-\frac{n(1-\alpha)}2M_v\right)\frac ba-a^{\frac p2}\int\xi R(v).
\end{equation}
We substitute this expression for $\int\xi v$ into \eqref{eq:coordinate-test}, and then use \eqref{eq:1-test} to eliminate $\int\xi v^{p-1}$. This gives
\begin{align*}
 &\bigl[1+\alpha(p-2)-a^{\frac p2}(3-p)\bigr]\left(a^{\frac p2}\int v^{p-1}-\bar v\right)\\
 &\quad=\frac{a^{\frac p2}}{a^2}\left[\frac{2[1+\alpha(p-2)]}{n(1-\alpha)}b\cdot(I-M)b-a^{\frac p2}(3-p)b\cdot M_vb\right]+[1+\alpha(p-2)]\frac ba\cdot a^{\frac p2}\int\xi R(v).
\end{align*}
By \eqref{eq:uppermass-H-support} and $[1+\alpha(p-2)]/8\ge(3-p)/5$, the bracket on the right is at least $[1+\alpha(p-2)]|b|^2/[n(1-\alpha)]$. Minimizing the resulting quadratic polynomial in $|b|/a$ and using $n(1-\alpha)\le4(p-2)a^{\frac p2}$, we obtain
\[
 \bigl[1+\alpha(p-2)-a^{\frac p2}(3-p)\bigr]\left(a^{\frac p2}\int v^{p-1}-\bar v\right)\ge-(p-2)[1+\alpha(p-2)]a^p\left|\int\xi R(v)\right|^2 .
\]
This proves the second inequality in \eqref{eq:uppermass-contact-moment}, since $1+\alpha(p-2)-a^{\frac p2}(3-p)\ge(p-2)(1+\alpha)\ge(p-2)[1+\alpha(p-2)]$.

For the first inequality in \eqref{eq:uppermass-contact-moment}, we use Taylor's formula in the form
\[
 \frac{R(y)}{(p-2)(3-p)}=y(y-1)^2\int_0^1(1-t)[1+t(y-1)]^{p-4}dt .
\]
If $y\le1$, the right side is decreasing in $p$. If $y\ge1$, the same is true after division by $y^p$. As $p\ge5/2$, we may take $p=5/2$ in these two estimates to get
\[
 \frac{R(y)}{(p-2)(3-p)}\le
 \begin{cases}
 2y(1-\sqrt y)^2\le\frac18,&0\le y\le1,\\[1mm]
 2y^{p-\frac32}(1-\sqrt y)^2\le\frac8{27}y^p,&y\ge1.
 \end{cases}
\]
Fix a unit vector $e$ and a function $g$ with $0\le g\le1$. Since $\int(e\cdot\xi)=\int(e\cdot\xi)u^p=0$, we may replace $g$ by $g-1/2$ in the following integrals, and the Cauchy--Schwarz inequality and $\lambda_1(M)\le3/8$ give
\[
 \left|\int(e\cdot\xi)g\right|\le\frac12\int|e\cdot\xi|\le\frac1{2\sqrt{n+1}},\qquad
 \left|\int(e\cdot\xi)gu^p\right|\le\frac12\int|e\cdot\xi|u^p\le\frac12\sqrt{\frac38}.
\]
In the first inequality we take
\[
 g=\begin{cases}\dfrac{8R(v)}{(p-2)(3-p)},&v\le1,\\[2mm]0,&v>1,\end{cases}
\]
and in the second inequality we take
\[
 g=\begin{cases}0,&v\le1,\\[1mm]\dfrac{27R(v)}{8(p-2)(3-p)v^p},&v>1.\end{cases}
\]
By the bounds for $R$ above, both functions satisfy $0\le g\le1$. Since $u^p=a^{\frac p2}v^p$, we obtain
\[
 \left|\int_{\{v\le1\}}(e\cdot\xi)R(v)\right|\le\frac{(p-2)(3-p)}{16\sqrt{n+1}},\qquad
 a^{\frac p2}\left|\int_{\{v>1\}}(e\cdot\xi)R(v)\right|\le\frac{4(p-2)(3-p)}{27}\sqrt{\frac38}.
\]
Since $a\le1$, summing over the two regions gives
\[
 a^{\frac p2}\left|e\cdot\int\xi R(v)\right|\le\frac{(p-2)(3-p)}2\left[\frac1{8\sqrt{n+1}}+\frac8{27}\sqrt{\frac38}\right]<\frac1{36}.
\]
\end{proof}

The estimate $\bar v\le r$ gives $(r-\bar v^2)/(1-r)\ge r$. For a better estimate we shall compare two moments of $v$, that of order $p-1$ estimated in Proposition~\ref{prop:global-positive-source-mean} and that of order $3-p/2$ obtained by testing \eqref{eq:critical-equation} with $u^{3-p}$.

\begin{lemma}\label{lem:eight-ten-common-upper}
If $7\le n\le10$, then $r<2/3$.
\end{lemma}
\begin{proof}
Assume $r\ge2/3$. Recall that $\int v^2=r$, $\beta\|\nabla v\|_2^2=1-r$ and $\bar v\le r$. In comparing $\|v-\bar v\|_2^2$ with $\|\nabla v\|_2^2$ we separate the first harmonics from those of degree at least two. This gives
\begin{equation}\label{eq:uppermass-spectral}
 r(1-r)\le r-\bar v^2\le\frac{1-r}{2(n+1)\beta}+\frac{n+2}{2(n+1)}\|\Pi_1v\|_2^2 .
\end{equation}

We first estimate $\|\Pi_1v\|_2$. By \eqref{eq:conformal-first-moment} and \eqref{eq:gradient-first-moment},
\[
 \beta\int\xi\bigl[|\nabla v|^2-(n+1)v^2\bigr]=[I+\kappa(I-M)]\frac ba,\qquad\kappa=\frac{(n+2)[2(n+1)\alpha-n]}{2n^2(1-\alpha)} .
\]
By \eqref{eq:uppermass-H-support}, $M\preceq M+\frac{n(1-\alpha)}2M_v\preceq\frac23I$, and therefore
\[
 \left(I-M-\frac{n(1-\alpha)}2M_v\right)^2\preceq I-\frac43M .
\]
On the other hand, $I+\kappa(I-M)=\frac{\kappa+4}4I+\frac{3\kappa}4\bigl(I-\frac43M\bigr)$, and the arithmetic--geometric mean inequality gives
\[
 [I+\kappa(I-M)]^2\succeq\frac{3\kappa(\kappa+4)}4\left(I-\frac43M\right)\succeq\left(\frac{n+3}{2n(1-\alpha)}\right)^2\left(I-M-\frac{n(1-\alpha)}2M_v\right)^2,
\]
where we used $3\kappa(\kappa+4)\ge[(n+3)/(n(1-\alpha))]^2$ for $7\le n\le10$. We insert the resulting bound
\[
 \frac2{n(1-\alpha)}\left|\left(I-M-\frac{n(1-\alpha)}2M_v\right)\frac ba\right|\le\frac{4\beta}{n+3}\left|\int\xi\bigl[|\nabla v|^2-(n+1)v^2\bigr]\right|
\]
into \eqref{eq:uppermass-contact-vector}, and use $a\le1$ and
\[
 \int\xi\bigl[|\nabla v|^2-(n+1)(v-\bar v)^2\bigr]=\int\xi\bigl[|\nabla v|^2-(n+1)v^2\bigr]+2(n+1)\bar v\int\xi v .
\]
This gives
\[
 \left[1+\alpha(p-2)-a^{\frac p2}(3-p)-\frac{8(n+1)\beta\bar v}{n+3}\right]\left|\int\xi v\right|\le\frac{4\beta}{n+3}\left|\int\xi\bigl[|\nabla v|^2-(n+1)(v-\bar v)^2\bigr]\right|+a^{\frac p2}\left|\int\xi R(v)\right| .
\]
Since $a\le1$, $\bar v\le r$ and $(p-2)(1+\alpha)>32(n+1)\beta/[3(n+3)]$, the coefficient on the left is at least $(p-2)(1+\alpha)-8(n+1)\beta r/(n+3)>0$. As $\|\Pi_1v\|_2^2=(n+1)|\int\xi v|^2$, we arrive at
\begin{equation}\label{eq:uppermass-first-harmonic}
 \left[(p-2)(1+\alpha)-\frac{8(n+1)\beta r}{n+3}\right]\frac{\|\Pi_1v\|_2}{\sqrt{n+1}}\le\frac{4\beta}{n+3}\left|\int\xi\bigl[|\nabla v|^2-(n+1)(v-\bar v)^2\bigr]\right|+a^{\frac p2}\left|\int\xi R(v)\right| .
\end{equation}

Next we apply Lemma~\ref{lem:adjacent-sharp-product} to $v-\bar v$. Since $\beta\|\nabla(v-\bar v)\|_2^2=1-r$ and $\|v-\bar v\|_2^2=r-\bar v^2\ge r(1-r)$, we have $\beta(\|\nabla(v-\bar v)\|_2^2-n\|v-\bar v\|_2^2)\le(1-r)(1-n\beta r)$, and \eqref{eq:adjacent-sharp-product} gives
\begin{equation}\label{eq:uppermass-adjacent}
 \beta^2\left|\int\xi\bigl[|\nabla v|^2-(n+1)(v-\bar v)^2\bigr]\right|^2\le\frac{72(n+1)\beta}{35}(1-r)(1-n\beta r)\left[\frac{1-r}{2(n+1)\beta}+\frac{n+2}{2(n+1)}\|\Pi_1v\|_2^2-(r-\bar v^2)\right].
\end{equation}
By \eqref{eq:uppermass-spectral}, the bracket is nonnegative. Since $(p-2)(1+\alpha)>32(n+1)\beta/[3(n+3)]$, the function $r\mapsto(1-r)/[(p-2)(1+\alpha)-8(n+1)\beta r/(n+3)]^2$ decreases on $[2/3,1]$. Together with $1-n\beta r\le1-2n\beta/3$, this gives
\begin{equation}\label{eq:uppermass-ratio}
\begin{aligned}
 &\frac{16(n+1)}{(n+3)^2}\cdot\frac{72(n+1)\beta}{35}\cdot\frac{(1-r)(1-n\beta r)}{[(p-2)(1+\alpha)-8(n+1)\beta r/(n+3)]^2}\\
 &\qquad\le\frac{384(n+1)^2\beta(1-2n\beta/3)}{35(n+3)^2[(p-2)(1+\alpha)-16(n+1)\beta/(3(n+3))]^2}<\frac12 .
\end{aligned}
\end{equation}
We square \eqref{eq:uppermass-first-harmonic}, apply $(x+y)^2\le2x^2/s+y^2/(1-s/2)$ with $0<s<2$, insert \eqref{eq:uppermass-adjacent} and \eqref{eq:uppermass-ratio}, and replace $r$ by $1$ in the coefficient of $a^p|\int\xi R(v)|^2$. After rearranging, we obtain for every $0<s<2$
\begin{equation}\label{eq:uppermass-completed-square}
 r-\bar v^2+\left(s-\frac{n+2}{2(n+1)}\right)\|\Pi_1v\|_2^2\le\frac{1-r}{2(n+1)\beta}+\frac{2(n+1)s}{(2-s)[(p-2)(1+\alpha)-8(n+1)\beta/(n+3)]^2}a^p\left|\int\xi R(v)\right|^2 .
\end{equation}

We take $s=(n+2)/[2(n+1)]$ in \eqref{eq:uppermass-completed-square}. By \eqref{eq:uppermass-contact-mass} and \eqref{eq:uppermass-contact-moment}, $a^p|\int\xi R(v)|^2\le(p-2)(r-\bar v)/30$, and hence
\[
 r-\bar v^2\le\frac{1-r}{2(n+1)\beta}+\frac{(p-2)(n+1)(n+2)}{15(3n+2)[(p-2)(1+\alpha)-8(n+1)\beta/(n+3)]^2}(r-\bar v).
\]
For $7\le n\le10$, the coefficient of $r-\bar v$ is less than $7/20$ and $1/[2(n+1)\beta]<21/20$. Therefore $\bar v^2-7\bar v/20\ge(34r-21)/20\ge1/12$, so that $\bar v>1/2$. Subtracting $r(1-r)$ from both sides of the preceding inequality, we get
\[
 \left(r+\bar v-\frac7{20}\right)(r-\bar v)\le\left(\frac1{2(n+1)\beta}-r\right)(1-r).
\]
Since $r+\bar v-7/20>49/60$ and $r-\bar v\ge0$, it follows that $1/[2(n+1)\beta]\ge r\ge2/3$. For $n=7$ this is false, because $1/[2(n+1)\beta]=35/(64\alpha)<2/3$. Hence $8\le n\le10$. Using $r+\bar v-7/20>49/60$, $r\ge2/3$ and \eqref{eq:uppermass-contact-mass}, we obtain
\begin{equation}\label{eq:uppermass-mean-support}
 \frac{r-\bar v}{1-r}\le\frac{60}{49}\left(\frac1{2(n+1)\beta}-\frac23\right)\le\frac12,\qquad a^{\frac p2}\left|\int\xi R(v)\right|\le\frac{72(p-2)}{49}\left(\frac1{2(n+1)\beta}-\frac23\right)(1-r)\le\frac{1-r}3 .
\end{equation}

We are left with $8\le n\le10$. For the comparison of moments, test $v-\beta\Delta v=a^{\frac p2}(1+b\cdot\xi/a)v^{p-1}$ with $v^{3-p}$. By \eqref{eq:conformal-first-moment} and $a\le1$,
\[
 \int v^{4-p}+\frac{4(3-p)\beta}{(4-p)^2}\int\bigl|\nabla v^{\frac{4-p}2}\bigr|^2=a^{\frac p2}\int\left(1+\frac{b\cdot\xi}a\right)v^2\le r .
\]
Write $\delta_j=[1+4(3-p)\beta\lambda_j/(4-p)^2]^{-1}$. These are the eigenvalues of $(1-4(3-p)\beta\Delta/(4-p)^2)^{-1}$ in decreasing order. Expanding both factors in $\int v^{3-\frac p2}=\int v^{\frac{4-p}2}v$ in spherical harmonics, we get by Cauchy--Schwarz with weights $\delta_j^{-1}$ and $\delta_j$
\begin{equation}\label{eq:uppermass-moment-upper}
 \left(\int v^{3-\frac p2}\right)^2\le r\left[\bar v^2+\delta_2(r-\bar v^2)+(\delta_1-\delta_2)\|\Pi_1v\|_2^2\right].
\end{equation}
For a lower bound, note that $p-1\le3-p/2<2$ since $p\le8/3$. For fixed $y>0$, the function $t\mapsto y^t$ has a nonnegative fourth derivative. Hence the Lagrange interpolation at the nodes $t=1,p-1,2,p$ gives, for $y>0$,
\[
 y^{3-\frac p2}\ge y+\theta(y^{p-1}-y)+\mu(y^2-y)-\nu(y^p-y^2),
\]
where
\[
 \theta=\frac{3(p-2)(4-p)}{8(3-p)},\qquad\mu=\frac{(4-p)(8-3p)(2p-3)}{4(p-1)(3-p)},\qquad\nu=\frac{(4-p)(8-3p)}{8(p-1)} .
\]
For $n=8,9,10$ we have $\theta\ge1/2$ and $0\le4\nu\le\mu\le1/2$. Since $\bar v>1/2$ and $a^{\frac p2}|\int\xi R(v)|\le1/36$, we have $\theta(\bar v-a^p|\int\xi R(v)|^2)>\nu$. Hence \eqref{eq:uppermass-contact-moment} and $a\le1$ give
\[
 \theta\int v^{p-1}-\nu\int v^p=a^{-\frac p2}\left[\theta a^{\frac p2}\int v^{p-1}-\nu\right]\ge\theta\left(\bar v-a^p\left|\int\xi R(v)\right|^2\right)-\nu .
\]
Integrating the interpolation inequality at $y=v$ and using $\int v^2=r$, we obtain
\[
 \int v^{3-\frac p2}\ge\bar v+\mu(r-\bar v)-\nu(1-r)-\theta a^p\left|\int\xi R(v)\right|^2 .
\]
Since $\bar v+\mu(r-\bar v)\le r$, the inequality $(x-y)_+^2\ge x^2-2xy$ for $x,y\ge0$ and the bound $0\le r-\bar v\le(1-r)/2$ from \eqref{eq:uppermass-mean-support} give
\begin{align*}
 \left(\int v^{3-\frac p2}\right)^2
 &\ge\bar v^2+\mu(r^2-\bar v^2)-2r\left[\nu(1-r)+\theta a^p\left|\int\xi R(v)\right|^2\right]-(1-\mu)(r-\bar v)\bigl[\mu(r-\bar v)-2\nu(1-r)\bigr]\\
 &\ge\bar v^2+\mu(r^2-\bar v^2)-2r\left[\nu(1-r)+\theta a^p\left|\int\xi R(v)\right|^2\right]-\frac14(1-\mu)(\mu-4\nu)(1-r)^2 .
\end{align*}
We compare this with \eqref{eq:uppermass-moment-upper}, divide by $r$ and use $r-\bar v^2\ge r(1-r)$ and $r\ge2/3$. This gives
\begin{align*}
 &(1-r)\left[1-\mu-2\nu-\frac18(1-\mu)(\mu-4\nu)+\frac32(1-\mu)\left(r-\frac23\right)\right]\\
 &\qquad\le\left[\delta_2-1+\frac32(1-\mu)\right](r-\bar v^2)+(\delta_1-\delta_2)\|\Pi_1v\|_2^2+2\theta a^p\left|\int\xi R(v)\right|^2 .
\end{align*}
For $n=8,9,10$, the coefficient $\delta_2-1+\frac32(1-\mu)$ is positive. We multiply \eqref{eq:uppermass-completed-square} by this coefficient, with $s$ determined by
\[
 \left[\delta_2-1+\frac32(1-\mu)\right]\left(s-\frac{n+2}{2(n+1)}\right)=\delta_1-\delta_2,
\]
which gives $s\in(0,2)$. Adding the two inequalities now eliminates both $r-\bar v^2$ and $\|\Pi_1v\|_2^2$, leaving
\begin{align*}
 &(1-r)\left[1-\mu-2\nu-\frac18(1-\mu)(\mu-4\nu)-\frac{\delta_2-1+\frac32(1-\mu)}{2(n+1)\beta}+\frac32(1-\mu)\left(r-\frac23\right)\right]\\
 &\qquad\le\left[\frac{2(n+1)s\bigl(\delta_2-1+\frac32(1-\mu)\bigr)}{(2-s)[(p-2)(1+\alpha)-8(n+1)\beta/(n+3)]^2}+2\theta\right]a^p\left|\int\xi R(v)\right|^2 .
\end{align*}
For each of $n=8,9,10$, direct evaluation shows that the coefficient of $a^p|\int\xi R(v)|^2$ is less than $24$ and that
\[
 1-\mu-2\nu-\frac18(1-\mu)(\mu-4\nu)-\frac{\delta_2-1+\frac32(1-\mu)}{2(n+1)\beta}>\frac1{18} .
\]
The coefficient of $r-\frac23$ is $\frac32(1-\mu)\ge\frac34$. As $r\ge2/3$, the bracket on the left is at least $\frac1{18}+\frac34(r-\frac23)\ge\frac23(r-\frac7{12})$. Applying \eqref{eq:uppermass-contact-moment} and \eqref{eq:uppermass-mean-support} now yields
\[
 r-\frac7{12}<\frac{36}{1-r}a^p\left|\int\xi R(v)\right|^2\le\min\left\{\frac1{36(1-r)},4(1-r)\right\}.
\]
But the minimum on the right is convex on $[2/3,11/12]$ and on $[11/12,1]$, with its value at $1$ understood by continuity. At all three endpoints it is bounded above by $r-7/12$, a contradiction.
\end{proof}

\subsection{The fourth-order estimate}\label{subsec:fourth-order}

We prove the opposite bound $r>2/3$ for $n=7,8$. The defect we estimate now has exponent $4/n$, in place of $2/n$ in Section~\ref{sec:dimensions-three-through-six}. Before applying the dual Sobolev inequality of order four we use the equation for $u$ to bound the Paneitz energy of $u^{\frac{n-4}{n-2}}$.

\begin{lemma}\label{lem:fourth-order-pointwise}
Let $n>4$ and
\[
 \mathcal P=\left(1-\frac{4\Delta}{n(n-2)}\right)\left(1-\frac{4\Delta}{(n-4)(n+2)}\right).
\]
If $u$ is smooth and positive on $\Sn$, then
\[
 \int u^{\frac{n-4}{n-2}}\mathcal Pu^{\frac{n-4}{n-2}}\le\int u^{\frac{2(n-4)}{n-2}}\left(1-\frac{4\Delta u}{n(n-2)u}\right)^2 .
\]
\end{lemma}
\begin{proof}
For a smooth function $V>0$ and $\chi\in\R$, integrating the divergence of $|\nabla V|^2\nabla V/V$ and using the integrated Bochner formula gives
\begin{equation}\label{eq:trace-free-square}
\begin{aligned}
 \frac n{n-1}\int\left|(\nabla^2V)_0-\chi\frac{(\nabla V\otimes\nabla V)_0}V\right|^2
 &=\int(\Delta V)^2-n\int|\nabla V|^2\\
 &\quad+\frac{(n+2)\chi}{n-1}\int\frac{\Delta V|\nabla V|^2}V+\chi\left(\chi-\frac n{n-1}\right)\int\frac{|\nabla V|^4}{V^2},
\end{aligned}
\end{equation}
where the subscript $0$ denotes the trace-free part. We take $V=u^{\frac{n-4}{n-2}}$ and $\chi=\frac{n-2}{n-4}$. Since $u=V^{\frac{n-2}{n-4}}$, we have
\[
 \frac{V\Delta u}u=\frac{n-2}{n-4}\Delta V+\frac{2(n-2)}{(n-4)^2}\frac{|\nabla V|^2}V .
\]
Inserting this identity into the right side of the claimed inequality and using \eqref{eq:trace-free-square}, we obtain
\begin{align*}
 &\int V^2\left(1-\frac{4\Delta u}{n(n-2)u}\right)^2-\int V\mathcal PV\\
 &\quad=\frac{64}{n(n-2)(n+2)(n-4)^2}\int\left|(\nabla^2V)_0-\frac{n-2}{n-4}\frac{(\nabla V\otimes\nabla V)_0}V\right|^2\ge0.\qedhere
\end{align*}
\end{proof}

We apply Lemma~\ref{lem:fourth-order-pointwise} to the solution $u$. Since $4/[n(n-2)]=\beta/\alpha$, \eqref{eq:critical-equation} gives
\[
 1-\frac{4\Delta u}{n(n-2)u}=\frac{(a+b\cdot\xi)u^{p-2}-(1-\alpha)}\alpha .
\]
As $u^{\frac{2(n-4)}{n-2}}=u^{4-p}$, we obtain
\begin{equation}\label{eq:fourth-order-primal}
 \alpha^2\int u^{\frac{n-4}{n-2}}\mathcal Pu^{\frac{n-4}{n-2}}\le\int\bigl[a+b\cdot\xi-(1-\alpha)u^{2-p}\bigr]^2u^p .
\end{equation}
Moreover, testing \eqref{eq:critical-equation} with $u^{3-p}$ gives
\begin{equation}\label{eq:fourth-moments}
 \beta\int\bigl|\nabla u^{\frac{n-4}{n-2}}\bigr|^2=\frac{(n-4)^2}{(n-2)(n-6)}\left[\int(a+b\cdot\xi)u^2-\int u^{4-p}\right].
\end{equation}
In the proof of Proposition~\ref{prop:seven-eight-lower} below, we add a multiple of \eqref{eq:fourth-moments} to \eqref{eq:fourth-order-primal} so that the terms containing $\int u^{4-p}$ cancel. The multiple is chosen in Lemma~\ref{lem:fourth-projection-common} by comparing eigenvalues on harmonics of degree at least two.

We now assume that $n=7,8$. The kernel of $\mathcal P^{-1}$ is a positive multiple of $(1-\xi\cdot\zeta)^{2-\frac n2}$, and the sharp Hardy--Littlewood--Sobolev inequality \cite{Lieb,FrankLieb} gives
\[
 \langle f,\mathcal P^{-1}f\rangle\le\|f\|_{\frac{2n}{n+4}}^2 .
\]
As in Lemma~\ref{lem:common-inverse-covariance}, we apply this inequality to the positive and negative parts of $(e\cdot\xi)u^{\frac{n+4}{n-2}}$ and average over $e$; for the estimate below we retain two more moments of $|e\cdot\xi|$. Let $\mathcal G$ be the operator whose kernel is the kernel of $\mathcal P^{-1}$ multiplied by
\begin{equation}\label{eq:angular-minorant}
 \xi\cdot\zeta+\frac8{3\pi}\left(\frac{1-\xi\cdot\zeta}2\right)^{\frac32}\left(1+\frac{1-\xi\cdot\zeta}{20}\right),
\end{equation}
and let $\mathcal G_j$ be its eigenvalue on harmonics of degree $j$.

\begin{lemma}\label{lem:fourth-angular-average}
For $0\le s\le(n-4)/4$ we have
\begin{equation}\label{eq:angular-average}
 \frac1{\alpha^2}\bigl\langle u^{\frac{n+4}{n-2}},\mathcal Gu^{\frac{n+4}{n-2}}\bigr\rangle\le\left[\frac2\pi+\left(1-\frac2\pi\right)\tr(M^2)+s\left(\left(\frac{16}{9\sqrt3}-1\right)\tr(M^2)-\frac{1-\tr(M^2)}{8\pi}\right)\right]^{\frac4n}.
\end{equation}
\end{lemma}
\begin{proof}
Let $e$ be a standard Gaussian vector in $\R^{n+1}$, and denote by $\mathbb E$ the expectation with respect to $e$. Since $\int(e\cdot\xi)_\pm u^p=\frac12\int|e\cdot\xi|u^p$ and $\bigl(u^{\frac{n+4}{n-2}}\bigr)^{\frac{2n}{n+4}}=u^p$, H\"older's inequality gives
\begin{align*}
 &\sum_\pm\bigl\|(e\cdot\xi)_\pm u^{\frac{n+4}{n-2}}\bigr\|_{\frac{2n}{n+4}}^2\\
 &\quad\le\left(\frac12\int|e\cdot\xi|u^p\right)^{\frac4n(2-s)}\sum_\pm\left(\int(e\cdot\xi)_\pm^{\frac43}u^p\int(e\cdot\xi)_\pm^{\frac53}u^p\right)^{\frac{4s}n}\left(\int(e\cdot\xi)_\pm^2u^p\right)^{1-\frac4n(1+s)}\\
 &\quad\le\alpha^2\left(\int|e\cdot\xi|u^p\right)^{\frac4n(2-s)}\left(\int|e\cdot\xi|^{\frac43}u^p\int|e\cdot\xi|^{\frac53}u^p\right)^{\frac{4s}n}\left(\int(e\cdot\xi)^2u^p\right)^{1-\frac4n(1+s)}.
\end{align*}
For the first inequality, observe that the exponents sum to $1+\frac4n$, with total power two on $(e\cdot\xi)_\pm$. For the second we sum over the signs by H\"older's inequality. The factor $2^{\frac4n(1-s)}$ thus obtained combines with the power of $1/2$ in the preceding line to give $2^{-\frac4n}=\alpha^2$.

We compute $\Phi_j(t)=\mathbb E\bigl(|e\cdot\xi||e\cdot\zeta|^j\bigr)$ for $j\in\{1,\frac43\}$, where $\xi,\zeta\in\Sn$ and $t=\xi\cdot\zeta\in(-1,1)$. Denote by $\varrho_t(x,y)$ the density of the centered Gaussian pair $(e\cdot\xi,e\cdot\zeta)$ with unit variances and correlation $t$. Using $\partial_t\varrho_t=\partial_x\partial_y\varrho_t$ and integrating twice by parts in $x$, we have
\[
 \Phi_j''(t)=2\int_{\R}|y|^j\partial_y^2\varrho_t(0,y)dy=j\Phi_j(0)(1-t^2)^{\frac j2-1},
\]
where the last equality follows from $\mathbb E|e\cdot\zeta|^{j+2}=(j+1)\mathbb E|e\cdot\zeta|^j$. In particular, $\Phi_1(t)=2(\sqrt{1-t^2}+t\arcsin t)/\pi$ and
\[
 \mathbb E\sum_\pm(e\cdot\xi)_\pm(e\cdot\zeta)_\pm=\frac{t+\Phi_1(t)}2\ge t+\frac8{3\pi}\left(\frac{1-t}2\right)^{\frac32}\left(1+\frac{1-t}{20}\right).
\]
For the inequality, use $(1+t)^{-\frac12}\ge2^{-\frac12}[1+(1-t)/4]$ in the formula for $\Phi_1''$ and integrate twice, observing that the two sides agree to first order at $t=1$. We apply the dual inequality to $(e\cdot\xi)_\pm u^{\frac{n+4}{n-2}}$, sum over the two signs and take expectations. On the left we use the preceding estimate, as both $u$ and the kernel of $\mathcal P^{-1}$ are positive. On the right we use H\"older's inequality with respect to $e$ and $\mathbb E\int(e\cdot\xi)^2u^p=1$. This gives
\[
 \frac1{\alpha^2}\bigl\langle u^{\frac{n+4}{n-2}},\mathcal Gu^{\frac{n+4}{n-2}}\bigr\rangle\le\left[\left(\mathbb E\Bigl(\int|e\cdot\xi|u^p\Bigr)^2\right)^{1-s}\left(\mathbb E\Bigl(\int|e\cdot\xi|u^p\int|e\cdot\xi|^{\frac43}u^p\Bigr)\mathbb E\int|e\cdot\xi|^{\frac53}u^p\right)^s\right]^{\frac4n}.
\]

The evenness of $\Phi_j$ and the expression for $\Phi_j''$ give a series in $t^2$ with nonnegative coefficients. In particular $\Phi_j(t)\le(1-t^2)\Phi_j(0)+t^2\Phi_j(1)$. Taking $j=1$ and using $\Phi_1(0)=2/\pi$, $\Phi_1(1)=1$ and $\iint(\xi\cdot\zeta)^2u^p(\xi)u^p(\zeta)=\tr(M^2)$, we find
\[
 \mathbb E\Bigl(\int|e\cdot\xi|u^p\Bigr)^2\le\frac2\pi+\left(1-\frac2\pi\right)\tr(M^2).
\]
For $j=4/3$, the Gaussian moment formula and the reflection formula give
\[
 \Phi_{\frac43}(1)\mathbb E\int|e\cdot\xi|^{\frac53}u^p=\frac4\pi\Gamma\left(\frac53\right)\Gamma\left(\frac43\right)=\frac{16}{9\sqrt3}.
\]
Using polar coordinates at $t=0$ and $\bigl(\frac{1+y}2\bigr)^{\frac16}\le1-\frac{1-y}{12}-\frac{5(1-y)^2}{288}$ for $0\le y\le1$, we obtain
\[
 \frac{\Phi_{\frac43}(0)}{\Phi_{\frac43}(1)}=\frac2\pi\int_0^1(1-y^2)^{\frac16}dy\le\frac{2^{\frac76}}\pi\left(\frac67-\frac1{26}-\frac5{912}\right).
\]
Hence $\Phi_{\frac43}(0)\mathbb E\int|e\cdot\xi|^{\frac53}u^p\le15/(8\pi)$, and therefore
\[
 \mathbb E\Bigl(\int|e\cdot\xi|u^p\int|e\cdot\xi|^{\frac43}u^p\Bigr)\mathbb E\int|e\cdot\xi|^{\frac53}u^p\le\frac{15}{8\pi}\bigl(1-\tr(M^2)\bigr)+\frac{16}{9\sqrt3}\tr(M^2).
\]
The arithmetic--geometric mean inequality now gives \eqref{eq:angular-average}.
\end{proof}

To compute $\mathcal G_j$, we use the Funk--Hecke formula as in the proof of Lemma~\ref{lem:low-spectral-order}. For $x\ge0$, the operator whose kernel is the kernel of $\mathcal P^{-1}$ multiplied by $\bigl(\frac{1-\xi\cdot\zeta}2\bigr)^x$ has the eigenvalue
\begin{equation}\label{eq:angular-funk-hecke}
 \frac{\Gamma(2+x)\Gamma(\frac n2+2)}{\Gamma(\frac n2+2+x)}\prod_{i=0}^{j-1}\frac{2i+n-4-2x}{2i+n+4+2x}
\end{equation}
on harmonics of degree $j$. For $x=0$ this equals $1/\mathcal P_j$, where $\mathcal P_j$ denotes the eigenvalue of $\mathcal P$ on harmonics of degree $j$. Since \eqref{eq:angular-minorant} equals
\[
 1-2\cdot\frac{1-\xi\cdot\zeta}2+\frac8{3\pi}\left[\left(\frac{1-\xi\cdot\zeta}2\right)^{\frac32}+\frac1{10}\left(\frac{1-\xi\cdot\zeta}2\right)^{\frac52}\right],
\]
$\mathcal G_j$ is obtained by combining the values of \eqref{eq:angular-funk-hecke} at $x=0,1,\frac32,\frac52$ with the coefficients $1,-2,\frac8{3\pi},\frac4{15\pi}$.

\begin{lemma}\label{lem:fourth-projection-common}
Let $n=7,8$, and let $c$ be the larger of the two numbers
\[
 \frac{8(n-6)\alpha}{(n-4)(n+2)},\qquad
 \frac{\alpha^2(\mathcal G_2^{-1}-\mathcal P_2)+(1-\alpha)^2}{(n-4)^2/[(n-2)(n-6)]+2(n+1)\beta}.
\]
Then the operator
\[
 \mathcal B=\alpha^2\mathcal P+c\left(\frac{(n-4)^2}{(n-2)(n-6)}-\beta\Delta\right)-(1-\alpha)^2
\]
has eigenvalues $\mathcal B_j\ge\mathcal B_0>1$, where $\mathcal B_j$ denotes the eigenvalue on harmonics of degree $j$. Moreover, $\mathcal G_j>0$ for every $j$, and the numbers
\[
 \gamma_0=\frac1{\mathcal B_0}-\frac{\mathcal G_0}{\alpha^2},\qquad\gamma_1=(n+1)\left(\frac1{\mathcal B_1}-\frac{\mathcal G_1}{\alpha^2}\right)
\]
satisfy $\gamma_0>\gamma_1>1/16$. Consequently, for every $f\in L^2(\Sn)$,
\begin{equation}\label{eq:fourth-inverse-bound}
 \langle f,\mathcal B^{-1}f\rangle\le\frac{\langle f,\mathcal Gf\rangle}{\alpha^2}+\gamma_0\left(\int f\right)^2+\gamma_1\left|\int\xi f\right|^2 .
\end{equation}
\end{lemma}
\begin{proof}
By \eqref{eq:angular-funk-hecke}, for $n=7$ we have
\[
 \mathcal P_j\mathcal G_j=1-\frac8{4\lambda_j+11}\quad(j\ge2),\qquad\mathcal G_0=\frac3{11}+\frac{441}{2048},\qquad\mathcal G_1=\frac{31}{143}-\frac{21}{16384},
\]
and for $n=8$,
\[
 \mathcal P_j\mathcal G_j=1-\frac4{\lambda_j+6}+\varepsilon_j,\qquad\varepsilon_j=\frac{76800\mathcal P_j}{\pi\prod_{i=0}^6(2j+2i+1)}\left(1-\frac7{10(2j-1)(2j+15)}\right).
\]
In particular, $\mathcal G_j>0$. For $j\ge2$, the inequality $\mathcal G_j/\alpha^2\ge1/\mathcal B_j$ is equivalent to
\[
 c\left(\beta\lambda_j+\frac{(n-4)^2}{(n-2)(n-6)}\right)-(1-\alpha)^2\ge\alpha^2\left(\frac1{\mathcal G_j}-\mathcal P_j\right).
\]
By the choice of $c$, it holds for $j=2$. Moreover, the left side minus $\frac{8(n-6)\alpha\beta}{(n-4)(n+2)}\lambda_j$ is nondecreasing in $j$, since $c\ge\frac{8(n-6)\alpha}{(n-4)(n+2)}$. It therefore suffices to show that, for $j\ge3$,
\[
 \frac1{\mathcal G_j}-\mathcal P_j-\frac{8(n-6)\beta\lambda_j}{(n-4)(n+2)\alpha}\le\frac1{\mathcal G_2}-\mathcal P_2-\frac{8(n-6)\beta\lambda_2}{(n-4)(n+2)\alpha}.
\]
For $n=7$, the left side equals $\frac8{945}\bigl(59+\frac{768}{4\lambda_j+3}\bigr)$ for every $j\ge2$, which decreases in $j$. For $n=8$ and $j\ge3$, the left side is at most
\[
 \frac23\left(1+\frac4{\lambda_j+2}\right)-\frac{\mathcal P_j\varepsilon_j}{1+\varepsilon_j}<\frac34-\frac1{10},
\]
while the right side is larger than $3/4-1/10$. Indeed, $\mathcal P_j\varepsilon_j$ increases for $j\ge3$, since $(j+6)^2(2j+1)>(j+2)^2(2j+15)$, and $1/(\mathcal P_3\varepsilon_3)+1/\mathcal P_3<10$.

Finally, $\mathcal B_j\ge\mathcal B_0=1+c(n-4)^2/[(n-2)(n-6)]-2(1-\alpha)>1$, and the inequalities for $\gamma_0$ and $\gamma_1$ follow by substitution. Since $\|\Pi_0f\|_2^2=(\int f)^2$ and $\|\Pi_1f\|_2^2=(n+1)|\int\xi f|^2$, expanding $f$ in spherical harmonics gives \eqref{eq:fourth-inverse-bound}.
\end{proof}

\begin{proposition}\label{prop:seven-eight-lower}
If $n=7,8$, then $r>2/3$.
\end{proposition}
\begin{proof}
Suppose that $r\le2/3$. We first bound
\[
 1-\frac1{\alpha^2}\bigl\langle u^{\frac{n+4}{n-2}},\mathcal Gu^{\frac{n+4}{n-2}}\bigr\rangle
\]
from above. The quantity $\langle u^{\frac{n-4}{n-2}},\mathcal Bu^{\frac{n-4}{n-2}}\rangle$ is the sum of the left side of \eqref{eq:fourth-order-primal}, $c$ times the left side of \eqref{eq:fourth-moments}, and $[c(n-4)^2/((n-2)(n-6))-(1-\alpha)^2]\int u^{4-p}$. We bound the first two terms by the right sides of \eqref{eq:fourth-order-primal} and \eqref{eq:fourth-moments}. Then the terms containing $\int u^{4-p}$ cancel, and $\int(a+b\cdot\xi)u^2$ appears with the coefficient $c(n-4)^2/[(n-2)(n-6)]-2(1-\alpha)=\mathcal B_0-1$. Using $\int(a+b\cdot\xi)^2u^p=a^2+b\cdot Mb$ and \eqref{eq:conformal-first-moment}, we obtain
\begin{equation}\label{eq:fourth-primal-bound}
 \bigl\langle u^{\frac{n-4}{n-2}},\mathcal Bu^{\frac{n-4}{n-2}}\bigr\rangle\le a^2[1+(\mathcal B_0-1)r]+b\cdot Mb-\frac{\mathcal B_0-1}{p(1-\alpha)}b\cdot(I-M)b .
\end{equation}
Since $\mathcal B$ is positive, $\langle f,\mathcal B^{-1}f\rangle\ge2\langle f,g\rangle-\langle g,\mathcal Bg\rangle$ for all functions $f$ and $g$. We take $f=au^{\frac{n+4}{n-2}}$ and $g=u^{\frac{n-4}{n-2}}/(a[1+(\mathcal B_0-1)r])$, so that $\langle f,g\rangle=1/[1+(\mathcal B_0-1)r]$. Combining \eqref{eq:fourth-primal-bound}, \eqref{eq:fourth-inverse-bound}, $a\le1$ and $\mathcal G_j>0$, we obtain
\begin{equation}\label{eq:fourth-two-mode}
\begin{aligned}
 1-\frac1{\alpha^2}\bigl\langle u^{\frac{n+4}{n-2}},\mathcal Gu^{\frac{n+4}{n-2}}\bigr\rangle\le{}&\frac{(\mathcal B_0-1)r}{1+(\mathcal B_0-1)r}+\frac{b\cdot Mb-(\mathcal B_0-1)b\cdot(I-M)b/[p(1-\alpha)]}{a^2[1+(\mathcal B_0-1)r]^2}\\
 &+\gamma_0\left(a\int u^{\frac{n+4}{n-2}}\right)^2+\gamma_1\left|a\int\xi u^{\frac{n+4}{n-2}}\right|^2 .
\end{aligned}
\end{equation}

We estimate the last two terms in \eqref{eq:fourth-two-mode} together. We claim that
\begin{equation}\label{eq:fourth-first-moment}
 \gamma_0\left(a\int u^{\frac{n+4}{n-2}}\right)^2+\gamma_1\left|a\int\xi u^{\frac{n+4}{n-2}}\right|^2\le\gamma_0r^{\frac{n-4}2}+\frac{\gamma_1}{a^2}\left|\int\xi u^2\right|^2+\frac{r(2/3-r)}{50}.
\end{equation}
If $n=8$, then $u^{\frac{n+4}{n-2}}=u^2$. Thus $\int u^2=ar$ and $a\le1$ give \eqref{eq:fourth-first-moment} directly. Suppose $n=7$. Choose a unit vector $e$ such that $\int\xi u^{\frac{11}5}=|\int\xi u^{\frac{11}5}|e$, and set $y=e\cdot\int\xi u^2/(ar)$, so that $|y|\le1$. The measures $(1\pm e\cdot\xi)u^pd\sigma$ are probability measures, $u^{\frac{11}5}=u^p(u^{-\frac45})^{\frac34}$ and $\int(1\pm e\cdot\xi)u^pu^{-\frac45}=ar(1\pm y)$. Hence Jensen's inequality and $a\le1$ give
\[
 a\int u^{\frac{11}5}\pm a\left|\int\xi u^{\frac{11}5}\right|\le r^{\frac34}(1\pm y)^{\frac34}.
\]
Writing the left side of \eqref{eq:fourth-first-moment} in terms of the sum and difference above and recalling that $\gamma_0>\gamma_1$, we bound it by
\[
 r^{\frac32}\left[\frac{\gamma_0+\gamma_1}4\bigl((1+y)^{\frac32}+(1-y)^{\frac32}\bigr)+\frac{\gamma_0-\gamma_1}2(1-y^2)^{\frac34}\right]\le r^{\frac32}\left(\gamma_0+\frac{y^2}{50}\right).
\]
The last step uses the chord bound $1+(\sqrt2-1)y^2$ for the average of $(1\pm y)^{\frac32}$, which is convex in $y^2$ by the binomial expansion, and the tangent bound $(1-y^2)^{\frac34}\le1-\frac34y^2$. To finish, note that $\gamma_1>1/16$ gives $\sqrt r/50\le\gamma_1r+(2/3-r)/50$. Multiplying by $ry^2$ and using $r|y|\le|\int\xi u^2|/a$ and $|y|\le1$ proves \eqref{eq:fourth-first-moment}.

Recall from the proof of \eqref{eq:uppermass-H-support} that the left side of \eqref{eq:three-partition} exceeds $1-\frac23(1-\alpha-\beta/2)$ at $\lambda_1(M)=3/8$. By Lemma~\ref{lem:three-partition} it lies above the chord joining its values there and at $\lambda_1(M)=1$. Thus $r\le2/3$ gives $\lambda_1(M)\le1-3r/4$, whence $b\cdot Mb\le(1-3r/4)|b|^2$. Also, by \eqref{eq:conformal-first-moment} and $(I-M)^2\preceq I-M$, we have $|\int\xi u^2|^2\le b\cdot(I-M)b/[p^2(1-\alpha)^2]$. Substituting these estimates and \eqref{eq:fourth-first-moment} into \eqref{eq:fourth-two-mode}, we use $1+(\mathcal B_0-1)r\le(1+2\mathcal B_0)/3$ and divide by $r$. For $b\ne0$ and $y=b\cdot Mb/|b|^2$ this gives
\begin{align*}
 \frac1r\left(1-\frac{\langle u^{\frac{n+4}{n-2}},\mathcal Gu^{\frac{n+4}{n-2}}\rangle}{\alpha^2}\right)\le{}&\frac{\mathcal B_0-1}{1+(\mathcal B_0-1)r}+\gamma_0r^{\frac{n-6}2}+\frac{2/3-r}{50}\\
 &+\frac{|b|^2}{a^2r[1+(\mathcal B_0-1)r]^2}\left[y+\left(\frac{\gamma_1(1+2\mathcal B_0)^2}{9p^2(1-\alpha)^2}-\frac{\mathcal B_0-1}{p(1-\alpha)}\right)(1-y)\right],
\end{align*}
and the last term is absent if $b=0$. By \eqref{eq:source-completion}, $|b|^2/(a^2r)\le p^2(1-\alpha)(1-r)\Psi(y)$. The function
\[
 y\mapsto p^2(1-\alpha)\Psi(y)\left[y+\left(\frac{\gamma_1(1+2\mathcal B_0)^2}{9p^2(1-\alpha)^2}-\frac{\mathcal B_0-1}{p(1-\alpha)}\right)(1-y)\right]
\]
has the values $\beta[\gamma_1(1+2\mathcal B_0)^2/(9(1-\alpha))-p(\mathcal B_0-1)]$ and $p^2(1-\alpha)\Psi(1)$ at $y=0$ and $y=1$, respectively. Both values are positive, and the second one is larger. Moreover, the function lies below its chord on $[0,1]$: multiplying the difference by $[1+(p-1)y]^2$ gives $y(1-y)$ times an affine function of $y$ which is positive at $y=0$ and at $y=1$. Since the chord increases and $y\le1-3r/4$, we arrive at
\begin{equation}\label{eq:fourth-defect-upper}
\begin{aligned}
 \frac1r\left(1-\frac{\langle u^{\frac{n+4}{n-2}},\mathcal Gu^{\frac{n+4}{n-2}}\rangle}{\alpha^2}\right)\le{}&\frac{\mathcal B_0-1}{1+(\mathcal B_0-1)r}+\gamma_0r^{\frac{n-6}2}+\frac{2/3-r}{50}+\frac{1-r}{[1+(\mathcal B_0-1)r]^2}\\
 &\times\left[\frac{3r}4\beta\left(\frac{\gamma_1(1+2\mathcal B_0)^2}{9(1-\alpha)}-p(\mathcal B_0-1)\right)+\left(1-\frac{3r}4\right)p^2(1-\alpha)\Psi(1)\right].
\end{aligned}
\end{equation}
The right side of \eqref{eq:fourth-defect-upper} increases with $r$ on $(0,2/3]$. Indeed, its derivative with respect to $r$ is at least
\[
 \frac{n-6}2\gamma_0\left(\frac23\right)^{\frac{n-8}2}-(\mathcal B_0-1)^2-\frac1{50}-\left(2\mathcal B_0-\frac14\right)p^2(1-\alpha)\Psi(1)+\frac34\beta\left(\frac{\gamma_1(1+2\mathcal B_0)^2}{9(1-\alpha)}-p(\mathcal B_0-1)\right),
\]
which is positive. Let $U$ be the value of the right side of \eqref{eq:fourth-defect-upper} at $r=2/3$. Then
\[
 1-\frac1{\alpha^2}\bigl\langle u^{\frac{n+4}{n-2}},\mathcal Gu^{\frac{n+4}{n-2}}\bigr\rangle\le Ur,\qquad0<\frac{2U}3<1 .
\]

We now bound the same quantity from below. Using $(\lambda_1(M)+\lambda_2(M))^2\ge\lambda_1(M)+\lambda_2(M)-1/4$ in \eqref{eq:compact-low-orthants}, we obtain
\begin{equation}\label{eq:fourth-two-eigenvalues}
 \lambda_1(M)+\lambda_2(M)\le\frac{\frac{3^{\frac p2-1}-1}{3^{1-\frac2p}-1}\left[\frac{1-(1-\alpha-\beta/2)r}\alpha-1\right]+\frac14\binom{p/2}4}{\binom{p/2}2+\binom{p/2}4}.
\end{equation}
Since $3r/4\le\min\{1-\lambda_1(M),1/2\}$, \eqref{eq:low-trace-upper} with $y=3r/4$ gives
\begin{equation}\label{eq:fourth-trace-lower}
 1-\tr(M^2)\ge\frac{3r}4\left[3-\frac{3r}2-\lambda_1(M)-\lambda_2(M)\right],
\end{equation}
and we bound $\lambda_1(M)+\lambda_2(M)$ by the right side of \eqref{eq:fourth-two-eigenvalues}. The resulting lower bound for $1-\tr(M^2)$, divided by $r$, is an affine decreasing function of $r$. Taking $s=3(n-4)r/8$ in \eqref{eq:angular-average} and using the upper bound $Ur$, we get
\begin{align*}
 &\left(1-\frac2\pi\right)\frac{1-\tr(M^2)}r+\frac{3(n-4)}8\left[\frac{1-\tr(M^2)}{8\pi}-\left(\frac{16}{9\sqrt3}-1\right)\tr(M^2)\right]\\
 &\qquad\le\frac{1-(1-Ur)^{\frac n4}}r=\frac{nU}4\int_0^1(1-Urt)^{\frac{n-4}4}dt\le\frac{nU}4\left(1-\frac{n-4}8Ur\right),
\end{align*}
where the last inequality follows from $(1-x)^{\frac{n-4}4}\le1-\frac{n-4}4x$ for $0\le x\le1$. The left side increases with $1-\tr(M^2)$, so we may replace $1-\tr(M^2)$ by the lower bound obtained from \eqref{eq:fourth-trace-lower} and \eqref{eq:fourth-two-eigenvalues}. After this replacement, the left side is a concave function of $r$, and it suffices to compare both sides as $r\to0$ and at $r=2/3$. As $r\to0$, the lower bound divided by $r$ tends to $\frac34$ times the difference of $3$ and the right side of \eqref{eq:fourth-two-eigenvalues} at $r=0$. At $r=2/3$, the lower bound equals one minus half of the right side of \eqref{eq:fourth-two-eigenvalues} at $r=2/3$. Substituting these values and using Lemma~\ref{lem:elementary-enclosures}, we find that the left side is strictly larger at both endpoints. This is a contradiction.
\end{proof}

\begin{remark}\label{rem:fourth-order-range}
As in Remark~\ref{rem:averaging-loss}, the effect of the factor $\xi\cdot\zeta$ in \eqref{eq:angular-minorant} can be read off from \eqref{eq:angular-funk-hecke}. Since $\xi\cdot\zeta=1-2\cdot\frac{1-\xi\cdot\zeta}2$, multiplying the kernel of $\mathcal P^{-1}$ by $\xi\cdot\zeta$ multiplies its eigenvalue on harmonics of degree $j\ge1$ by
\[
 1-\frac{2(n-6)}{\lambda_j+(n-6)(n+4)/4},
\]
which is less than one if and only if $n>6$. The restriction $n>6$ also ensures that $3-p>0$, so that the factor $(n-4)^2/[(n-2)(n-6)]$ in \eqref{eq:fourth-moments} is positive. The restriction $n\le8$ is used in \eqref{eq:fourth-first-moment}, where Jensen's inequality requires $(n-4)/4\le1$, and in the estimate of $(1-x)^{\frac{n-4}4}$ by its tangent at $x=0$ at the end of the proof of Proposition~\ref{prop:seven-eight-lower}.
\end{remark}

\section{Dimensions nine and higher}\label{sec:finite-pressure-field}

In this section let $n\ge9$, and set
\[
 t=\bigl(aru^{p-2}\bigr)^{\frac13}.
\]
Since $ar=\|u\|_2^2$, we have $t^{-3}u^p=u^2/\|u\|_2^2$, so that $\int t^{-3}u^p=1$. For the constant solution, $r=1$ and $t=1$. Moreover, $|b\cdot\xi|<(p-2)a/6$ by \eqref{eq:physical-affine-amplitude}.

In estimating the second variation in \cite[Lemma~5.2]{WYY}, we applied the Sobolev inequality separately to the positive and negative parts of the product of $u$ with an affine function. In Lemma~\ref{lem:critical-mean-zero-half-gap} we applied the same inequality to the positive and negative parts of $v$ shifted by a multiple of $u$ in either direction. The point here is that $\int u^{p-1}v=0$ suffices for \eqref{eq:common-shifted-sobolev-gap}. We need no condition on $\int\xi u^{p-1}v$.

We shall take for $v$ each component of $W$ in Lemma~\ref{lem:power-field}. The condition $\int u^{p-1}W=0$ leaves us free to choose the coefficient of $u\xi$ (Remark~\ref{rem:stability-type}). For the tangential part we take $\nabla(ut^{-2})$, a constant multiple of $\nabla u^{\frac{7-2p}3}$. With this choice we are left with integrals of functions of $t$ and $b\cdot\xi$ against $u^p$. We compare them by taking tangent lines in the variable $t^3$.

The coefficient of $\int u^{p-2}|W|^2$ in this argument falls short of the coefficient $p-1$ in the second variation. We use $n\ge9$ to make up for this loss in the proof of Proposition~\ref{prop:pressure-middle}. In dimensions nine and ten we need $r<2/3$ from Lemma~\ref{lem:eight-ten-common-upper} and a different choice of constants in \eqref{eq:source-coeff} and \eqref{eq:psi-constants}. If $n\ge11$, Lemma~\ref{lem:scalar-endpoints} applies for all $0\le r\le1$.

\subsection{Two applications of the Sobolev inequality}

Let $k\in\{1,2,3,4\}$. Testing \eqref{eq:critical-equation} with $ut^{-k}$ and with $(b\cdot\xi)ut^{-k}$, and using $-\Delta(b\cdot\xi)=nb\cdot\xi$, we obtain
\begin{align}
 \Bigl(1-\frac{(p-2)k}3\Bigr)\frac\beta a\int t^{-k}|\nabla u|^2&=\int t^{-k}\Bigl(1+\frac{b\cdot\xi}a-rt^{-3}\Bigr)u^p,\label{eq:power-moments}\\
 \Bigl(1-\frac{(p-2)k}3\Bigr)\frac\beta a\int\frac{b\cdot\xi}at^{-k}|\nabla u|^2&=\int t^{-k}\frac{b\cdot\xi}a\left(1+\frac{b\cdot\xi}a-rt^{-3}-\frac{3n\beta rt^{-3}}{6-(p-2)k}\right)u^p.\label{eq:power-moments-coordinate}
\end{align}
Since $\int t^{-3}u^p=1$, H\"older's inequality gives
\[
 \int t^{-k-\frac6n}u^p\le\left(\int t^{-\frac{kp}2}u^p\right)^{\frac2p}=\bigl\|ut^{-\frac k2}\bigr\|_p^2 .
\]
Applying \eqref{eq:ordinary-sobolev} to $ut^{-\frac k2}$, using $a\le1$ and subtracting $\alpha$ times \eqref{eq:power-moments}, we get
\begin{equation}\label{eq:power-comparison}
 \alpha\int t^{-k}\Bigl(t^{-\frac6n}-1-\frac{b\cdot\xi}a\Bigr)u^p\le\left[\Bigl(1-\frac{(p-2)k}6\Bigr)^2-\alpha\Bigl(1-\frac{(p-2)k}3\Bigr)\right]\frac\beta a\int t^{-k}|\nabla u|^2 .
\end{equation}
We shall use this inequality for $k=3$ and $k=4$. Indeed, $|\nabla(ut^{-2})|^2=\frac{(7-2p)^2}9t^{-4}|\nabla u|^2$. Taking $k=3$ in \eqref{eq:power-comparison} and using \eqref{eq:power-moments} with $k=3$, we obtain
\begin{equation}\label{eq:power-gap}
\begin{aligned}
 0&\le\int\Bigl[t^3-1+\frac n2\bigl(t^{-\frac6n}-1\bigr)\Bigr]t^{-3}u^p\\
 &\le\frac p\alpha\left[\Bigl(\frac{1-\alpha}{p-2}+\frac{p-2}{4(3-p)}\Bigr)\Bigl(1-r\int t^{-6}u^p\Bigr)+\frac{(4-p)^2}{4(3-p)}\int\frac{b\cdot\xi}{(p-2)a}t^{-3}u^p\right].
\end{aligned}
\end{equation}
The first inequality holds since the expression in square brackets is a convex function of $t^3$ which vanishes together with its derivative at $t=1$. Since $\int(b\cdot\xi)t^{-3}u^p\le0$ by \eqref{eq:conformal-first-moment} and $\int t^{-6}u^p\ge(\int t^{-3}u^p)^2$, we also have $1\le\int t^{-6}u^p\le1/r$.

\begin{lemma}\label{lem:power-field}
The vector field
\[
 W=\nabla\bigl(ut^{-2}\bigr)+\frac{n(7-2p)}{p+4}\left(\frac{7-3r}{4r}-t^{-2}\right)u\xi
\]
satisfies $\int u^{p-1}W=0$ and
\begin{equation}\label{eq:power-field-identity}
\begin{aligned}
0\le{}&\frac{(p+4)^2(p^2-5p+12)r}{18p\alpha(16-5p)}\int t^{-1}\Bigl(1+\frac{b\cdot\xi}a-rt^{-3}\Bigr)^2u^p\\
&+\frac{(p+4)^2(p^2-5p+12)(p-2)(n-4)r}{27p\alpha(16-5p)(n-1)}\cdot\frac\beta a\int\Bigl(1+\frac{b\cdot\xi}a-rt^{-3}\Bigr)t^{-1}|\nabla u|^2\\
&+\left[\frac{(p+4)^2}{18p}\left(1-\frac{(p-2)(p^2-5p+12)}{16-5p}\right)+\frac{2(p-1)^2(8-p)^2-(p-2)^2(p+4)^2}{18p^2}\right]r^2\frac\beta a\int t^{-4}|\nabla u|^2\\
&+\frac{(7-3r)^2(1-r)}{16}-\frac{(7-3r)(p-1)(8-p)r}{6p}\cdot\frac\beta a\int t^{-2}|\nabla u|^2\\
&+\alpha(p-1)r\int t^{-3}\Bigl(\frac{7-3r}4-rt^{-2}\Bigr)^2u^p\\
&-\left(1+\frac{(1-\alpha)r}{n(1-\alpha^2)-1}\right)\left[\int\Bigl(\frac{7-3r}4-rt^{-2}\Bigr)^2u^p+\frac{(p+4)^2r}{18p\alpha}\cdot\frac\beta a\int t^{-1}|\nabla u|^2\right].
\end{aligned}
\end{equation}
\end{lemma}
\begin{proof}
Since $ut^{-2}$ is a constant multiple of $u^{\frac{7-2p}3}$, we have $\nabla(ut^{-2})=\frac{7-2p}3t^{-2}\nabla u$, and integration by parts gives
\[
 \int u^{p-1}\nabla(ut^{-2})=\frac{n(7-2p)}{p+4}\int\xi t^{-2}u^p .
\]
Since $\int\xi u^p=0$, it follows that $\int u^{p-1}W=0$. Since $n(1-\alpha^2)>2$, Lemma~\ref{lem:critical-mean-zero-half-gap}, applied to each component of $W$ with the parameter $[n(1-\alpha^2)-1]^{-\frac12}$, gives
\[
 \frac\beta a\|\nabla W\|_2^2+\frac\alpha a\|W\|_2^2\ge\left(1+\frac{(1-\alpha)r}{n(1-\alpha^2)-1}\right)\int u^{p-2}|W|^2 ;
\]
here we divided by $a$ and used $a\le1$. For smooth functions $f$ and $g$ on $\Sn$, we have $|\nabla f+g\xi|^2=|\nabla f|^2+g^2$, and differentiating in $\R^{n+1}$ and using the integrated Bochner formula gives
\[
 \int|\nabla(\nabla f+g\xi)|^2=\int\Bigl[(\Delta f)^2-(n-2)|\nabla f|^2-4\nabla f\cdot\nabla g+|\nabla g|^2+ng^2\Bigr].
\]
We use these identities with $f=ut^{-2}$ and $g=\frac{n(7-2p)}{p+4}\bigl(\frac{7-3r}{4r}-t^{-2}\bigr)u$. It remains to estimate $\int(\Delta(ut^{-2}))^2$. By \eqref{eq:critical-equation},
\[
 -\beta\Delta(ut^{-2})=\frac{7-2p}3\bigl((a+b\cdot\xi)u^{p-2}-1\bigr)ut^{-2}+\frac{2(p-2)\beta}{7-2p}\cdot\frac{|\nabla(ut^{-2})|^2}{ut^{-2}} .
\]
Using \eqref{eq:trace-free-square} for the function $ut^{-2}$ with $\chi=[n+6(p-2)/(7-2p)]/(n-1)$ and collecting terms, we get
\begin{align*}
 &\beta^2(16-5p)\int\bigl(\Delta(ut^{-2})\bigr)^2+\beta^2n(p-2)(p+2)\int|\nabla(ut^{-2})|^2\\
 &\qquad+\frac{\beta^2n(p-2)(p+2)}{n-1}\int\left|\bigl(\nabla^2(ut^{-2})\bigr)_0-\chi\frac{\bigl(\nabla(ut^{-2})\otimes\nabla(ut^{-2})\bigr)_0}{ut^{-2}}\right|^2\\
 &\quad=(p^2-5p+12)\frac{(7-2p)^2}9\int\bigl((a+b\cdot\xi)u^{p-2}-1\bigr)^2u^2t^{-4}\\
 &\qquad+(p^2-5p+12)\frac{2(p-2)(n-4)\beta}{3(n-1)}\int\bigl((a+b\cdot\xi)u^{p-2}-1\bigr)|\nabla(ut^{-2})|^2 .
\end{align*}
Since $p<16/5$, we discard the last term on the left. In the preceding formulas we now use this estimate for $\int(\Delta(ut^{-2}))^2$ and the identity $\nabla(ut^{-2})=\frac{7-2p}3t^{-2}\nabla u$. Dividing by $[n(7-2p)/(p+4)]^2$ and multiplying by $r^2$ gives \eqref{eq:power-field-identity}.
\end{proof}

\begin{remark}\label{rem:stability-type}
To make $\int u^{p-1}W=0$ it suffices to add $-\frac{n(7-2p)}{p+4}ut^{-2}\xi$ to $\nabla(ut^{-2})$. We may then add any multiple of $u\xi$, since $\int\xi u^p=0$. For the constrained second variation in \cite{WYY} one has to impose the first moment conditions as well. On the other hand, the coefficient $1+(1-\alpha)r/[n(1-\alpha^2)-1]$ obtained here exceeds one by a quantity of order $r(p-2)$, whereas the coefficient $p-1$ in the second variation exceeds one by $p-2$.
\end{remark}

\subsection{Comparison of the moments}

\begin{proposition}\label{prop:pressure-middle}
For $n\ge9$ every positive solution of \eqref{eq:critical-equation} with $a\le1$ is constant.
\end{proposition}
\begin{proof}
Let $u$ be a nonconstant solution, so that $0<r<1$. For $n=9,10$ we know in addition that $r<2/3$ by Lemma~\ref{lem:eight-ten-common-upper}. In Lemma~\ref{lem:power-field} we have chosen the coefficient of $u\xi$ so that $W=0$ for the constant solution, i.e., for $r=t=1$.

We divide \eqref{eq:power-field-identity} by $(p-2)r$ and use \eqref{eq:power-moments} with $k=1,2$ and \eqref{eq:power-moments-coordinate} with $k=1$ to eliminate the integrals of $t^{-1}|\nabla u|^2$, $(b\cdot\xi)t^{-1}|\nabla u|^2$ and $t^{-2}|\nabla u|^2$. We also substitute
\[
 r\int t^{-7}u^p=\int t^{-4}\Bigl(1+\frac{b\cdot\xi}a\Bigr)u^p-\frac{11-4p}3\cdot\frac\beta a\int t^{-4}|\nabla u|^2,
\]
which is \eqref{eq:power-moments} with $k=4$. In the resulting inequality, the coefficient of $\frac\beta a\int t^{-4}|\nabla u|^2$ is $-r/(p-2)$ times the left side of
\begin{equation}\label{eq:four-thirds-coefficient}
\begin{aligned}
 &\frac{(p+4)^2}{18p\alpha}\left[\frac{p^2-5p+12}{16-5p}\left(\frac{7-2p}3-\frac{2(p-2)}{n-1}+\alpha(p-2)\right)-\alpha\right]\\
 &\qquad+\frac{\alpha(p-1)(11-4p)}3-\frac{2(p-1)^2(8-p)^2-(p-2)^2(p+4)^2}{18p^2}\\
 &\qquad\ge\frac{p(p-2)}\alpha\left(\frac{(p-1)^2}4+\frac{3(p-2)^2}{16}\right)\left[\frac{(7-2p)^2}9-\frac{\alpha(11-4p)}3\right],
\end{aligned}
\end{equation}
and this inequality is proved in Lemma~\ref{lem:scalar-endpoints} below. Hence, by \eqref{eq:power-comparison} with $k=4$, the contribution of this integral is at most
\[
 p\left(\frac{(p-1)^2}4+\frac{3(p-2)^2}{16}\right)r\int t^{-4}\Bigl(1+\frac{b\cdot\xi}a-t^{-\frac6n}\Bigr)u^p .
\]

We write all remaining terms as integrals against $t^{-3}u^p$ of functions of $t$ and $b\cdot\xi/a$, and group them according to the powers of $b\cdot\xi/a$. To describe the result, let
\begin{align*}
 K(r)={}&\frac1\alpha\left(1-\frac{(1-\alpha)r}{(p-2)[n(1-\alpha^2)-1]}\right)\left(\frac{1-\alpha}{p-2}+\frac{7p-8}{6p(5-p)}\right)\\
 &+\frac{(p+4)^2(p-1)(42-5p)}{18p\alpha(5-p)(p+2)(16-5p)}-\frac{2(p-1)}{p(7-2p)},\\
 A_1={}&\frac{(p+4)^2}{6p\alpha(5-p)}\left(1-\frac{(1-\alpha)r}{n(1-\alpha^2)-1}\right)+\frac{2(p-2)(p+4)}{p(7-2p)}+2(p-2)^2K(0),\\
 A_2={}&(p-2)\left[\frac{(p+4)^2}{6p\alpha(5-p)}+\frac{(p-2)(p+4)}{p(7-2p)}+(p-2)^2K(0)\right],\\
 N={}&\frac1\alpha\left(\frac{1-\alpha}{p-2}+\frac{7p-8}{6p(5-p)}\right)+\frac{p+4}{p(7-2p)}-\alpha+\frac{1-\alpha}{p-2}+(p-2)K(0)\\
 &+\frac{(p-2)(n-4)(p^2-5p+12)(p+4)^2}{3p(5-p)(n-1)(8-p)(16-5p)}-p\left(\frac{(p-1)^2}4+\frac{3(p-2)^2}{16}\right).
\end{align*}
In the resulting integrand, the coefficients of $\frac{b\cdot\xi}{(p-2)a}t^2$ and $\frac{(b\cdot\xi)^2}{(p-2)^2a^2}t^2$ are $A_1-(p-2)Nrt^{-3}$ and $A_2$, respectively. Thus, if for $t>0$ and real $s$ we define, at each point of $\Sn$,
\begin{align*}
 F(t,s)={}&\left[\frac{p+4}{p(7-2p)}-\frac{(1-\alpha)r}{(p-2)[n(1-\alpha^2)-1]}-\left(\frac{p+4}{p(7-2p)}-\alpha+\frac{1-\alpha}{p-2}\right)s\right]t\left(t-\frac{7-3r}2\right)\\
 &+(p-2)K(r)(1-s)t^2+p\left(\frac{(p-1)^2}4+\frac{3(p-2)^2}{16}\right)st^2\bigl(1-t^{-\frac6n}\bigr)\\
 &+\frac{b\cdot\xi}{(p-2)a}\left[\bigl(A_1-(p-2)Ns\bigr)t^2-\frac{(7-3r)(p-1)(8-p)}{2p(7-2p)}t\right],
\end{align*}
then we obtain
\begin{equation}\label{eq:power-polynomial}
 0\le\frac{(7-3r)^2}{16}\left(\alpha-\frac{n(1-\alpha)(1-\alpha^2)}{(p-2)[n(1-\alpha^2)-1]}\right)+\int\left[F(t,rt^{-3})+\frac{A_2(b\cdot\xi)^2}{(p-2)^2a^2}t^2\right]t^{-3}u^p .
\end{equation}

For fixed $s$, we take the tangent line of $F(\cdot,s)$ at $t=1$ as a function of $t^3$, and then substitute $s=rt^{-3}$. Since $|b\cdot\xi|<(p-2)a/6$, Lemma~\ref{lem:scalar-endpoints} below gives, for $t>0$,
\begin{equation}\label{eq:power-remainder}
 F(t,rt^{-3})\le F(1,rt^{-3})+\frac{t^3-1}3\partial_tF(1,rt^{-3})+c_*\left[t^3-1+\frac n2\bigl(t^{-\frac6n}-1\bigr)\right],
\end{equation}
where $\partial_tF$ denotes the derivative of $F$ with respect to its first variable, and $c_*$ is defined by
\begin{equation}\label{eq:scalar-c-short}
\begin{aligned}
 \frac p\alpha\left(\frac{1-\alpha}{p-2}+\frac{p-2}{4(3-p)}\right)c_*={}&(2-r)\left(\frac{p+4}{p(7-2p)}-\alpha+\frac{1-\alpha}{p-2}\right)-\frac{(p-2)K(r)}3\\
 &+(p-2)\left(\frac N{18}-\frac{(p-1)^2}4-\frac{3(p-2)^2}{16}\right)+\begin{cases}(2-3r)/8,&n=9,10,\\(1-r)/4,&n\ge11.\end{cases}
\end{aligned}
\end{equation}
Since $\int u^p=\int t^{-3}u^p=1$ and $\int(b\cdot\xi)u^p=0$, we have
\begin{align*}
 &\int\left[F(1,rt^{-3})+\frac{t^3-1}3\partial_tF(1,rt^{-3})\right]t^{-3}u^p\\
 &\quad=-\frac{5-3r}2\left[\alpha-\frac{1-\alpha}{p-2}-\frac{(1-\alpha)r}{(p-2)[n(1-\alpha^2)-1]}\right]\\
 &\qquad-\frac{(5-3r)(1-r)}2\left(\frac{p+4}{p(7-2p)}-\alpha+\frac{1-\alpha}{p-2}\right)+(p-2)K(r)(1-r)\\
 &\qquad+\Biggl[(2-r)\left(\frac{p+4}{p(7-2p)}-\alpha+\frac{1-\alpha}{p-2}\right)-\frac{(p-2)K(r)}3\\
 &\qquad\qquad-(p-2)\left(\frac{(p-1)^2}4+\frac{3(p-2)^2}{16}\right)\Biggr]r\int(t^{-3}-1)^2u^p\\
 &\qquad+\frac13\left[A_1-\frac{(7-3r)(p-1)(8-p)}{p(7-2p)}-4r(p-2)N\right]\int\frac{b\cdot\xi}{(p-2)a}t^{-3}u^p-\frac{Nr}3\int(t^{-3}-1)^2\frac{b\cdot\xi}au^p .
\end{align*}
We insert \eqref{eq:power-remainder} and this identity into \eqref{eq:power-polynomial}, and estimate the term containing $c_*$ by \eqref{eq:power-gap}, noting that $1-r\int t^{-6}u^p=1-r-r\int(t^{-3}-1)^2u^p$. We have $N>0$ by Lemma~\ref{lem:scalar-endpoints} and $|\int(t^{-3}-1)^2(b\cdot\xi)u^p|\le\frac{(p-2)a}6\int(t^{-3}-1)^2u^p$. Hence, by \eqref{eq:scalar-c-short}, the resulting coefficient of $r\int(t^{-3}-1)^2u^p$ is at most the negative of the last term in \eqref{eq:scalar-c-short}. Since $K(0)>-2(p-1)/[p(7-2p)]$ and $p+4-2(p-2)(p-1)=p(7-2p)$, the definition of $A_2$ gives $A_2>0$. Dropping the nonpositive term and using $3t^2\le1+2t^3$, we get, after division by $1-r$,
\begin{equation}\label{eq:field-third-form}
 0\le Q-\frac L{1-r}\int\frac{b\cdot\xi}{(p-2)a}t^{-3}u^p+\frac{A_2}{3(1-r)}\int\frac{(b\cdot\xi)^2}{(p-2)^2a^2}\bigl(t^{-3}+2\bigr)u^p,
\end{equation}
where
\begin{align*}
 Q={}&-\frac{(49-33r)(1-\alpha)}{16(p-2)[n(1-\alpha^2)-1]}+(1-r)\left[\frac9{16}\left(\alpha-\frac{1-\alpha}{p-2}\right)-\frac12\left(\frac{p+4}{p(7-2p)}-\alpha+\frac{1-\alpha}{p-2}\right)\right]\\
 &+(p-2)\left(\frac{2K(r)}3-\frac{(p-1)^2}4-\frac{3(p-2)^2}{16}+\frac N{18}\right)+\begin{cases}(2-3r)/8,&n=9,10,\\(1-r)/4,&n\ge11,\end{cases}\\
 L={}&\frac13\left[\frac{(7-3r)(p-1)(8-p)}{p(7-2p)}+4r(p-2)N-A_1\right]-\frac{p(4-p)^2}{4\alpha(3-p)}c_* .
\end{align*}

By Lemma~\ref{lem:scalar-endpoints} below,
\begin{equation}\label{eq:source-coeff}
 \max\left\{L,\frac{(1+2r)n(1-\alpha)A_2}4\right\}<-Q\cdot\begin{cases}20/3,&n=9,10,\\22/3,&n\ge11.\end{cases}
\end{equation}
Since $A_2>0$, we have $Q<0$. Thus \eqref{eq:field-third-form} implies $b\ne0$. By \eqref{eq:conformal-first-moment}, $t^{-3}u^p=u^2/(ar)$ and $p/(p-2)=n/2$,
\begin{gather*}
 -\int\frac{b\cdot\xi}{(p-2)a}t^{-3}u^p=\frac{b\cdot(I-M)b}{p(p-2)(1-\alpha)a^2r},\\
 \int\frac{(b\cdot\xi)^2}{(p-2)^2a^2}u^p=\frac{n(1-\alpha)r}2\cdot\frac{b\cdot Mb}{b\cdot(I-M)b}\left(-\int\frac{b\cdot\xi}{(p-2)a}t^{-3}u^p\right).
\end{gather*}
Let $\eta$ be a number with $2/(n+1)\le\eta<1$ and $b\cdot Mb\le\eta|b|^2$. Applying H\"older's inequality to $\int(b\cdot\xi)^2t^{-3}u^p=\frac1{ar}\int(b\cdot\xi)^2u^2$ and using $a\ge\alpha$, we get
\begin{align*}
 \int\frac{(b\cdot\xi)^2}{(p-2)^2a^2}t^{-3}u^p
 &\le\frac{n(1-\alpha)}2\cdot\frac{(b\cdot Mb)^{1-\frac2n}|b|^{\frac4n}}{\alpha(n+1)^{\frac2n}b\cdot(I-M)b}\left(-\int\frac{b\cdot\xi}{(p-2)a}t^{-3}u^p\right)\\
 &\le\frac{n(1-\alpha)}2\cdot\frac\eta{1-\eta}\left(-\int\frac{b\cdot\xi}{(p-2)a}t^{-3}u^p\right),
\end{align*}
and the identity above gives the same bound for $\frac1r\int\frac{(b\cdot\xi)^2}{(p-2)^2a^2}u^p$. Hence the sum of the last two terms in \eqref{eq:field-third-form} is at most
\begin{align*}
 &\frac{-\int\frac{b\cdot\xi}{(p-2)a}t^{-3}u^p}{(1-r)(1-\eta)}\left[(1-\eta)L+\frac{2\eta}3\cdot\frac{(1+2r)n(1-\alpha)A_2}4\right]\\
 &\qquad\le\frac{-\int\frac{b\cdot\xi}{(p-2)a}t^{-3}u^p}{(1-r)(1-\eta)}\left(1-\frac\eta3\right)\max\left\{L,\frac{(1+2r)n(1-\alpha)A_2}4\right\}.
\end{align*}
Since $(3+\eta)(1-\eta/3)\le3$, by \eqref{eq:source-coeff} it remains to find such an $\eta$ with
\begin{equation}\label{eq:psi-constants}
 \frac{-\int\frac{b\cdot\xi}{(p-2)a}t^{-3}u^p}{(1-r)(1-\eta)}\le\begin{cases}(3+\eta)/20,&n=9,10,\\(3+\eta)/22,&n\ge11.\end{cases}
\end{equation}

Suppose first that $b\cdot Mb<|b|^2/5$ if $n=9,10$ and $b\cdot Mb<|b|^2/6$ if $n\ge11$, and take $\eta=1/5$ and $\eta=1/6$, respectively. Since $\int(b\cdot\xi)u^p=0$, the Cauchy--Schwarz inequality and \eqref{eq:power-gap} give
\begin{gather*}
 \left(\int\frac{b\cdot\xi}{(p-2)a}t^{-3}u^p\right)^2\le\int(t^{-3}-1)^2u^p\int\frac{(b\cdot\xi)^2}{(p-2)^2a^2}u^p,\\
 \frac{(4-p)^2}{4(3-p)}\left(-\int\frac{b\cdot\xi}{(p-2)a}t^{-3}u^p\right)\le\left(\frac{1-\alpha}{p-2}+\frac{p-2}{4(3-p)}\right)\left(1-r\int t^{-6}u^p\right).
\end{gather*}
The sum of $r\int(t^{-3}-1)^2u^p$ and $1-r\int t^{-6}u^p$ equals $1-r$. Adding the lower bounds for these two quantities that follow from the last two inequalities and the identity for $\int(b\cdot\xi)^2u^p$ above, we obtain
\[
 \frac{-\int\frac{b\cdot\xi}{(p-2)a}t^{-3}u^p}{1-r}\le\frac{\frac{n(1-\alpha)}2\left(\frac{1-\alpha}{p-2}+\frac{p-2}{4(3-p)}\right)b\cdot Mb}{\left(\frac{1-\alpha}{p-2}+\frac{p-2}{4(3-p)}\right)b\cdot(I-M)b+\frac{n(1-\alpha)}2\cdot\frac{(4-p)^2}{4(3-p)}b\cdot Mb} .
\]
The right side increases with $b\cdot Mb/|b|^2$. For $n=9,10$ we have $\frac{1-\alpha}{p-2}+\frac{p-2}{4(3-p)}\le\frac35$, $n(1-\alpha)/2\le2/3$ and $(4-p)^2/[4(3-p)]\ge9/8$. For $n\ge11$ we have $\frac{1-\alpha}{p-2}+\frac{p-2}{4(3-p)}\le\frac12$ by \eqref{eq:scalar-enclosures} below, $n(1-\alpha)/2\le7/10$ and $(4-p)^2/[4(3-p)]\ge1$. Substitution gives \eqref{eq:psi-constants}.

Otherwise, take $\eta=b\cdot Mb/|b|^2$. Then the left side of \eqref{eq:psi-constants} equals $|b|^2/[p(p-2)(1-\alpha)a^2r(1-r)]$, which is at most $\frac n2\Psi(\eta)$ by \eqref{eq:source-completion}. For $n=9,10$, the derivative of $\Psi$ has the sign of an increasing affine function, so the maximum of $\Psi$ on $[1/5,1]$ is attained at an endpoint; at both endpoints, $\frac n2\Psi$ is less than $4/25$. For $n\ge11$ we have $(1-\alpha)/(p-2)>1/4$, $\alpha>7/8$ and $n(1-\alpha)/2<7/10$. Using $p^2/4\le(5p-2)(2p+1)/40$, we get
\[
 \frac n2\Psi(\eta)\le\frac{(p-2)(6-p)/8+\frac7{10}\cdot\frac{2p+1}5\eta^2}{[1+(p-1)\eta]^2}\le\frac{3+\eta}{22}.
\]
Indeed, after clearing denominators in the last inequality, the difference of the two sides is a concave cubic polynomial in $\eta$ with positive values at $\eta=1/6$ and $\eta=1$ for $2<p\le22/9$. This proves \eqref{eq:psi-constants} and contradicts \eqref{eq:field-third-form}.
\end{proof}

\subsection{Proof of the scalar inequalities}\label{subsec:scalar}
\begin{lemma}\label{lem:scalar-endpoints}
Let $n\ge9$, and let $0\le r\le2/3$ if $n=9,10$ and $0\le r\le1$ if $n\ge11$. Then $N>0$, $c_*>0$, and \eqref{eq:four-thirds-coefficient} and \eqref{eq:source-coeff} hold. Moreover, \eqref{eq:power-remainder} holds for $t>0$ at every point where $|b\cdot\xi|\le(p-2)a/6$.
\end{lemma}
\begin{proof}
We first prove \eqref{eq:power-remainder}. For $t>0$ we have
\begin{align*}
 t^{-\frac6n}-1+\frac6n(t-1)&\ge\frac{9(n+6)(t-1)^2}{n[n-6+2(n+3)t]},\\
 3+\frac{2(n-3)}n(t^3-1)-3t^{2-\frac6n}&\le\frac{(n+6)(n-3)}{n^3}(t-1)^2\bigl[2(n-3)t+n+6\bigr].
\end{align*}
Indeed, after multiplication by $n-6+2(n+3)t$, the difference of the two sides of the first inequality and its first two derivatives vanish at $t=1$, and its third derivative is $\frac{12(n+6)(n+3)(n-6)}{n^3}(t-1)t^{-\frac6n-3}$. The second inequality follows from Taylor's formula at $t=1$, since the fourth derivative of $t^{2-\frac6n}$ is positive. Writing out $F$, we see that for $c_*>0$ the right side of \eqref{eq:power-remainder} minus the left side is at least
\[
 \frac{(t-1)^2}3\left[g_0+g_1t+\frac{27(n+6)c_*}{2[n-6+2(n+3)t]}+r\bigl(g_2t^{-2}+g_3t^{-3}\bigr)\right],
\]
where
\begin{align*}
 g_0={}&-3(2-r)\left(\frac{p+4}{p(7-2p)}-\frac{(1-\alpha)r}{(p-2)[n(1-\alpha^2)-1]}\right)+(p-2)K(r)+6c_*\\
 &+\left[A_1-\frac{(7-3r)(p-1)(8-p)}{p(7-2p)}\right]\frac{b\cdot\xi}{(p-2)a},\\
 g_1={}&-\frac32(1-r)\left(\frac{p+4}{p(7-2p)}-\frac{(1-\alpha)r}{(p-2)[n(1-\alpha^2)-1]}\right)+2(p-2)K(r)+3c_*\\
 &+\left[2A_1-\frac{(7-3r)(p-1)(8-p)}{2p(7-2p)}\right]\frac{b\cdot\xi}{(p-2)a},\\
 g_2={}&\frac32(1-r)\left(\frac{p+4}{p(7-2p)}-\alpha+\frac{1-\alpha}{p-2}\right)-2(p-2)K(r)+\frac{108}{n^2}\left(\frac{(p-1)^2}4+\frac{3(p-2)^2}{16}\right)-2N\frac{b\cdot\xi}a,\\
 g_3={}&3(2-r)\left(\frac{p+4}{p(7-2p)}-\alpha+\frac{1-\alpha}{p-2}\right)-(p-2)\left[K(r)+\frac{9(n^2-12)}{2n^2}\left(\frac{(p-1)^2}4+\frac{3(p-2)^2}{16}\right)\right]-N\frac{b\cdot\xi}a.
\end{align*}
Since $n(1-\alpha^2)>2$ and $(p+4)/[p(7-2p)]\ge1>\alpha$, we have
\[
 \frac{1-\alpha}{(p-2)[n(1-\alpha^2)-1]}<\frac{1-\alpha}{p-2}<\frac{p+4}{p(7-2p)}-\alpha+\frac{1-\alpha}{p-2} .
\]
Together with $\frac{(p+4)^2}{6p\alpha(5-p)}<\frac32$, proved below, this shows that $(p-2)$ times the derivative of $K(r)$ with respect to $r$ is negative and larger than $-\frac12\bigl(\frac{p+4}{p(7-2p)}-\alpha+\frac{1-\alpha}{p-2}\bigr)$. It follows that $g_2$ and $g_3$ are decreasing affine functions of $r$. Since $g_0$ and $g_1$ are concave in $r$, so is the expression in brackets. This expression is affine in $b\cdot\xi/a$, while $c_*$, $Q$, $L$ and $(1+2r)n(1-\alpha)A_2/4$ are affine in $r$. Hence it suffices to consider $b\cdot\xi/a=\pm(p-2)/6$ and the two endpoints of the range of $r$.

Suppose that $g_3>0$ and $0<\frac{2(n+3)\ell}{3n}\le g_1$ for some $\ell>0$. Applying the arithmetic--geometric mean inequality to
\[
 \frac{\ell}{3n}\bigl[n-6+2(n+3)t\bigr]\qquad\text{and}\qquad\frac{27(n+6)c_*}{2[n-6+2(n+3)t]},
\]
and minimizing $g_2x^2+g_3x^3$ over $x\ge0$, we see that \eqref{eq:power-remainder} follows from
\begin{equation}\label{eq:remainder-endpoint}
 g_0-\frac{(n-6)\ell}{3n}+3\sqrt{\frac{2(n+6)c_*\ell}n}\ge\frac{4r(g_2)_-^3}{27g_3^2}.
\end{equation}

For $n=9$ and $n=10$ we substitute $p=18/7$ and $p=5/2$, respectively, and apply Lemma~\ref{lem:elementary-enclosures} with $k=3$ to $\alpha=e^{-\frac2n\log2}$. This gives $\frac{(p+4)^2}{6p\alpha(5-p)}<\frac32$, $N>0$, $c_*>0$, \eqref{eq:four-thirds-coefficient} and \eqref{eq:source-coeff}. At $r=0,2/3$ and $b\cdot\xi/a=\pm(p-2)/6$ we have $g_1>1$, $g_2\ge-1/3$ and $g_3\ge3/4$. For $\ell=3ng_1/[2(n+3)]$, the left side of \eqref{eq:remainder-endpoint} exceeds $1/27$, which is larger than the right side.

For $n\ge11$ we have $2<p\le22/9$ and
\begin{equation}\label{eq:scalar-enclosures}
 \frac1{26/9+47(p-2)/24}<\frac{1-\alpha}{p-2}<\frac1{75p/52+(p-2)/2}.
\end{equation}
Indeed, by the power series of $\sinh$ and $\cosh$, $1/x+1/2<1/(1-e^{-x})<1/x+1/2+x/12$ for $x>0$. We take $x=(p-2)\log2/p$, so that $1-\alpha=1-e^{-x}$, and use $75/52<1/\log2<13/9$. In the comparisons below, unless otherwise indicated, substituting $p-2=4/(n-2)$ and clearing positive denominators gives polynomials in $n-11$ with nonnegative coefficients.

We regard both sides of \eqref{eq:four-thirds-coefficient} as functions of $(1-\alpha)/(p-2)$, using $\alpha=1-(p-2)\cdot\frac{1-\alpha}{p-2}$ and $n=2p/(p-2)$. Multiplying the difference of the two sides by $54\alpha p^2(p+2)(16-5p)/(p-2)^2$, we obtain a quadratic polynomial in $(1-\alpha)/(p-2)$ with leading coefficient $18(p-1)p^2(p+2)(11-4p)(16-5p)>0$. Since $141(p-2)^2-74(p-2)+16>0$, the lower bound in \eqref{eq:scalar-enclosures} is larger than $(4-p)/6$. At $(1-\alpha)/(p-2)=(4-p)/6$, this quadratic polynomial divided by $p-2$, and its derivative with respect to $(1-\alpha)/(p-2)$ divided by $p+2$, are positive; after the substitution described above, they become polynomials of degrees eight and seven, respectively. This proves \eqref{eq:four-thirds-coefficient}.

By \eqref{eq:scalar-enclosures}, $13/20<n(1-\alpha)/2<7/10$. We also have
\[
 \frac{(p-2)[n(1-\alpha^2)-1]}{1-\alpha}=4p-(p-2)n(1-\alpha)-\frac{2p}{n(1-\alpha)}.
\]
For fixed $p$ the right side increases with $(1-\alpha)/(p-2)$ on the interval in \eqref{eq:scalar-enclosures}. Substituting the two endpoints of this interval and taking reciprocals gives
\[
 \frac{11}{60}\le\frac7{36}-\frac{p-2}{40}\le\frac{1-\alpha}{(p-2)[n(1-\alpha^2)-1]}<\frac15 .
\]
Using $\frac{p+4}{p(7-2p)}=1+\frac{2(p-2)(p-1)}{p(7-2p)}$, we obtain
\begin{equation}\label{eq:scalar-bounds}
\begin{gathered}
 \frac12+\frac{p-2}6\le\frac1\alpha\left(\frac{1-\alpha}{p-2}+\frac{7p-8}{6p(5-p)}\right)\le\frac35,\qquad\frac13\le\frac{2(p-1)}{p(7-2p)}\le\frac9{16},\\
 \frac{n(1-\alpha)}2A_2\le\frac35,\qquad0<N\le\frac8{15},\qquad K(0)\ge\frac35+\frac{p-2}2+\frac{5(p-2)^2}4,\\
 K(r)\le\frac32\left(\frac{(p-1)^2}4+\frac{3(p-2)^2}{16}\right)+\frac3{20}+\frac3{25}(1-r).
\end{gathered}
\end{equation}
Indeed, for fixed $p$, the numbers $\frac1\alpha\bigl(\frac{1-\alpha}{p-2}+\frac{7p-8}{6p(5-p)}\bigr)$, $n(1-\alpha)A_2$ and $K(0)$ increase with $(1-\alpha)/(p-2)$. Since
\[
 \frac{(p+4)^2}{6p\alpha(5-p)}=1+\frac{p-2}\alpha\left(\frac{1-\alpha}{p-2}+\frac{7p-8}{6p(5-p)}\right),
\]
the first bound in \eqref{eq:scalar-bounds} gives $\frac{(p+4)^2}{6p\alpha(5-p)}<\frac32$. We have
\[
 K(r)=K(1)+(1-r)\frac{1-\alpha}{\alpha(p-2)[n(1-\alpha^2)-1]}\left(\frac{1-\alpha}{p-2}+\frac{7p-8}{6p(5-p)}\right).
\]
To bound $K(r)$ from above, we use the upper bound in \eqref{eq:scalar-enclosures} and the lower bound $7/36-(p-2)/40$ for $(1-\alpha)/((p-2)[n(1-\alpha^2)-1])$ in $K(1)$. For $N$ we use the bound for $K(0)$ and the two bounds in \eqref{eq:scalar-enclosures}. The term
\[
 \frac{(p-2)(n-4)(p^2-5p+12)(p+4)^2}{3p(5-p)(n-1)(8-p)(16-5p)}
\]
in $N$ lies between $0$ and $3(p-2)/7$.

By \eqref{eq:scalar-enclosures}, we have
\begin{gather*}
 \frac{p+4}{p(7-2p)}-\alpha+\frac{1-\alpha}{p-2}\ge\frac{p+4}{p(7-2p)}-1+\frac{p-1}{26/9+47(p-2)/24},\\
 \alpha\ge1-\frac{p-2}{75p/52+(p-2)/2},\\
 \frac{1-\alpha}{p-2}+\frac{p-2}{4(3-p)}\le\frac1{75p/52+(p-2)/2}+\frac{p-2}{4(3-p)}\le\frac12 .
\end{gather*}
In \eqref{eq:scalar-c-short} we use the upper bound for $K(r)$ in \eqref{eq:scalar-bounds} and the sharper of the two upper bounds in the last line above. At $r=0$ we discard the positive term involving $N$. At $r=1$ we use the bound $1/2$ only for the contribution of $N$. This gives
\begin{equation}\label{eq:scalar-c-end}
 c_*\big|_{r=0}\ge\frac43-\frac34(p-2)(p-1),\qquad c_*\big|_{r=1}\ge\frac{12}{25}-\frac{2(p-2)}3+\frac{\alpha(p-2)N}{9p}.
\end{equation}
Together with \eqref{eq:scalar-bounds}, the lower bound in \eqref{eq:scalar-enclosures} and the lower bound $7/36-(p-2)/40$ for $(1-\alpha)/((p-2)[n(1-\alpha^2)-1])$, this gives
\begin{align*}
 &Q\big|_{r=0}\le\frac1{16}\left[13-\frac{49(1-\alpha)}{(p-2)[n(1-\alpha^2)-1]}-\frac{17(p-1)(1-\alpha)}{p-2}\right]+\frac{p-2}{18}<-\frac18,\\
 &Q\big|_{r=1}\le-\frac{11}{60}+\frac{7(p-2)}{54}<-\frac18,\\
 &L\big|_{r=0}\le\frac13\left[\frac{7(p-1)(8-p)}{p(7-2p)}-1-2(p-2)\right]-\frac52\le\frac12,\\
 &L\big|_{r=1}\le\frac13\left[\frac{4(p-1)(8-p)}{p(7-2p)}-A_1\right]+\frac{8(p-2)}{15}\left(\frac43-\frac{(4-p)^2}{36(3-p)}\right)\\
 &\qquad\qquad-\frac{p(4-p)^2}{4(3-p)}\cdot\frac{12/25-2(p-2)/3}{1-(p-2)/[26/9+47(p-2)/24]}\le\frac{11}{12}.
\end{align*}
Here we used
\begin{align*}
 \left[\frac{4(p-1)(8-p)}{p(7-2p)}-A_1\right]_{r=1}={}&3+\frac{2(p-2)(p+4)}{p(7-2p)}-\left(\frac{(p+4)^2}{6p\alpha(5-p)}-1\right)\\
 &+\frac{(1-\alpha)(p+4)^2}{6p\alpha(5-p)[n(1-\alpha^2)-1]}-2(p-2)^2K(0) .
\end{align*}
Since $n(1-\alpha)A_2/2\le3/5$, this proves \eqref{eq:source-coeff}.

Finally, we take $\ell=\frac43+\frac{2b\cdot\xi}{(p-2)a}$ in \eqref{eq:remainder-endpoint}. By \eqref{eq:scalar-bounds} and \eqref{eq:scalar-c-end},
\[
 g_1\ge\frac{2(n+3)\ell}{3n},\qquad g_0+\frac{2(n+3)\ell}{3n}\ge2r-3,\qquad\frac{9(n+6)c_*}{2n}\ge\frac54(4-3r).
\]
Indeed, since $K(0)<9/8$, we have
\begin{align*}
 \frac{6(p-2)}5+(p-2)^2&\le A_1-\frac{(p-1)(8-p)}{p(7-2p)}\\
 &=\frac{(p+4)^2}{6p\alpha(5-p)}\left(1-\frac{(1-\alpha)r}{n(1-\alpha^2)-1}\right)-1+\frac{(p-2)(p+4)}{p(7-2p)}+2(p-2)^2K(0)\\
 &\le\frac{8(p-2)}5+3(p-2)^2 .
\end{align*}
For $b\cdot\xi/a=(p-2)/6$ we use the lower bound for $A_1-(p-1)(8-p)/[p(7-2p)]$ and $(p-2)(p+4)/[p(7-2p)]\le(p-2)+9(p-2)^2/16$; for $b\cdot\xi/a=-(p-2)/6$ we use the upper bound and $(p-2)(p+4)/[p(7-2p)]\ge p-2$. Taking $K(r)\ge K(0)-3r/25$, $(p+4)/[p(7-2p)]\le1+9(p-2)/16$ and $(1-\alpha)/((p-2)[n(1-\alpha^2)-1])\ge11/60$ reduces the three inequalities to comparisons of degree at most four. At $r=1$, the lower bound for $\frac{p+4}{p(7-2p)}-\alpha+\frac{1-\alpha}{p-2}$ above and the upper bounds for $K(1)$ and $N$ give $g_2\ge-1/2$ and $g_3\ge1/3$. Since both decrease with $r$, \eqref{eq:remainder-endpoint} follows from
\[
 2r-3-\ell+\sqrt{5\ell(4-3r)}\ge\frac15>\frac16\ge\frac{4r(g_2)_-^3}{27g_3^2}\qquad\left(r=0,1,\ \ell=1,\frac53\right).\qedhere
\]
\end{proof}

\begin{proof}[Proof of Theorem~\ref{thm:liouville}]
A constant solution has $u=1$ by the normalization, and the equation then gives $a=1$ and $b=0$. Nonconstant solutions with $a\le1$ are excluded by Proposition~\ref{prop:liouville-three-through-six} for $3\le n\le6$, by Proposition~\ref{prop:seven-eight-lower} together with Lemma~\ref{lem:eight-ten-common-upper} for $n=7,8$, and by Proposition~\ref{prop:pressure-middle} for $n\ge9$.
\end{proof}

\end{document}